\documentclass[10pt]{article}
\usepackage{fullpage}
\usepackage{amsmath}
\usepackage{amsthm}
\usepackage{amssymb}
\usepackage{amsfonts}
\usepackage{mathtools}
\usepackage{xcolor}
\usepackage{hyperref}
\usepackage{mypackage}
\usepackage[normalem]{ulem}
\usepackage{parskip}
\usepackage{times}
\usepackage{natbib}
\usepackage{mathrsfs}
\usepackage{microtype}
\usepackage{enumerate}

\newtheorem{theorem}{Theorem}
\newtheorem{lemma}[theorem]{Lemma}
\newtheorem{corollary}[theorem]{Corollary}
\newtheorem{proposition}[theorem]{Proposition}

\newtheorem{assumption}{Assumption}
\newtheorem{example}{Example}

\theoremstyle{definition}

\newtheorem{remark}{Remark}

\definecolor{zaffre}{RGB}{0, 20, 168}

\newcommand{\Mm}{M^{\mathrm{mix}}}
\newcommand{\Mp}{M^{\mathrm{plug}}}
\newcommand{\Mpm}{M^{\mathrm{pmix}}}

\newcommand\convprob[1]{\overset{#1}{\to}}
\newcommand\convas{\mathrel{\overset{\makebox[0pt]{\mbox{\normalfont\tiny\sffamily a.s.}}}{\to}}}

\newcommand{\supp}{\mathrm{supp}}

\newcommand{\footremember}[2]{%
    \footnote{#2}
    \newcounter{#1}
    \setcounter{#1}{\value{footnote}}%
}

\DeclareMathOperator*{\esssup}{ess\,sup}

\title{Asymptotic (in)consistency of the method of mixtures\\ and Bayesian plug-in betting}

\author{%
  Hamish Flynn\footremember{ham}{Department of Statistics, Stanford University, \texttt{heflynn@stanford.edu}}%
  \and Martin Larsson\footremember{mar}{Department of Mathematical Sciences, Carnegie Mellon University, \texttt{larsson@cmu.edu}}%
  \and Aaditya Ramdas\footremember{aad}{Department of Statistics, Stanford University, \texttt{aramdas@stanford.edu}}%
  }

\begin{document}

\maketitle

\begin{abstract}
\noindent The method of mixtures and the plug-in method are two standard ways to construct test supermartingales. We examine the asymptotic (expected) growth rates of the mixture supermartingale and various Bayesian plug-in supermartingales. Under some fairly standard regularity conditions, we find that the asymptotic (expected) growth rate of the mixture supermartingale is equal to the essential supremum of the e-power. Under the same conditions, neither the posterior mode plug-in nor the posterior mean plug-in matches this growth rate in general. The posterior mode plug-in supermartingale matches this growth rate whenever the density of the prior is bounded and the posterior mean plug-in supermartingale matches this growth rate whenever certain superlevel sets of the e-power function are convex.
\end{abstract}

%\tableofcontents

\section{Introduction}

Sequential anytime-valid inference (SAVI) is a new paradigm for sequential testing and estimation that allows the statistician to stop at any arbitrary stopping time, which need not be specified in advance. SAVI procedures require one to specify a test supermartingale (or more generally an e-process), which can be interpreted as a measure of evidence against a null hypothesis. Once a test supermartingale has been specified, it can be thresholded to produce sequential tests or confidence sequences. A test supermartingale that reaches a given threshold quickly will yield a sequential test that rejects the null quickly or a confidence sequence that contracts quickly, so it is desirable to understand when a particular test supermartingale will grow quickly.

The method of mixtures and the plug-in method are two of the most popular approaches for constructing test supermartingales for composite alternative hypotheses. Both approaches build up test supermartingales sequentially as products of e-variables, which belong to a family $\gE_{\Theta}$ of e-variables indexed by a parameter space $\Theta$.  For a prior $\nu_1$ on $\Theta$, the mixture supermartingale is a $\nu_1$-weighted average of all ``constant'' test supermartingales that play the e-variable corresponding to a fixed $\theta \in \Theta$ at every time step. For a given sequence $(\wh\theta_n)_{n=1}^{\infty}$ of plug-in estimates, the plug-in supermartingale plays the e-variable corresponding to $\wh\theta_n$ in each round. For any prior, one can define a sequence of generalized posteriors (cf. \eqref{eqn:nu_posterior}) and then take the plug-in estimate at each step to be, for instance, the mode or the mean of the posterior. We refer to such plug-in strategies as Bayesian plug-in methods.

In this work, we are interested in taking a step towards understanding the asymptotic growth rates and the asymptotic expected growth rates (cf. Section \ref{sec:prelim}) of mixture supermartingales and various Bayesian plug-in supermartingales for testing a generic i.i.d. null against a generic i.i.d. alternative. We study the asymptotic growth rates of these test supermartingales under a set of fairly standard regularity conditions (cf. Section \ref{sec:standard_assumptions}). We summarize our findings in the following paragraphs.

\paragraph{The method of mixtures.} Under the standard conditions in Section \ref{sec:standard_assumptions}, and for every prior, the asymptotic (expected) growth rate of the mixture supermartingale is equal to the essential supremum of the e-power (over $\gE_{\Theta}$), which in turn is equal to the asymptotic (expected) growth rate of the best constant plug-in supermartingale in the support of the prior (cf. Theorem \ref{thm:berk_mix_growth_rates}). Under a much weaker integrability condition (cf. Assumption \ref{ass:int_geq_esssup}), the asymptotic (expected) growth rate of the mixture supermartingale is still at least the essential supremum of the e-power (cf. Theorem \ref{thm:mix_geq_esssup}).

\paragraph{The posterior mode plug-in supermartingale.} The first Bayesian plug-in method that we consider is the posterior mode plug-in. Under the standard conditions, it is generally not true that the asymptotic (expected) growth rate of the posterior mode plug-in supermartingale is equal to the essential supremum of the e-power. If the density of the prior is unbounded, then the posterior mode (or a sequence of approximate posterior modes) can get stuck in a bad region of the parameter space and the posterior mode plug-in supermartingale can have an asymptotic growth rate of zero. Whenever the density of the prior is bounded above (and the standard conditions are satisfied), the asymptotic growth rate of a suitable approximate posterior mode plug-in supermartingale is at least the essential supremum of the e-power (cf. Theorem \ref{thm:berk_mode_growth}). Since one can freely choose the prior, this is a rather weak additional condition, but it does indicate that the effect of the prior on the posterior mode plug-in (regularization) is quite different from its effect on the mixture supermartingale (hedging). If the posterior mode plug-in supermartingale also satisfies a uniform integrability condition (cf. Assumption \ref{ass:plug_ui}), then its asymptotic expected growth rate is also at least the essential supremum of the e-power.

\paragraph{The posterior mean plug-in supermartingale.} Under the standard conditions, it is also generally not true that the asymptotic (expected) growth rate of the posterior mean plug-in supermartingale is equal to the essential supremum of the e-power. If the set of parameters that approximately maximize the e-power (over $\gE_{\Theta}$) is non-convex, then the posterior mean can lie outside this set of approximate maximizers for all sufficiently large time steps, and the posterior mean plug-in supermartingale can have an asymptotic growth rate of zero. However, if we impose that the set of $\eps$-approximate maximizers of the e-power is convex for all sufficiently small $\eps > 0$ (cf. Assumption \ref{ass:convex_superlevel}), then the asymptotic growth rate of the posterior mean plug-in supermartingale is equal to the essential supremum of the e-power (cf. Theorem \ref{thm:berk_mean_growth}). If the posterior mean plug-in supermartingale also satisfies the same uniform integrability condition, then this lower bound applies to its asymptotic expected growth rate as well.

\paragraph{The posterior sampling plug-in supermartingale.} Finally, we consider the posterior sampling plug-in, for which the plug-in estimate in each round is a random draw from the posterior. Under only the standard conditions and the same uniform integrability condition, the asymptotic expected growth rate of the posterior sampling plug-in is at least the essential supremum of the e-power (cf. Theorem \ref{thm:berk_sampling_growth}).

\section{Preliminaries}
\label{sec:prelim}

We consider the problem of sequentially testing the hypothesis that a random process $(X_n)_{n=1}^{\infty}$ is drawn i.i.d. from an unknown distribution $\hP \in \gP$, which belongs to a null hypothesis $\gP$, against the alternative that $(X_n)_{n=1}^{\infty}$ is drawn i.i.d. from an unknown distribution $\hQ$, which belongs to an alternative hypothesis $\gQ$. To allow for plug-in strategies that use external randomization, we also introduce another sequence $(Y_n)_{n=1}^{\infty}$ of independent random variables on $[0,1]$ with common law $\hU$. We formulate this problem as follows.

Let $(\gX, \gB(\gX))$ be a measurable space, where $\gX$ is a Polish space and $\gB(\gX)$ is its Borel $\sigma$-algebra. We work in the sequence space $(\Omega, \gF) := (\gX^{\infty} \times [0,1]^{\infty}, \gB(\gX)^{\otimes\infty} \otimes \gB([0,1])^{\otimes\infty})$. For $n \geq 1$, let $X_n$ denote the $n$\textsuperscript{th} coordinate map of the first factor, so $X_n(\omega) = x_n \in \gX$, and let $Y_n$ denote the $n$\textsuperscript{th} coordinate map of the second factor, so $Y_n(\omega) = y_n \in [0,1]$. For any topological space $\gZ$, we use $\gM_1(\gZ)$ to denote the set of all probability measures on $(\gZ, \gB(\gZ))$. Given any probability measure $\hP \in \gM_1(\gX)$, we form a probability space by equipping $(\Omega, \gF)$ with the probability measure $\hP^{\infty} \otimes \hU^{\infty}$, where $\hU$ is the uniform probability measure on $[0,1]$. Under $\hP^{\infty} \otimes \hU^{\infty}$, $(X_n)_{n=1}^{\infty}$ is a sequence of i.i.d. random variables with common law $\hP$, $(Y_n)_{n=1}^{\infty}$ is a sequence of independent uniform random variables and the two sequences are independent of each other. For each $\hP \in \gM_1(\gX)$, we also write $\hP$ for the induced product measure $\hP^{\infty} \otimes \hU^{\infty}$ on $\Omega$. This allows us to talk about $\hP$-null sets of $\Omega$. For any measurable (and integrable) function $f: \gX \to [-\infty, \infty]$ and any $\hP \in \gM_1(\gX)$, let us define
\begin{equation*}
\sE_{\hP}[f(X)] := \int_{\gX}f(x)\hP(dx)\,.
\end{equation*}
More generally, for any $n \geq 1$ and any measurable function $f: \gX^n \times [0,1]^{n} \to [-\infty, \infty]$, we define
\begin{equation*}
\sE_{\hP}[f(X_1, \dots, X_n, Y_1, \dots, Y_n)] := \int_{\gX^n \times [0,1]^n}f(x_1, \dots, x_n, y_1, \dots, y_n)(\hP^n \otimes \hU^n)(dx_{1:n}, dy_{1:n})\,.
\end{equation*}
The null hypothesis $\gP \subseteq \gM_1(\gX)$ and the alternative hypothesis $\gQ \subseteq \gM_1(\gX)$ are subsets of $\gM_1(\gX)$. An e-variable for $\gP$ is a measurable function $E: \gX \to [0, \infty]$ such that
\begin{equation*}
\sup_{\hP \in \gP}\sE_{\hP}[E(X)] \leq 1\,.
\end{equation*}
We use sequential e-variables to construct test supermartingales. Let us define $\gG_n := \sigma(X_1, \dots, X_n, Y_1, \dots, Y_{n+1})$ to be the $\sigma$-algebra generated by $X_1, \dots, X_n$ and $Y_1, \dots, Y_{n+1}$. In the betting interpretation, $\gG_{n-1}$ represents the information available to the gambler just before $X_n$ is observed. We also define $\gF_n := \sigma(X_1, \dots, X_n)$ to be the $\sigma$-algebra generated by the observations $X_1, \dots, X_n$. We call $(E_n)_{n=1}^{\infty}$ a sequence of sequential e-variables for $\gP$ if for every $n \geq 1$, $E_n: \gX^n \times [0,1]^n \to [0, \infty]$ is a non-negative measurable function such that for all $\hP \in \gP$,
\begin{equation*}
\sE_{\hP}[E_n(X_1, \dots, X_n, Y_1, \dots, Y_n)\mid \gG_{n-1}] \leq 1\,.
\end{equation*}
One can verify that for any sequence $(E_n)_{n=1}^{\infty}$ of sequential e-variables, the process $(M_n)_{n=0}^{\infty}$ given by $M_0 := 1$ and $M_n := \prod_{t=1}^{n}E_t(X_1, \dots, X_t, Y_1, \dots, Y_t)$ for $n \geq 1$ is a test supermartingale for $\gP$, which means that for every $\hP \in \gP$: (a) $M_n$ is $\hP$-a.s. non-negative; (b) $\sE_{\hP}[M_n\mid \gG_{n-1}] \leq M_{n-1}$; and (c) $\sE_{\hP}[M_0] \leq 1$. The process $(M_n)_{n=0}^{\infty}$ is also an e-process, which is a non-negative process such that for every $\hP \in \gP$ and every stopping time $\tau$, $\sE_{\hP}[M_{\tau}] \leq 1$. We consider sequences of sequential e-variables of a specific form. There is a parameter space $\Theta$, which is assumed to be a Polish space, and we choose a non-negative measurable function $E: \Theta \times \gX \to [0, \infty]$. We define $E_{\theta}: \gX \to [0, \infty]$ by $E_{\theta}(x) := E(\theta, x)$, and we assume that for every $\theta \in \Theta$ and every $\hP \in \gP$, $\sE_{\hP}[E_{\theta}(X)] \leq 1$. Thus the set $\gE_{\Theta} := \{E_{\theta}: \theta \in \Theta\}$ is a set of e-variables for $\gP$. We allow $\gE_{\Theta}$ to be a proper subset of the set of all e-variables for $\gP$. For later use, for each $x \in \gX$, we also define the function $E_{x}: \Theta \to [0, \infty]$ by $E_{x}(\theta) := E(\theta, x)$.

We consider two methods for constructing test supermartingales. For each $\theta \in \Theta$, we can define a corresponding test supermartingale $(M_n(\theta))_{n=0}^{\infty}$ by $M_0(\theta) := 1$ and $M_n(\theta) := \prod_{t=1}^{n}E_{\theta}(X_t)$. Let us also define $M_n(\theta, \omega) := \prod_{t=1}^{n}E_{\theta}(X_t(\omega))$. The method of mixtures uses an average (or mixture) of all of these ``constant'' test supermartingales. For any probability measure $\nu_1 \in \gM_1(\Theta)$, we define the mixture supermartingale $(\Mm_n)_{n=0}^{\infty}$ by
\begin{equation*}
\Mm_n := \int_{\Theta}M_n(\theta)\nu_1(d\theta) = \int_{\Theta}\prod_{t=1}^{n}E_{\theta}(X_t)\nu_1(d\theta)\,.
\end{equation*}
We will sometimes write $\Mm_n(\omega) := \int_{\Theta}M_n(\theta, \omega)\nu_1(d\theta)$. The second approach is called the plug-in method. For each $n \geq 1$, we choose a measurable function $\wh\theta_n: \gX^{n-1} \times [0,1] \to \Theta$ and we consider the $\gG_{n-1}$-measurable plug-in estimate $\wh\theta_n(X_1, \dots, X_{n-1}, Y_n)$. To save space, we will often write $\wh\theta_n$ instead of $\wh\theta_n(X_1, \dots, X_{n-1}, Y_n)$. In particular, whenever we write $E_{\wh\theta_n}(X_n)$, $\wh\theta_n$ should be thought of as the value $\wh\theta_n(X_1, \dots, X_{n-1}, Y_n)$, which means that $E_{\wh\theta_n}(X_n)$ is a non-negative measurable function on $\gX^n \times [0,1]^n$ (or just $\gX^n \times [0, 1]$). Sometimes we will write $\wh\theta_n(\omega) := \wh\theta_n(X_1(\omega), \dots, X_{n-1}(\omega), Y_n(\omega))$. For all $\hP \in \gP$ and all $n \geq 1$,
\begin{equation*}
\sE_{\hP}[E_{\wh\theta_n}(X_n)\mid \gG_{n-1}] \leq 1\,,
\end{equation*}
so $(E_{\wh\theta_n}(X_n))_{n=1}^{\infty}$ is a sequence of sequential e-variables for $\gP$. For a given sequence of plug-in estimates $(\wh\theta_n)_{n=1}^{\infty}$, the corresponding plug-in supermartingale $(\Mp_n)_{n=0}^{\infty}$ is defined by $\Mp_0 := 1$ and
\begin{equation*}
\Mp_n := \prod_{t=1}^{n}E_{\wh\theta_t}(X_t)\,,
\end{equation*}
for all $n \geq 1$. Sometimes we will write $\Mp_n(\omega) := \prod_{t=1}^{n}E_{\wh\theta_t(\omega)}(X_t(\omega))$. Both the method of mixtures and the plug-in method can be subsumed into what we will call the method of predictable mixtures. For $n = 1$, we choose any probability measure $\nu_1 \in \gM_1(\Theta)$. For all $n \geq 2$, we choose a probability kernel $\nu_n: \gX^{n-1} \times \gB(\Theta) \to [0, 1]$. We call $(\nu_n)_{n=1}^{\infty}$ a predictable sequence of probability kernels. By Tonelli's theorem, for all $\hP \in \gP$ and all $n \geq 1$,
\begin{equation*}
\sE_{\hP}\bigg[\int_{\Theta}E_{\theta}(X_n)\nu_n(X_{1:n-1}, d\theta) ~\bigg\vert ~\gG_{n-1}\bigg] = \sE_{\hP}\bigg[\int_{\Theta}E_{\theta}(X_n)\nu_n(X_{1:n-1}, d\theta) ~\bigg\vert ~\gF_{n-1}\bigg] \leq 1\,,
\end{equation*}
so the sequence of predictable mixture e-variables is a sequence of sequential e-variables for $\gP$. To save space, we use the shorthand $\nu_n(d\theta)$ for $\nu_n(X_{1:n-1}, d\theta)$. For a given sequence $(\nu_n)_{n=1}^{\infty}$ of predictable probability kernels, we define what we call the predictable mixture supermartingale $(\Mpm_n)_{n=0}^{\infty}$ by $\Mpm_0 := 1$ and
\begin{equation}
\Mpm_n := \prod_{t=1}^{n}\int_{\Theta}E_{\theta}(X_t)\nu_t(d\theta)\,,\label{eqn:pred_mix}
\end{equation}
for all $n \geq 1$. To recover any given plug-in supermartingale, we can choose the predictable probability kernels to be Dirac distributions. If $\nu_1$ is given and for each $n \geq 2$, we define (when it exists) $\nu_n$ by
\begin{equation}
\nu_n(A) := \frac{\int_{A}M_{n-1}(\theta)\nu_1(d\theta)}{\int_{\Theta}M_{n-1}(\theta)\nu_1(d\theta)}\,,\label{eqn:nu_posterior}
\end{equation}
then it can be verified that $\Mpm_n = \Mm_n$ for all $n \geq 1$. Throughout the rest of the paper, unless stated otherwise, $\nu_n$ will always refer to the probability kernel in \eqref{eqn:nu_posterior}. If for each $\theta \in \Theta$, $E_{\theta}$ is a likelihood ratio, then $\nu_n$ coincides with the Bayesian posterior for some model. Due to their similarities with the Bayesian prior and posterior, we will often refer to $\nu_1$ and $\nu_n$ as the prior and the posterior respectively. We consider several plug-in strategies that are determined by the set $\gE_{\Theta}$ and a prior $\nu_1 \in \gM_1(\Theta)$ (which in turn determine the posterior $\nu_n$ for every $n > 1$). We refer to these plug-in strategies as Bayesian betting strategies. Let us fix any reference measure $\lambda$ on $\Theta$ such that $\nu_1$ is absolutely continuous with respect to $\lambda$. For each $n \geq 1$, if a maximizer of the posterior density with respect to $\lambda$ exists, we can take
\begin{equation}
\wh\theta_n \in \argmax_{\theta \in \Theta}\bigg\{\dd{}{\nu_n}{\lambda}(\theta)\bigg\}\,.\label{eqn:mode_plug}
\end{equation}
We call this the posterior mode plug-in. It may be the case that there exists no maximizer in \eqref{eqn:mode_plug}. In Section \ref{sec:mode_plug}, we define and consider a suitable sequence of approximate posterior mode plug-in estimates. The posterior mode plug-in is closely related to what we will call the maximum likelihood estimate (MLE) plug-in. We can express the posterior density as
\begin{equation}
\dd{}{\nu_n}{\lambda}(\theta) = \dd{}{\nu_1}{\lambda}(\theta)\frac{M_{n-1}(\theta)}{\int_{\Theta}M_{n-1}(\vartheta)\nu_1(d\vartheta)}\,.\label{eqn:post_density}
\end{equation}
Dropping the prior density from this expression, we define the MLE plug-in by
\begin{equation}
\wh\theta_n \in \argmax_{\theta \in \Theta}\{M_{n-1}(\theta)\}\,.\label{eqn:mle_plug}
\end{equation}
We call this the MLE plug-in because whenever $\gE_{\Theta}$ is a collection of likelihood ratio e-variables, $\wh\theta_n$ is a maximizer of a likelihood function. As with the mode plug-in, we will consider a sequence of approximate MLE plug-in estimates later on (cf. Section \ref{sec:mode_plug}). When $\Theta$ is a subset of a vector space, we can also consider the posterior mean plug-in sequence, which is defined by
\begin{equation}
\wh\theta_n := \int_{\Theta}\theta \nu_n(d\theta)\,.\label{eqn:mean_plug}
\end{equation}
Finally, we consider what we will call the posterior sampling plug-in. For each $n \geq 1$, we choose $\wh\theta_n: \gX^{n-1} \times [0, 1] \to \Theta$ such that the conditional (on $\gF_{n-1}$) law of $\wh\theta_n(X_1, \dots, X_{n-1}, Y_n)$ is $\nu_n$. In other words, $\wh\theta_n$ is a random draw from the posterior $\nu_n$. For a given prior $\nu_1 \in \gM_1(\Theta)$, the posterior sampling plug-in supermartingale can be informally related to the mixture supermartingale and the posterior mean plug-in supermartingale as follows. Suppose that for each $n \geq 1$ and $j \geq 1$, $\theta_{n}^{(j)}$ is a random draw from $\nu_n$, and consider $\prod_{t=1}^{n}\frac{1}{m}\sum_{j=1}^{m}E(\theta_t^{(j)}, X_t)$. At one extreme ($m = 1$), we recover the posterior sampling supermartingale, and at the other extreme ($m = \infty$), we recover the predictable mixture representation of the mixture supermartingale. Now suppose that we average parameters rather than e-variables, and consider $\prod_{t=1}^{n}E(\frac{1}{m}\sum_{j=1}^{m}\theta_t^{(j)}, X_t)$. At $m = 1$, we still recover the posterior sampling supermartingale, but now at $m = \infty$, we recover the posterior mean supermartingale.

Our aim is to construct test supermartingales that grow quickly under every alternative $\hQ \in \gQ$. The asymptotic growth rate of a test supermartingale $M_n$ against an alternative $\hQ \in \gQ$ is the limes inferior
\begin{equation}
\liminf_{n \to \infty}\frac{1}{n}\log M_n\,.\label{eqn:asymptotic_growth_rate}
\end{equation}
This is Definition 7.4 in \citet{ramdas2025hypothesis}. Against $\hQ$ means that the observations $(X_n)_{n=1}^{\infty}$ have common law $\hQ$. Here, and elsewhere in the paper, we define $\log(0) := -\infty$ and $\log(\infty) := \infty$. We also consider the asymptotic expected growth rate against $\hQ$, which (when it exists) is equal to
\begin{equation*}
\liminf_{n \to \infty}\frac{1}{n}\sE_{\hQ}[\log M_n]\,.
\end{equation*}
We conclude this section by introducing some final definitions and setting some expectations for the asymptotic (expected) growth rates that we should hope to achieve with either the method of mixtures or the plug-in method. Fix any $\theta \in \Theta$ and consider the test supermartingale $M_n(\theta)$, which is the plug-in supermartingale for the constant strategy $\wh\theta_n \equiv \theta$. A reasonable goal would be to achieve an asymptotic (expected) growth rate that matches that of the best constant betting strategy. If $\sE_{\hQ}[|\log E_{\theta}(X_1)|] < \infty$, then by the strong law of large numbers,
\begin{equation*}
\frac{1}{n}\log M_n(\theta) = \frac{1}{n}\sum_{t=1}^{n}\log E_{\theta}(X_t) \convas \sE_{\hQ}[\log E_{\theta}(X_1)]\,.
\end{equation*}
Similarly, $n^{-1}\sE_{\hQ}[\log M_n(\theta)] = \sE_{\hQ}[\log E_{\theta}(X_1)]$ for every $n \geq 1$. The quantity $\sE_{\hQ}[\log E_{\theta}(X_1)]$ is known as the e-power of the e-variable $E_{\theta}$ \citep{vovk2024nonparametric}. Therefore, a reasonable goal is to achieve an asymptotic (expected) growth rate equal to the supremum of the e-power over $\Theta$. We define the e-power function $\eta: \Theta \to [-\infty, \infty]$ by
\begin{equation}
\eta(\theta) := \sE_{\hQ}[\log E_{\theta}(X_1)]\,.\label{eqn:e-power}
\end{equation}
Here, and throughout the rest of the paper, we assume that the function $E: \Theta \times \gX \to [0, \infty]$ is chosen such that $\sE_{\hQ}[\log E_{\theta}(X_1)]$ exists (but may be infinite) for every $\theta \in \Theta$. Similarly, we call
\begin{equation*}
L_n(\theta) := \frac{1}{n}\sum_{t=1}^{n}\log E_{\theta}(X_t)
\end{equation*}
the empirical e-power of $\theta$. Let us define $\eta^* := \sup_{\theta \in \Theta}\eta(\theta)$ and $\eta^{\mathrm{ess}} := \esssup_{\nu_1}\eta$. It will be useful to consider certain superlevel sets of the e-power function. For any $\eps \geq 0$, we define
\begin{equation*}
\Theta_{\eps} := \{\theta \in \Theta: \eta(\theta) \geq \eta^* - \eps\}\,.
\end{equation*}
The set $\Theta_{\eps}$ contains all parameters that have almost maximal e-power. We also define
\begin{equation*}
\Theta_{\eps}^{\mathrm{ess}} := \{\theta \in \Theta: \eta(\theta) \geq \eta^{\mathrm{ess}} - \eps\}\,.
\end{equation*}
For a given $\eps \geq 0$, $\Theta_{\eps}^{\mathrm{ess}}$ contains all parameters for which the e-power is at most $\eps$ below the essential supremum of the e-power. We will occasionally make use of the numeraire e-variable $E^*$ \citep{larsson2025numeraire}. For a given null $\gP$ and any particular alternative $\hQ$, the numeraire is a $\hQ$-almost surely positive (and unique) e-variable for $\gP$, such that, for every other e-variable $E$ for $\gP$, $\sE_{\hQ}[E(X_1)/E^*(X_1)] \leq 1$.

\begin{remark}
The e-power function depends on the particular alternative $\hQ$. In the interest of having simple notation, we omit the dependence on $\hQ$ and just use $\eta$ to denote the e-power function. To save us from repeating ``for all $\hQ \in \gQ$'' lots of times, all of the assumptions and results in the rest of the paper are stated for a fixed $\hQ \in \gQ$. In other words, we focus on the limiting growth rates of mixture and plug-in supermartingales under any particular alternative.
\end{remark}

\section{Related work}
\label{sec:related}

\paragraph{Asymptotic growth rates of mixture and plug-in supermartingales.} The notion of asymptotic growth rate that we consider originates from a line of work on gambling systems, where a test supermartingale (or e-process) is replaced by the wealth process of a gambler betting in a repeated game. If the odds of the game are fair or unfavorable for the gambler, then the wealth of the gambler is a non-negative supermartingale. \citet{kelly1956new} showed that when the odds of the game are favorable, the wealth of the gambler can grow exponentially, and was thus led to propose the asymptotic log wealth as a criterion with which one can assess the quality of a betting strategy. Later, \citet{breiman1961optimal} showed that the log-optimal betting strategy, which  has maximal expected log wealth, also minimizes the limiting expected time at which the wealth first crosses a threshold (as the threshold grows to infinity). The criterion of growth rate optimality, or log-optimality, also appears in the literature on optimal portfolios for financial trading \citep{cover1984algorithm, cover1987log, long1990numeraire}. The proportion of wealth allocated to each stock can be updated at each step based on previous observations and the wealth of a portfolio can be viewed as a plug-in supermartingale for the null hypothesis that the market is not favorable for the investor. \citet{cover1991universal} proposed the universal portfolio, which achieves asymptotically optimal log wealth on every bounded sequence of observations. The wealth of the universal portfolio is a weighted average of the wealth achieved by every constant rebalanced portfolio, so it can be viewed as a mixture supermartingale for the null hypothesis that the market is not favorable. From the predictable mixture representation of the mixture supermartingale in \eqref{eqn:pred_mix} and the fact that the e-variables $E_{\theta}$ corresponding to the stock market are affine in $\theta$, the wealth of the universal portfolio can equivalently be viewed as a posterior mean plug-in supermartingale.

The asymptotic growth rate of a mixture or plug-in supermartingale can be studied using methods from information theory, such as the Minimum Description Length (MDL) principle \citep{grunwald2007minimum}. From this perspective, a test supermartingale corresponds to a code for the observations and the logarithm of a test supermartingale is its code length. The mixture supermartingale is called the Bayes code and a plug-in supermartingale is called a prequential (or plug-in) code \citep{rissanen1984universal, dawid1984present}. The difference between the expected code length of a given test supermartingale and that of the best constant plug-in supermartingale is called the redundancy or the regret. Since any test supermartingale with sublinear redundancy must have an asymptotic expected growth rate that matches that of the best constant plug-in supermartingale, one can use bounds on the redundancy to determine the asymptotic expected growth rates of various mixture and plug-in supermartingales. For instance, when the null is simple, the alternative is a finite-dimensional smoothly parameterized collection of distributions, and $\gE_{\Theta}$ is the set of likelihood ratio e-variables, the redundancy of the mixture supermartingale is of the order $\log n$ \citep{clarke1990information}. In the same setting, but where the alternative is an exponential family, the redundancy of a regularized MLE plug-in supermartingale is also of the order $\log n$ \citep{grunwald2005asymptotic}, though the leading constant may be worse than that achieved by the mixture supermartingale. We remark that there are several other popular MDL methods, such as two-part codes \citep{rissanen1978modeling} and normalized maximum likelihood codes \citep{shtarkov1987universal, rissanen1996fisher}, which do not correspond to mixture or plug-in supermartingales.

The asymptotic growth rates of mixture and plug-in supermartingales have also been investigated in the emerging literature on safe anytime-valid inference and hypothesis testing with e-values \citep{ramdas2023game, grunwald2024safe, ramdas2025hypothesis}.  The definitions of the asymptotic (expected) growth rate for a generic test supermartingale (or e-process) that we use come from Chapter 7 in \citet{ramdas2025hypothesis}. For the problem of testing a simple i.i.d. null against a parametric i.i.d. alternative, Proposition 7.14 and Corollary 7.15 in Chapter 7 of \citet{ramdas2025hypothesis} give sufficient conditions, on either the gradient of the log-likelihood ratio or the squared error of the plug-in estimate, under which the asymptotic expected growth rate of the plug-in supermartingale is equal to the supremum of the e-power. \citet{wang2026backtesting} use plug-in supermartingales fashioned from affine (in $\theta$) e-variables to construct backtesting statistics and provide several plug-in estimates for which, under various assumptions on the distribution of the observations, the asymptotic growth rate of the plug-in supermartingale is equal to the supremum of the e-power. \citet{waudbysmith2026instance} and \citet{agrawal2026cover} analyze the asymptotic growth rates of portfolio-based test supermartingales, which are products of affine (in $\theta$) e-variables, via their regret. \citet{waudbysmith2026instance} consider a general class of portfolio-based test supermartingales, and show that any plug-in supermartingale with sublinear regret has a growth rate equal to the supremum of the e-power. \citet{agrawal2026cover} consider tests for the mean of a bounded random variable, and propose portfolio-based mixture supermartingales that have logarithmic regret on every sequence of observations and iterated logarithmic regret almost surely. Similar techniques and ideas have appeared in numerous works on confidence sequences \citep{howard2021time, orabona2023tight, waudbysmith2024estimating, agrawal2026eventually}, although the asymptotic growth rate/log wealth is not always mentioned explicitly. \citet{ram2026betting} determine the optimal asymptotic growth rate of any e-process for testing a generic i.i.d. null against a generic i.i.d. alternative. In particular, the optimal (among all e-processes) asymptotic growth rate cannot always be achieved by a test supermartingale in the filtration $(\gG_{n})_{n=0}^{\infty}$. A particularly simple example can be found in the proof of Proposition 5.6 of \citet{ram2026betting}. This is one of the main reasons why we take the asymptotic growth rate of the best constant plug-in supermartingale as our point of reference.

\paragraph{Asymptotically optimal sequential testing with mixture and plug-in supermartingales.} As noted by \citet{breiman1961optimal}, the asymptotic growth rate of a test supermartingale (or e-process) is closely linked to the asymptotic (as $\alpha \downarrow 0$) expected stopping time of the level-$\alpha$ sequential test that rejects the null when that test supermartingale exceeds $1/\alpha$. Indeed, any level-$\alpha$ sequential test can be recovered by thresholding some e-process at $1/\alpha$ \citep{ramdas2025hypothesis} and it is possible to aggregate asymptotically optimal sequential tests into e-processes with an optimal asymptotic growth rate \citep{ram2026optimal}. As a result, sequential tests that threshold mixture or plug-in supermartingales, of which there are many, are relevant to the present paper. \citet{robbins1972class, robbins1974expected} introduced the plug-in method to sequential likelihood ratio testing, and showed that thresholding an MLE plug-in supermartingale yields an asymptotically optimal one-sided test for the mean of an exponential family. In the same setting, \citet{pollak1975approximations} give an asymptotic formula for the expected stopping time of a one-sided test that thresholds a mixture supermartingale. Building on work by \citet{pollak1999simple}, \citet{lorden2005nonanticipating} compared the asymptotic (as $\alpha \downarrow 0$) expected sample size of a plug-in stopping rule and a mixture stopping rule and found that, when testing the whether the mean of a Gaussian random variable is zero or not, the difference between the expected sample size of the mixture stopping rule and that of the plug-in stopping rule tends to a positive constant. Thus in some problems, mixture stopping rules can be asymptotically better than plug-in stopping rules, even when both achieve the asymptotically optimal expected sample size. Later, \citet{fellouris2013almost} studied the expected sample size of mixture stopping rules for finite, but otherwise quite generic, composite alternatives (a setting similar to the one we consider in Section \ref{sec:finite}). \citet{agrawal2026stopping} give a very general lower bound for the asymptotic expected stopping time of any family of level-$\alpha$ stopping rules and provide several results that relate the asymptotic growth rate of an e-process to the stopping time of a sequential test. In Section 4 of \citet{agrawal2026stopping} various examples are given in which stopping rules based on mixture supermartingales match this lower bound.

\paragraph{Posterior consistency and the consistency of Bayes estimates.} If the posterior eventually collapses to a point mass at a parameter $\theta^* \in \Theta$ that maximizes the e-power (if one exists), then one might expect that the asymptotic growth rate of the mixture supermartingale or any reasonable Bayesian plug-in supermartingale would be equal to the supremum of the e-power. If no such $\theta^*$ exists, one might instead require that the posterior probability of the set $\Theta_{\eps}$ (or perhaps $\Theta_{\eps}^{\mathrm{ess}}$) converges to one for every $\eps > 0$. Posterior consistency theorems give sufficient conditions under which this happens. To imagine how posterior consistency theorems apply to the problem described in Section \ref{sec:prelim}, it is helpful to consider the special case where the null is $\gP = \{\hP\}$, the alternative is a set $\gQ_{\Theta} = \{\hQ_{\theta}: \theta \in \Theta\}$ of probability distributions indexed by $\Theta$, and $E_{\theta}(x) = d\hQ_{\theta}/d\hP(x)$ is a likelihood ratio e-variable. In this case, the alternative can be viewed as a model and the posterior in \eqref{eqn:nu_posterior} is the usual Bayesian posterior for this model.

Doob's classical posterior consistency theorem states that if $\gQ_{\Theta}$ is identifiable, $\theta_0$ is a random draw from the prior and the common (conditional on $\theta_0$) law of $X_1, X_2, \dots$ is $\hQ_{\theta_0}$, then with prior probability one, the posterior collapses to a point mass at $\theta_0$ \citep{doob1949application, miller2018detailed}. Since we are interested in the asymptotic growth rate under any fixed alternative, as opposed to an alternative drawn from the prior, Doob's theorem, while elegant, is of limited use to us. \citet{freedman1963asymptotic} studied posterior consistency for finite and countable sample spaces and showed that, for any fixed $\theta_0 \in \Theta$, consistency of the posterior is equivalent to $\theta_0$ lying in the support of the prior whenever $\gX$ is finite or $\gX$ is countable and the prior is a tail-free process. \citet{schwartz1965bayes} introduced two conditions for posterior consistency (for a given $\theta_0 \in \Theta$) which are still used. The first condition, which plays a similar role to identifiability, is that $\theta_0$ is separated from the complement of every neighborhood $G$ of $\theta_0$ by a uniformly consistent test. The second is that, for every $\eps > 0$, the prior assigns positive mass to the sublevel sets $\{\theta \in \Theta: H(\hQ_{\theta_0}\mid\hQ_{\theta}) < \eps\}$ of the relative entropy. For the special case described in the preceding paragraph, these sublevel sets are almost exactly the same as the sets $\Theta_{\eps}$.

Posterior consistency has also been studied under model misspecification. In the special case described above, this is the situation in which $E_{\theta}(x) = d\hQ_{\theta}/d\hP(x)$ and the alternative is $\hQ \notin \gQ_{\theta}$. More generally, we can think of this as the situation in which the numeraire e-variable for testing $\gP$ against $\hQ$ is not contained in $\gE_{\Theta}$. In this situation, we can say that the posterior is consistent if the posterior probability of the set $\Theta_{\eps}$ (or perhaps $\Theta_{\eps}^{\mathrm{ess}}$) converges to one for every $\eps > 0$. For possibly misspecified models, \citet{berk1966limiting} showed that, under suitable regularity conditions, the posterior probability of any open set that contains $\Theta_0^{\mathrm{ess}}$ converges $\hQ$-almost surely to one. This is the most directly relevant classical reference to the present paper. Indeed, the standard conditions that we introduce in Section \ref{sec:standard_assumptions} are essentially the same as the conditions under which Berk studies the asymptotic behavior of the posterior, where the main difference is that we replace likelihoods or likelihood ratios by generic e-variables. The present paper can thus be thought of as an investigation into the asymptotic behavior of mixture and Bayesian plug-in supermartingales under the conditions introduced in \citet{berk1966limiting}. More modern references on posterior consistency for misspecified models, which require weaker but arguably more complicated conditions, include \citet{kleijn2006misspecification} and \citet{shalizi2009dynamics}. Finally, we highlight the work by \citet{miller2021asymptotic}, which studies consistency (as well as asymptotic normality and coverage) of generalized posteriors.

\section{Finite sets of e-variables}
\label{sec:finite}

We start by considering a simple setting in which the parameter space $\Theta$ is finite. In particular, let $\Theta = \{\theta_1, \dots, \theta_m\}$. The only other assumption we make is that, for each $\theta \in \Theta$, $\log E_{\theta}(X_1)$ is $\hQ$-integrable.

\begin{assumption}
\label{ass:finite_int}
For every $\theta \in \Theta$, $\sE_{\hQ}[|\log E_{\theta}(X_1)|] < \infty$.
\end{assumption}

For any arbitrary prior $\nu_1 \in \gM_1(\Theta)$, we determine the asymptotic (expected) growth rates of the mixture supermartingale and the posterior mode supermartingale. As one might expect, the asymptotic (expected) growth rate of both methods is equal to the essential supremum of the e-power. The purpose in proving these results is to showcase some ideas that we will use later on to analyze these methods in a more general setting.

\begin{proposition}
\label{pro:finite_mix_growth}
If Assumption \ref{ass:finite_int} is satisfied, then for any prior $\nu_1 \in \gM_1(\Theta)$,
\begin{equation*}
\frac{1}{n}\log \Mm_n \convas \eta^{\mathrm{ess}}\,, \qquad \lim_{n \to \infty}\frac{1}{n}\sE_{\hQ}[\log \Mm_n] = \eta^{\mathrm{ess}}\,.
\end{equation*}
\end{proposition}

\begin{proof}
The first step is to show that $n^{-1}\log \Mm_n$ is less than or equal to the essential supremum of the empirical e-power. Since $\Theta$ is finite, this is just the supremum of the empirical e-power over $\supp(\nu_1) = \{\theta \in \Theta: \nu_1(\{\theta\}) > 0\}$. For every $n \geq 1$,
\begin{equation}
\frac{1}{n}\log\Mm_n = \frac{1}{n}\log\sum_{j=1}^{m}\nu_1(\{\theta_j\})\prod_{t=1}^{n}E_{\theta_j}(X_t) \leq \max_{\theta \in \supp(\nu_1)}\frac{1}{n}\sum_{t=1}^{n}\log E_{\theta}(X_t) = \max_{\theta \in \supp(\nu_1)}L_n(\theta)\,.\label{eqn:finite_mix_1}
\end{equation}
The next step is to show that as $n$ tends to $\infty$, the essential supremum of the empirical e-power approaches $\eta^{\mathrm{ess}}$. The integrability condition in Assumption \ref{ass:finite_int} and the fact that $X_1, X_2, \dots$ are i.i.d. mean that the strong law of large numbers applies to the empirical e-power. In particular, for every $\theta \in \Theta$, $L_n(\theta) \convas \eta(\theta)$. Since $\Theta$ is finite, the convergence is actually uniform on $\Theta$ (cf. Lemma \ref{lem:as_lim_of_max}), so $\max_{\theta \in \Theta}|L_n(\theta) - \eta(\theta)| \convas 0$. As a result of this,
\begin{equation*}
\max_{\theta \in \supp(\nu_1)}L_n(\theta) \convas \max_{\theta \in \supp(\nu_1)}\eta(\theta)\,.
\end{equation*}
It now follows that, with $\hQ$-probability one,
\begin{equation*}
\limsup_{n \to \infty}\frac{1}{n}\log \Mm_n \leq \max_{\theta \in \supp(\nu_1)}\eta(\theta) = \eta^{\mathrm{ess}}\,.
\end{equation*}
Assumption \ref{ass:finite_int} also implies that the $L^1$ law of large numbers holds pointwise on $\Theta$. In particular, for each $\theta \in \Theta$, $\lim_{n \to \infty}\sE_{\hQ}[|L_n(\theta) - \eta(\theta)|] = 0$. Since $\Theta$ is finite, this also holds uniformly on $\Theta$ (cf. Lemma \ref{lem:l1_lim_of_max}), so
\begin{equation*}
\lim_{n \to \infty}\sE_{\hQ}[{\textstyle \max_{\theta \in \Theta}}|L_n(\theta) - \eta(\theta)|] = 0\,.
\end{equation*}
Combining this with \eqref{eqn:finite_mix_1}, we get
\begin{equation*}
\limsup_{n \to \infty}\frac{1}{n}\sE_{\hQ}[\log \Mm_n] \leq \limsup_{n \to \infty}\sE_{\hQ}[{\textstyle \max_{\theta \in \supp(\nu_1)}}L_n(\theta)] = \eta^{\mathrm{ess}}\,.
\end{equation*}
Lower bounding the asymptotic (expected) growth rate is much easier. Since $\Theta$ is finite, and by definition of the set $\Theta_{0}^{\mathrm{ess}}$, there must exist $\theta^* \in \Theta_{0}^{\mathrm{ess}}$ such that $\nu_1(\{\theta^*\}) > 0$. For every $n \geq 1$,
\begin{equation*}
\frac{1}{n}\log \Mm_n = \frac{1}{n}\log\sum_{j=1}^{m}\nu_1(\{\theta_j\})\prod_{t=1}^{n}E_{\theta_j}(X_t) \geq L_n(\theta^*) + \frac{1}{n}\log\nu_1(\{\theta^*\})\,.
\end{equation*}
Applying the strong law of large numbers to $L_n(\theta^*)$, we get, with $\hQ$-probability one,
\begin{equation*}
\liminf_{n \to \infty}\frac{1}{n}\log \Mm_n \geq \liminf_{n \to \infty}\bigg(L_n(\theta^*) + \frac{1}{n}\log\nu_1(\{\theta^*\})\bigg) = \eta(\theta^*) = \eta^{\mathrm{ess}}\,.
\end{equation*}
For the same point $\theta^* \in \Theta_0^{\mathrm{ess}}$, we also have
\begin{equation*}
\liminf_{n \to \infty}\frac{1}{n}\sE_{\hQ}[\log \Mm_n] \geq \liminf_{n \to \infty}\bigg(\sE_{\hQ}[L_n(\theta^*)] + \frac{1}{n}\log\nu_1(\{\theta^*\})\bigg) = \eta^{\mathrm{ess}}\,.
\end{equation*}
This concludes the proof.
\end{proof}

There are a few points to keep in mind. To upper bound the asymptotic growth rate of the mixture supermartingale, we first show that $n^{-1}$ times the logarithm of the mixture supermartingale is upper bounded by the essential supremum of the empirical e-power. We then use uniform laws of large numbers to show that this converges to $\eta^{\mathrm{ess}}$. Lower bounding the asymptotic growth rate requires weaker assumptions. We only require that the empirical e-power converges pointwise to the e-power at a single point in $\Theta$ that achieves (or nearly achieves) the essential supremum.

\begin{proposition}
\label{pro:finite_mode_growth}
Fix any prior $\nu_1 \in \gM_1(\Theta)$ and let $(\wh\theta_n)_{n=1}^{\infty}$ be the posterior mode plug-in defined in \eqref{eqn:mode_plug}, where $\lambda$ is the counting measure. If Assumption \ref{ass:finite_int} is satisfied, then
\begin{equation*}
\frac{1}{n}\log \Mp_n \convas \eta^{\mathrm{ess}}\,, \qquad \lim_{n \to \infty}\frac{1}{n}\sE_{\hQ}[\log \Mp_n] = \eta^{\mathrm{ess}}\,.
\end{equation*}
\end{proposition}

\begin{proof}
Since $\Theta$ is finite, Assumption \ref{ass:finite_int} tells us that $\log E_{\wh\theta_n}(X_n)$ is $\hQ$-integrable for every $n \geq 1$. In particular,
\begin{equation}
\sE_{\hQ}[|\log E_{\wh\theta_n}(X_n)|] \leq \sum_{j=1}^{m}\sE_{\hQ}[|\log E_{\theta_j}(X_1)|] < \infty\,.\label{eqn:finite_mode_1}
\end{equation}
For every $n \geq 1$,
\begin{equation}
\frac{1}{n}\log \Mp_n = \frac{1}{n}\sum_{t=1}^{n}\sE_{\hQ}[\log E_{\wh\theta_t}(X_t)\mid\gG_{t-1}] + \frac{1}{n}\sum_{t=1}^{n}(\log E_{\wh\theta_t}(X_t) - \sE_{\hQ}[\log E_{\wh\theta_t}(X_t)\mid\gG_{t-1}])\,.\label{eqn:finite_mode_2}
\end{equation}
Since $\Theta$ is finite, $\wh\theta_n$ always lies in the support of the prior. Therefore, the first term satisfies
\begin{equation}
\frac{1}{n}\sum_{t=1}^{n}\sE_{\hQ}[\log E_{\wh\theta_t}(X_t)\mid\gG_{t-1}] \leq \frac{1}{n}\sum_{t=1}^{n}\max_{\theta \in \supp(\nu_1)}\sE_{\hQ}[\log E_{\theta}(X_t)] = \eta^{\mathrm{ess}}\,.\label{eqn:finite_mode_3}
\end{equation}
The second term on the RHS of \eqref{eqn:finite_mode_2} is the average of a martingale difference sequence. We claim that this term converges almost surely to zero. This follows from a more general result that we will prove later on (cf. Lemma \ref{lem:plug_mds}), so we omit this step here. We can now conclude that, with $\hQ$-probability one,
\begin{equation*}
\limsup_{n \to \infty}\frac{1}{n}\log \Mp_n \leq \eta^{\mathrm{ess}}\,.
\end{equation*}
By \eqref{eqn:finite_mode_3}, we also have
\begin{equation*}
\limsup_{n \to \infty}\frac{1}{n}\sE_{\hQ}[\log \Mp_n] \leq \limsup_{n \to \infty}\frac{1}{n}\sum_{t=1}^{n}\sE_{\hQ}[\sE_{\hQ}[\log E_{\wh\theta_t}(X_t)\mid\gG_{t-1}]] \leq \eta^{\mathrm{ess}}\,.
\end{equation*}
We still need to lower bound the asymptotic growth rate of the plug-in supermartingale. We say that the posterior mode plug-in is consistent if the plug-in estimate $\wh\theta_n$ is eventually arbitrarily close to achieving the essential supremum of the e-power. We will first show that the posterior mode plug-in is consistent and then use this to lower bound the asymptotic growth rate of the plug-in supermartingale. To prove consistency, the idea is to show that the logarithm of the posterior density converges uniformly on $\Theta$ to a function that is proportional to the e-power function, which ensures that any posterior mode (any maximizer of the posterior density) is an approximate maximizer of the e-power function. In particular, we will show that for every $\theta \in \Theta$ such that $\eta(\theta) < \esssup_{\nu_1}\eta$, the posterior density decays exponentially as $\nu_{n+1}(\{\theta\}) \sim \exp(-n(\eta^{\mathrm{ess}} - \eta(\theta)))$. From the expression for the posterior in \eqref{eqn:nu_posterior}, and for every $\theta \in \supp(\nu_1)$,
\begin{equation*}
\frac{1}{n}\log \nu_{n+1}(\{\theta\}) = \frac{1}{n}\log\nu_1(\{\theta\}) + L_n(\theta) - \frac{1}{n}\log \Mm_n\,.
\end{equation*}
Since $\theta \in \supp(\nu_1)$, $n^{-1}\log \nu_1(\{\theta\}) \to 0$. By the strong law of large numbers, $L_n(\theta) \convas \eta(\theta)$. By Proposition \ref{pro:finite_mix_growth}, $-n^{-1}\log \Mm_n \convas -\eta^{\mathrm{ess}}$. Thus we have pointwise convergence on the support of $\nu_1$. In particular, for all $\theta \in \supp(\nu_1)$,
\begin{equation*}
\frac{1}{n}\log \nu_{n+1}(\{\theta\}) \convas \eta(\theta) - \eta^{\mathrm{ess}}\,.
\end{equation*}
As before, since $\Theta$ is finite, the convergence is actually uniform on $\supp(\nu_1)$ (cf. Lemma \ref{lem:as_lim_of_max}). Therefore,
\begin{equation*}
\max_{\theta \in \supp(\nu_1)}\bigg|\frac{1}{n}\log \nu_{n+1}(\{\theta\}) - \eta(\theta) + \eta^{\mathrm{ess}}\bigg| \convas 0\,.
\end{equation*}
Let us fix $\eps > 0$. Since $\Theta$ is finite, and by definition of the set $\Theta_{0}^{\mathrm{ess}}$, there must exist $\theta^* \in \Theta_{0}^{\mathrm{ess}}$ such that $\nu_1(\{\theta^*\}) > 0$. Since the posterior mode is always in the support of $\nu_1$, with $\hQ$-probability one, and for all sufficiently large $n \geq 1$,
\begin{align*}
\eta(\wh\theta_{n+1}) &= \frac{1}{n}\log \nu_{n+1}(\{\wh\theta_{n+1}\}) + \eta^{\mathrm{ess}} - \frac{1}{n}\log \nu_{n+1}(\{\wh\theta_{n+1}\}) + \eta(\wh\theta_{n+1}) - \eta^{\mathrm{ess}}\\
&> \frac{1}{n}\log \nu_{n+1}(\{\theta^*\}) + \eta^{\mathrm{ess}} - \frac{\eps}{2}\\
&> \eta(\theta^*) - \eps\,.
\end{align*}
This means that $\hQ(\wh\theta_n \in \Theta_{\eps}^{\mathrm{ess}}, ~\mathrm{ev}) = 1$, so the posterior mode plug-in is consistent. We use this consistency property to show that the asymptotic growth rate of the plug-in supermartingale is at least $\eta^{\mathrm{ess}}$. For every $n \geq 1$,
\begin{equation}
\frac{1}{n}\log \Mp_n = \frac{1}{n}\sum_{t=1}^{n}\one\{\wh\theta_t \notin \Theta_{\eps}^{\mathrm{ess}}\}\log E_{\wh\theta_t}(X_t) + \frac{1}{n}\sum_{t=1}^{n}\one\{\wh\theta_t \in \Theta_{\eps}^{\mathrm{ess}}\}\log E_{\wh\theta_t}(X_t)\,.\label{eqn:finite_mode_4}
\end{equation}
Since $\hQ(\wh\theta_n \in \Theta_{\eps}^{\mathrm{ess}}, ~\mathrm{ev}) = 1$, there exists a random variable $N$ such that, with $\hQ$-probability one, for all $n \geq N$,
\begin{equation*}
\frac{1}{n}\sum_{t=1}^{n}\one\{\wh\theta_t \notin \Theta_{\eps}^{\mathrm{ess}}\}\log E_{\wh\theta_t}(X_t) = \frac{1}{n}\sum_{t=1}^{N}\one\{\wh\theta_t \notin \Theta_{\eps}^{\mathrm{ess}}\}\log E_{\wh\theta_t}(X_t)\,.
\end{equation*}
By \eqref{eqn:finite_mode_1}, with $\hQ$-probability one, $\log E_{\wh\theta_n}(X_n)$ is finite for every $n \leq N$, which means that the first term on the RHS of \eqref{eqn:finite_mode_4} must converge $\hQ$-almost surely to zero. We rewrite the second term on the RHS of \eqref{eqn:finite_mode_4} as
\begin{align*}
\frac{1}{n}\sum_{t=1}^{n}\one\{\wh\theta_t \in \Theta_{\eps}^{\mathrm{ess}}\}\log E_{\wh\theta_t}(X_t) &= \frac{1}{n}\sum_{t=1}^{n}\one\{\wh\theta_t \in \Theta_{\eps}^{\mathrm{ess}}\}\sE_{\hQ}[\log E_{\wh\theta_t}(X_t)\mid \gG_{t-1}]\\
&+ \frac{1}{n}\sum_{t=1}^{n}\one\{\wh\theta_t \in \Theta_{\eps}^{\mathrm{ess}}\}(\log E_{\wh\theta_t}(X_t) - \sE_{\hQ}[\log E_{\wh\theta_t}(X_t)\mid \gG_{t-1}])\,.
\end{align*}
The limes inferior of the first term is at least $\min_{\theta \in \Theta_{\eps}^{\mathrm{ess}}}\eta(\theta)$. Since $\wh\theta_n$ is $\gG_{n-1}$-measurable, the second term is the average of another martingale difference sequence. Using the same truncation device as before (cf. Lemma \ref{lem:mds_slln}), we can show that it converges $\hQ$-almost surely to zero. Putting everything together, we have shown that for every $\eps > 0$, with $\hQ$-probability one,
\begin{equation*}
\liminf_{n \to \infty}\frac{1}{n}\log \Mp_n \geq \eta^{\mathrm{ess}} - \eps\,.
\end{equation*}
We conclude by lower bounding the asymptotic expected growth rate. For $n \geq 1$,
\begin{equation}
\frac{1}{n}\sE_{\hQ}[\log \Mp_n] = \frac{1}{n}\sum_{t=1}^{n}\sE_{\hQ}[\one\{\wh\theta_t \notin \Theta_{\eps}^{\mathrm{ess}}\}\log E_{\wh\theta_t}(X_t)] + \frac{1}{n}\sum_{t=1}^{n}\sE_{\hQ}[\one\{\wh\theta_t \in \Theta_{\eps}^{\mathrm{ess}}\}\log E_{\wh\theta_t}(X_t)]\,.\label{eqn:finite_mode_5}
\end{equation}
By Assumption \ref{ass:finite_int} and the fact that $\Theta$ is finite, $\max_{\theta \in \supp(\nu_1)}\sE_{\hQ}[|\log E_{\theta}(X_1)|] < \infty$. Since $\hQ(\wh\theta_n \in \Theta_{\eps}^{\mathrm{ess}}, ~\mathrm{ev}) = 1$, we have $\lim_{n \to \infty}\hQ(\wh\theta_n \in \Theta_{\eps}^{\mathrm{ess}}) = 1$. Therefore, by the tower rule,
\begin{equation*}
\liminf_{n \to \infty}\frac{1}{n}\sum_{t=1}^{n}\sE_{\hQ}[\one\{\wh\theta_t \notin \Theta_{\eps}^{\mathrm{ess}}\}\log E_{\wh\theta_t}(X_t)] \geq \liminf_{n \to \infty}-\frac{1}{n}\sum_{t=1}^{n}\hQ(\wh\theta_t \notin \Theta_{\eps}^{\mathrm{ess}})\max_{\theta \in \supp(\nu_1)}\sE_{\hQ}[|\log E_{\theta}(X_1)|] = 0\,.
\end{equation*}
Using the tower rule again, we get
\begin{equation*}
\liminf_{n \to \infty}\frac{1}{n}\sum_{t=1}^{n}\sE_{\hQ}[\one\{\wh\theta_t \in \Theta_{\eps}^{\mathrm{ess}}\}\log E_{\wh\theta_t}(X_t)] \geq \liminf_{n \to \infty}\frac{1}{n}\sum_{t=1}^{n}\hQ(\wh\theta_t \in \Theta_{\eps}^{\mathrm{ess}})\min_{\theta \in \Theta_{\eps}^{\mathrm{ess}}}\eta(\theta) \geq \eta^{\mathrm{ess}} - \eps\,.
\end{equation*}
Since $\eps > 0$ was arbitrary, we can conclude that
\begin{equation*}
\liminf_{n \to \infty}\frac{1}{n}\sE_{\hQ}[\log \Mp_n] \geq \eta^{\mathrm{ess}}\,.
\end{equation*}
This concludes the proof.
\end{proof}

We summarize the method of proof for the lower bound. We used a uniform strong law of large numbers for the empirical e-power to show that the logarithm of the posterior density converges uniformly on the support of the prior to a limiting function which is proportional to the e-power. Since the posterior mode is a maximizer of the posterior density, this means that it is also (eventually) an approximate maximizer of the e-power over the support of the prior. From this it follows that the posterior mode plug-in is consistent. To prove that consistency of the plug-in leads to a lower bound on the asymptotic growth rate, we used the fact that the logarithm of the plug-in e-variable $E_{\wh\theta_n}(X_n)$ is $\hQ$-almost surely finite for every $n \geq 1$. If we interpret $\Mp_n$ as the wealth of a gambler, this tells us that the gambler will not go bankrupt during the initial phase in which the plug-in estimate may lie outside the good set of parameters (or bets) $\Theta_{\eps}^{\mathrm{ess}}$. After this initial phase, the gambler only makes good bets, which means that the wealth of the gambler will eventually grow as roughly $\exp(n \eta^{\mathrm{ess}})$. Notice that we used the stronger condition $\max_{\theta \in \supp(\nu_1)}\sE_{\hQ}[|\log E_{\theta}(X_1)|] < \infty$ to show that the expected log wealth of the gambler is finite during the initial phase.

\section{The main setting}
\label{sec:berk}

We move on to the main setting in which we analyze the asymptotic growth rates of the method of mixtures and the various Bayesian plug-in estimates.

\subsection{The standard assumptions}
\label{sec:standard_assumptions}

We work in essentially the same setting in which \citet{berk1966limiting} studied the limiting behavior of the Bayesian posterior. The main difference is that we replace likelihoods (or likelihood ratios) with generic e-variables. First, we assume that the function $E: \Theta \times \gX \to [0, \infty]$ that determines the set $\gE_{\Theta}$ is continuous in $\theta$ for $\hQ$-almost every $x \in \gX$.
\begin{assumption}
\label{ass:cont}
For $\hQ$-almost every $x$, $E_{x}: \Theta \to [0, \infty]$ is continuous at every point $\theta \in \Theta$.
\end{assumption}
When $\Theta$ is finite and is equipped with the discrete topology, this assumption is trivially satisfied. Next, we make an integrability assumption that is analogous to Assumption \ref{ass:finite_int}.
\begin{assumption}
\label{ass:int}
For every $\theta \in \Theta$, there is a neighborhood $G$ of $\theta$ such that
\begin{equation*}
\sE_{\hQ}\bigg[\sup_{\vartheta \in G}|\log E_{\vartheta}(X_1)|\bigg] < \infty\,.
\end{equation*}
\end{assumption}
When $\Theta$ is finite, this is the same as Assumption \ref{ass:finite_int}, since in that case, $\{\theta\}$ is a neighborhood of $\theta$ for every $\theta \in \Theta$. Among other things, this assumption implies that every e-variable in $\gE_{\Theta}$ has finite e-power, so the e-power function $\eta$ is real-valued rather than extended real-valued. Assumption \ref{ass:int} also implies that, with $\hQ$-probability one, $\log E_{\theta}(X_1)$ is real-valued, which means that $L_n(\theta)$ is well-defined up to $\hQ$-null sets. Finally, we make a compactness assumption.
\begin{assumption}
\label{ass:comp}
For any real number $r$, there is a positive integer $m$ and a co-compact subset $A$ of $\Theta$ such that
\begin{equation*}
\sE_{\hQ}\bigg[\sup_{\theta \in A}L_m(\theta)\bigg] \leq r\,.
\end{equation*}
\end{assumption}
If $\Theta$ is compact, then this assumption is satisfied by taking $A = \emptyset$ for the co-compact subset. Thus we can view this as a compactness assumption that is a bit weaker than requiring that $\Theta$ is actually compact. Since a discrete space is compact if and only if it is finite, this assumption is trivially satisfied in the finite setting from Section \ref{sec:finite}.

\subsection{Properties of the e-power function}

If Assumptions \ref{ass:cont}, \ref{ass:int} and \ref{ass:comp} are satisfied, then the e-power function $\eta$ and its superlevel sets $\Theta_{\eps}$ and $\Theta_{\eps}^{\mathrm{ess}}$ have some useful properties. Lemma 1 from \citet{berk1966limiting} gives the following consequence of Assumption \ref{ass:int}.
\begin{lemma}[Lemma 1 in \citealp{berk1966limiting}]
\label{lem:berk_1}
Under Assumption \ref{ass:int}, if $A \subseteq \Theta$ is compact, then $\sE_{\hQ}[\sup_{\theta \in A}|\log E_{\theta}(X_1)|] < \infty$.
\end{lemma}
Lemma 2 in \citet{berk1966limiting} gives the following properties of $\eta$ and $\Theta_{\eps}$.
\begin{lemma}[Lemma 2 in \citealp{berk1966limiting}]
\label{lem:berk_2}
If Assumptions \ref{ass:cont}, \ref{ass:int} and \ref{ass:comp} are satisfied, then
\begin{enumerate}[(i)]
\item $\eta: \Theta \to \sR$ is continuous;
\item $\eta^*$ is finite;
\item $\Theta_{0}$ is non-empty;
\item The interior of $\Theta_{\eps}$ is non-empty for $\eps > 0$;
\item $\Theta_{\eps}$ is compact for every $\eps \geq 0$.
\end{enumerate}
\end{lemma}

One can verify that the sets $\Theta_{\eps}^{\mathrm{ess}}$ also satisfy properties (iii)-(v). It follows from Lemma \ref{lem:berk_2} that the standard assumptions imply that the parameter space $\Theta$ is locally compact. For any point $\theta \in \Theta$ and any $\delta > 0$, the continuity of $\eta$ means that the set $\eta^{-1}((\eta(\theta) - \delta, \eta(\theta) + \delta))$ is open in $\Theta$ and hence a neighborhood of $\theta$. For $\eps = \eta^* - \eta(\theta) + \delta$, $\eta^{-1}((\eta(\theta) - \delta, \eta(\theta) + \delta)) \subseteq \Theta_{\eps}$, which means that this neighborhood of $\theta$ has compact closure.

\subsection{Essential suprema of the e-power and the empirical e-power}

In the setting considered in Section \ref{sec:finite}, we could express $\eta^{\mathrm{ess}}$ as the supremum of $\eta$ over the support of the prior, which, when $\Theta$ is finite, is given by $\supp(\nu_1) = \{\theta \in \Theta: \nu_1(\{\theta\}) > 0\}$. For any $\nu \in \gM_1(\Theta)$, we define the support $\supp(\nu)$ of $\nu$ as
\begin{equation*}
\mathrm{supp}(\nu) := \{\theta \in \Theta: \nu(G) > 0 ~\text{for every neighborhood} ~G ~\text{of} ~\theta\}\,.
\end{equation*}

If Assumptions \ref{ass:cont}, \ref{ass:int} and \ref{ass:comp} are satisfied, then we can still express $\eta^{\mathrm{ess}}$ as the supremum of $\eta$ over $\supp(\nu_1)$ and we can also express the essential supremum of the empirical e-power as its supremum over $\supp(\nu_1)$. This is stated in the following lemma, which we prove in Appendix \ref{sec:esssup}.

\begin{lemma}
\label{lem:esssup_of_e}
If Assumptions \ref{ass:cont}, \ref{ass:int} and \ref{ass:comp} are satisfied, then, for every $\nu_1 \in \gM_1(\Theta)$,
\begin{equation*}
\eta^{\mathrm{ess}} = \sup_{\theta \in \supp(\nu_1)}\eta(\theta)\,, \qquad \esssup_{\nu_1}L_n = \sup_{\theta \in \supp(\nu_1)}L_n(\theta)\,.
\end{equation*}
\end{lemma}

\subsection{Uniform laws of large numbers on compact sets}

In the proofs of Proposition \ref{pro:finite_mix_growth} and Proposition \ref{pro:finite_mode_growth}, we used the fact that the empirical e-power converges uniformly to $\eta$ on $\Theta$. It turns out that under Assumptions \ref{ass:cont} and \ref{ass:int}, the empirical e-power still converges uniformly to $\eta$ on any compact subset of $\Theta$. For any compact subset $A \subseteq \Theta$, the trick is to view the map $\omega \mapsto \log E_{\theta}(X_t(\omega))$ as a random element that takes values in the Banach space $C_b(A)$ of all bounded, continuous, real-valued functions on $A$ with the supremum norm. The restriction of the empirical e-power to the set $A$ can then be viewed as the average of a sequence of i.i.d. $C_b(A)$-valued random elements to which laws of large numbers for Banach-valued random elements can be applied. The resulting uniform laws of large numbers are stated in the following lemma, which we prove in Appendix \ref{sec:banach_uniform_lln}.

\begin{lemma}
\label{lem:uniform_llns}
Suppose that Assumptions \ref{ass:cont} and \ref{ass:int} are satisfied. For any compact subset $A$ of $\Theta$, 
\begin{equation*}
\sup_{\theta \in A}|L_n(\theta) - \eta(\theta)| \convas 0\,, \qquad \lim_{n \to \infty}\sE_{\hQ}\bigg[\sup_{\theta \in A}|L_n(\theta) - \eta(\theta)|\bigg] = 0\,.
\end{equation*} 
\end{lemma}

\subsection{Uniform upper bounds for the empirical e-power}

The uniform laws of large numbers in Lemma \ref{lem:uniform_llns} allow us to upper bound the supremum of the empirical e-power over any compact subset of $\Theta$. To prove that the (essential) supremum of the empirical e-power over the entirety of $\Theta$ is at most the (essential) supremum of $\eta$, as we did in the proof of Proposition \ref{pro:finite_mix_growth}, we need a way to control the supremum of the empirical e-power over the remaining (possibly non-compact) portion of $\Theta$. Due to Assumption \ref{ass:comp}, we can find a co-compact set $A \subseteq \Theta$ such that, for some integer $m \geq 1$, $\sE_{\hQ}[\sup_{\theta \in A}L_m(\theta)] \leq \eta^*$. Following the approach taken by \citet{berk1966limiting}, for all $n \geq m$, $\sup_{\theta \in A}L_n(\theta)$ can be upper bounded by a U-statistic $U_n$ that converges to a (deterministic) limit $u \leq \eta^*$. This can, for instance, be used to show that the supremum of the empirical e-power is eventually arbitrarily close to or less than $\eta^*$. This is stated in the following rather cumbersome looking lemma, which is proved in Appendix \ref{sec:ustat}.

\begin{lemma}
\label{lem:co_compact_upper}
Suppose that Assumptions \ref{ass:int} and \ref{ass:comp} are satisfied and fix any $r \in \sR$. There exists an integer $m \geq 1$, a co-compact subset $A \subseteq \Theta$, a sequence of random variables $(U_n)_{n=1}^{\infty}$ and a real number $u \leq r$ such that $U_n$ converges $\hQ$-almost surely and in $L^1$ to $u$ and, with $\hQ$-probability one, $\sup_{\theta \in A}L_n(\theta) \leq U_n$ for all $n \geq m$.
\end{lemma}

We will use Lemma \ref{lem:co_compact_upper} in this form once in Section \ref{sec:mix}. On other occasions, we will use the following consequence of Lemma \ref{lem:co_compact_upper}, which is simpler to state.

\begin{corollary}
\label{cor:co_compact_upper}
If Assumptions \ref{ass:int} and \ref{ass:comp} are satisfied, then for every $r \in \sR$, there is a co-compact subset $A \subseteq \Theta$ such that,
\begin{equation*}
\limsup_{n \to \infty}\sE_{\hQ}\bigg[\sup_{\theta \in A}L_n(\theta)\bigg] \leq r\,,
\end{equation*}
and with $\hQ$-probability one,
\begin{equation*}
\limsup_{n \to \infty}\sup_{\theta \in A}L_n(\theta) \leq r\,.
\end{equation*}
\end{corollary}

Combining Lemma \ref{lem:uniform_llns} and Lemma \ref{lem:co_compact_upper}, we get a uniform upper bound for the empirical e-power.

\begin{corollary}
\label{cor:uniform_upper}
If Assumptions \ref{ass:cont}, \ref{ass:int} and \ref{ass:comp} are satisfied, then, with $\hQ$-probability one,
\begin{equation*}
\limsup_{n \to \infty}\sup_{\theta \in \Theta}L_n(\theta) \leq \eta^*\,.
\end{equation*}
\end{corollary}

Lemma \ref{lem:co_compact_upper} has other uses besides showing that the supremum of the empirical e-power is eventually finite. For instance, if we choose the co-compact set $A$ such that $r$ is sufficiently small, then we can argue that for all sufficiently large $n \geq 1$, any approximate maximizer of the empirical e-power must lie inside a compact subset of $\Theta$. We will use this later on to prove that the MLE and posterior mode plug-ins are consistent.

\subsection{Existence and consistency of the posterior}

In Section \ref{sec:prelim}, we defined the posterior $\nu_n$ via the expression in \eqref{eqn:nu_posterior} with the caveat ``when it exists''. Under assumptions \ref{ass:cont}, \ref{ass:int} and \ref{ass:comp}, it can happen that at some step $n \geq 1$, the denominator on the RHS of \eqref{eqn:nu_posterior} is equal to infinity with positive $\hQ$-probability, which means that the posterior defined by the expression in \eqref{eqn:nu_posterior} does not exist. Here, we define the posterior such that the situation in which the denominator in \eqref{eqn:nu_posterior} is zero or infinity is handled. For each $n \geq 2$, we define the posterior to be the probability kernel $\nu_n: \gX^{n-1} \times \gB(\Theta) \to [0,1]$ given by
\begin{equation}
\nu_n(x_{1:n-1}, A) := \left\{\begin{array}{cl}
\frac{\int_{A}\prod_{t=1}^{n-1}E_{\theta}(x_t)\nu_1(d\theta)}{\int_{\Theta}\prod_{t=1}^{n-1}E_{\theta}(x_t)\nu_1(d\theta)} & \text{if} ~\int_{\Theta}\prod_{t=1}^{n-1}E_{\theta}(x_t)\nu_1(d\theta) \in (0 ,\infty)\\
\nu_1(A) & \text{otherwise}
\end{array}\right.\,.\label{eqn:nu_posterior_2}
\end{equation}
In words, if the denominator $\int_{\Theta}\prod_{t=1}^{n-1}E_{\theta}(x_t)\nu_1(d\theta)$ in the usual expression for the posterior is not zero or infinity, then we define the posterior in the usual way. Otherwise, the posterior is equal to the prior. With this choice, for any round $n$ in which the usual posterior is not normalizable, the Bayesian plug-in strategies that use the posterior will revert to using the prior. We would like to show that, with $\hQ$-probability one, the posterior defined in \eqref{eqn:nu_posterior_2} is eventually the same as the one in \eqref{eqn:nu_posterior}. In other words, we would like to be able to show that the denominator, which is equal to $\Mm_{n-1}$, is eventually positive and finite. First, we show that when Assumption \ref{ass:int} is satisfied, $\Mm_n$ is $\hQ$-almost surely positive for every $n \geq 1$. When $\Mm_n$ is interpreted as the wealth of a gambler, this tells us that the gambler who follows the mixture strategy never goes bankrupt.
\begin{lemma}
\label{lem:mix_never_bankrupt}
If Assumption \ref{ass:int} is satisfied, then for every $\nu_1 \in \gM_1(\Theta)$, $\hQ(\forall n \geq 1, ~\Mm_n > 0) = 1$.
\end{lemma}
We give a proof in Appendix \ref{sec:posterior}. Combining this with Corollary \ref{cor:uniform_upper} gives us the following result.
\begin{corollary}
\label{cor:usual_posterior}
Fix any prior $\nu_1 \in \gM_1(\Theta)$. If Assumptions \ref{ass:cont}, \ref{ass:int} and \ref{ass:comp} are satisfied, then there exists a random variable $N: \Omega \to \sN$ such that, with $\hQ$-probability one, for all $n \geq N$ and all $A \in \gB(\Theta)$,
\begin{equation*}
\nu_n(X_{1:n-1}, A) = \frac{\int_{A}M_{n-1}(\theta)\nu_1(d\theta)}{\int_{\Theta}M_{n-1}(\theta)\nu_1(d\theta)}\,.
\end{equation*}
\end{corollary}

Thus the posterior in \eqref{eqn:nu_posterior_2} is eventually equivalent to the usual one. We give a proof in Appendix \ref{sec:posterior}. Note that when $\nu_n$ is defined via \eqref{eqn:nu_posterior_2}, it is no longer true in general that the mixture supermartingale $\Mm_n$ is equal to the predictable mixture supermartingale $\Mpm_n$ in \eqref{eqn:pred_mix}. However, if $\Mm_n$ is $\hQ$-almost surely positive and finite for every $n \geq 1$, then it is still true that, with $\hQ$-probability one, $\Mm_n = \Mpm_n$. Using the terminology of \citet{larsson2025numeraire}, we say that $\hQ$ is absolutely continuous with respect to the null, written as $\hQ \ll \gP$, if $\hQ$ does not assign positive probability to any event that is null under every $\hP \in \gP$. It turns out that if $\hQ \ll \gP$, then for every $n \geq 1$, the posterior $\nu_n$ defined in \eqref{eqn:nu_posterior_2} is $\hQ$-almost surely equal to the usual one.

\begin{lemma}
\label{lem:usual_posterior}
Fix any prior $\nu_1 \in \gM_1(\Theta)$. If Assumptions \ref{ass:cont}, \ref{ass:int} and \ref{ass:comp} are satisfied and $\hQ \ll \gP$, then, with $\hQ$-probability one, for all $n \geq 2$ and all $A \in \gB(\Theta)$,
\begin{equation*}
\nu_n(X_{1:n-1}, A) = \frac{\int_{A}M_{n-1}(\theta)\nu_1(d\theta)}{\int_{\Theta}M_{n-1}(\theta)\nu_1(d\theta)}\,.
\end{equation*}
\end{lemma}

We give a proof in Appendix \ref{sec:posterior}. We do not use the identity $\Mm_n = \Mpm_n$ to prove any of our main results, so the condition $\hQ \ll \gP$ is not required. Rather, it is a relatively simple sufficient condition under which we can compare the mixture supermartingale and the plug-in supermartingale by representing each of them as special cases of the predictable mixture supermartingale. We will see later on that the posterior sampling plug-in is consistent if the posterior itself is consistent in some sense. We say that $\nu_n$ is consistent if for every $\eps > 0$, with $\hQ$-probability one, $\lim_{n \to \infty}\nu_n(\Theta_{\eps}^{\mathrm{ess}}) = 1$. In our notation, the main theorem in \citet{berk1966limiting} tells us that $\nu_n$ is consistent whenever Assumptions \ref{ass:cont}, \ref{ass:int} and \ref{ass:comp} are satisfied.

\begin{lemma}[Main theorem in \citealp{berk1966limiting}]
\label{lem:consistent_posterior}
Suppose that Assumptions \ref{ass:cont}, \ref{ass:int} and \ref{ass:comp} are satisfied. For any prior $\nu_1 \in \gM_1(\Theta)$ and any $\eps > 0$, with $\hQ$-probability one,
\begin{equation*}
\lim_{n \to \infty}\nu_n(\Theta_{\eps}^{\mathrm{ess}}) = 1\,.
\end{equation*}
\end{lemma}

\subsection{Growth rates for consistent betting strategies}
\label{sec:consistency}

In Section \ref{sec:finite}, we proved that (when $\Theta$ is finite) the asymptotic (expected) growth rate of the posterior mode plug-in supermartingale is equal to $\eta^{\mathrm{ess}}$ by first showing that the posterior mode plug-in satisfies a consistency property and then determining the asymptotic (expected) growth rate of any consistent plug-in. We show that, to some extent, the same principle can be applied under Assumptions \ref{ass:cont}, \ref{ass:int} and \ref{ass:comp}. We consider a weak and a strong notion of consistency for plug-in estimates. We say that a plug-in $(\wh\theta_n)_{n=1}^{\infty}$ is weakly consistent (or just consistent) if, for every $\eps > 0$,
\begin{equation}
\lim_{n \to \infty}\hQ(\wh\theta_n \in \Theta_{\eps}) = 1\,.\label{eqn:weakly_consistent}
\end{equation}
We say that it is strongly consistent if, for every $\eps > 0$,
\begin{equation}
\hQ(\wh\theta_n \in \Theta_{\eps}, ~\mathrm{ev}) = 1\,.\label{eqn:strongly_consistent}
\end{equation}
Since we can (usually) only hope that a Bayesian plug-in estimate will converge to the best parameter in the support of the prior, we still say that, for instance, the posterior mode plug-in is weakly/strongly consistent if in \eqref{eqn:weakly_consistent} or \eqref{eqn:strongly_consistent}, the set $\Theta_{\eps}$ is replaced with $\Theta_{\eps}^{\mathrm{ess}}$. Like the standard notions of weak/strong consistency in estimation (see e.g. Section 1.15.2 in \citealp{serfling2009approximation}), weak/strong consistency of a plug-in is equivalent to weak/strong convergence of the plug-in estimate to the set $\Theta_{\eps}$. In particular, $(\wh\theta_n)_{n=1}^{\infty}$ is weakly consistent if and only if, for every $\eps > 0$,
\begin{equation*}
\one\{\wh\theta_n \in \Theta_{\eps}\} \convprob{\hQ} 1\,,
\end{equation*}
where $\convprob{\hQ}$ denotes convergence in $\hQ$-probability. Similarly, $(\wh\theta_n)_{n=1}^{\infty}$ is strongly consistent if and only if, for every $\eps > 0$,
\begin{equation*}
\one\{\wh\theta_n \in \Theta_{\eps}\} \convas 1\,.
\end{equation*}
Thus strong consistency implies weak consistency. Conversely, if a plug-in is weakly consistent and $\hQ(\wh\theta_n \in \Theta_{\eps})$ approaches one at a rate such that $\sum_{n=1}^{\infty}\hQ(\wh\theta_n \notin \Theta_{\eps}) < \infty$, then by the Borel-Cantelli lemma, it is also strongly consistent. In our proof of Proposition \ref{pro:finite_mode_growth}, we used the fact that when $\Theta$ is finite and Assumption \ref{ass:finite_int} is satisfied, every plug-in e-variable $E_{\wh\theta_n}(X_n)$ is $\hQ$-almost surely positive and finite. This allowed us to rewrite the logarithm of the plug-in supermartingale as the sum
\begin{equation*}
\log \Mp_n = \sum_{t=1}^{n}\log E_{\wh\theta_t}(X_t)\,.
\end{equation*}
As long as Assumption \ref{ass:int} is satisfied, this remains true.
\begin{lemma}
\label{lem:plug-in_finite}
If Assumption \ref{ass:int} is satisfied, then for any plug-in $(\wh\theta_n)_{n=1}^{\infty}$, $\hQ(\forall n \geq 1, |\log E_{\wh\theta_n}(X_n)| < \infty) = 1$.
\end{lemma}

We give a proof in Appendix \ref{sec:consistent_plugs}. In our proof of Proposition \ref{pro:finite_mode_growth}, we claimed that when $\Theta$ is finite and Assumption \ref{ass:finite_int} is satisfied,
\begin{equation*}
\frac{1}{n}\sum_{t=1}^{n}(\log E_{\wh\theta_t}(X_t) - \eta(\wh\theta_t)) \convas 0\,.
\end{equation*}
This is a special case of the following lemma, which we prove in Appendix \ref{sec:consistent_plugs}.
\begin{lemma}
\label{lem:plug_mds}
If Assumptions \ref{ass:cont}, \ref{ass:int} and \ref{ass:comp} are satisfied, then for any plug-in $(\wh\theta_n)_{n=1}^{\infty}$ and any compact subset $A \subseteq \Theta$,
\begin{equation}
\frac{1}{n}\sum_{t=1}^{n}\one\{\wh\theta_t \in A\}(\log E_{\wh\theta_t}(X_t) - \eta(\wh\theta_t)) \convas 0\,.\label{eqn:plug_mds}
\end{equation}
\end{lemma}
The main idea behind the proof is as follows. The fact that the plug-in estimates are predictable means that the LHS of \eqref{eqn:plug_mds} is the average of a martingale difference sequence. Since $A$ is compact and $X_1, X_2, \dots$ are i.i.d., Lemma \ref{lem:berk_1} tells us that this martingale difference sequence can be upper bounded, term by term, by an i.i.d. process with finite mean. This property allows us to use a truncation device from Theorem 2.19 of \citet{hall1980martingale} to show that the LHS of \eqref{eqn:plug_mds} converges almost surely to zero. Everything is now in place for us to prove that, when Assumptions \ref{ass:cont}, \ref{ass:int} and \ref{ass:comp} are satisfied, strong consistency leads to a lower bound for the asymptotic growth rate.

\begin{lemma}
\label{lem:as_consistent_growth}
Suppose that Assumptions \ref{ass:cont}, \ref{ass:int} and \ref{ass:comp} are satisfied. For any plug-in strategy $(\wh\theta_n)_{n=1}^{\infty}$ and any compact set $A \in \gB(\Theta)$, if $\hQ(\wh\theta_n \in A, ~\mathrm{ev}) = 1$, then with $\hQ$-probability one,
\begin{equation*}
\liminf_{n \to \infty}\frac{1}{n}\log \Mp_n \geq \inf_{\theta \in A}\eta(\theta)\,.
\end{equation*}
\end{lemma}

\begin{proof}
For any $n \geq 1$, we have
\begin{equation}
\frac{1}{n}\log \Mp_n = \frac{1}{n}\sum_{t=1}^{n}\one\{\wh\theta_t \notin A\}\log E_{\wh\theta_t}(X_t) + \frac{1}{n}\sum_{t=1}^{n}\one\{\wh\theta_t \in A\}\log E_{\wh\theta_t}(X_t)\,.\label{eqn:as_con_growth_1}
\end{equation}
Since $\hQ(\wh\theta_n \in A, ~\mathrm{ev}) = 1$, there is a random variable $N$ such that, with $\hQ$-probability one, for all $n \geq N$,
\begin{equation*}
\frac{1}{n}\sum_{t=1}^{n}\one\{\wh\theta_t \notin A\}\log E_{\wh\theta_t}(X_t) = \frac{1}{n}\sum_{t=1}^{N}\one\{\wh\theta_t \notin A\}\log E_{\wh\theta_t}(X_t)
\end{equation*}
By Lemma \ref{lem:plug-in_finite}, with $\hQ$-probability one, $\log E_{\wh\theta_n}(X_n)$ is finite for every $n \geq 1$. This means that the first term on the RHS of \eqref{eqn:as_con_growth_1} is equal to $n^{-1}$ times a finite sum, so it must converge $\hQ$-almost surely to zero. We rewrite the second term on the RHS of \eqref{eqn:as_con_growth_1} as
\begin{equation*}
\frac{1}{n}\sum_{t=1}^{n}\one\{\wh\theta_t \in A\}\log E_{\wh\theta_t}(X_t) = \frac{1}{n}\sum_{t=1}^{n}\one\{\wh\theta_t \in A\}\eta(\wh\theta_t) + \frac{1}{n}\sum_{t=1}^{n}\one\{\wh\theta_t \in A\}(\log E_{\wh\theta_t}(X_t) - \eta(\wh\theta_t))\,.
\end{equation*}
Since $\hQ(\wh\theta_n \in A, ~\mathrm{ev}) = 1$, $\one\{\wh\theta_n \in A\} \convas 1$. Therefore, with $\hQ$-probability one, the limes inferior of the first term on the RHS is at least $\inf_{\theta \in A}\eta(\theta)$. By Lemma \ref{lem:plug_mds}, the second term on the RHS converges $\hQ$-almost surely to zero. This gives us the lower bound that we wanted.
\end{proof}

\begin{remark}
\label{rem:consistent_growth_limsup}
A minor modification of the proof of Lemma \ref{lem:as_consistent_growth} gives us a similar upper bound for the asymptotic growth rate of a strongly consistent plug-in. In particular, with $\hQ$-probability one, $\limsup_{n \to \infty}n^{-1}\log \Mp_n \leq \sup_{\theta \in A}\eta(\theta)$.
\end{remark}

The same lower bound is not true for the asymptotic expected growth rate. With vanishingly small $\hQ$-probability, a strongly consistent plug-in estimate $\wh\theta_n$ can take values in a subset of the parameter space, say $A_n$, where the e-power is extremely low. If as $n$ tends to $\infty$, $\sup_{\theta \in A_n}\eta(\theta)$ diverges to $-\infty$ at a fast enough rate, then $\sE_{\hQ}[\log E_{\wh\theta_n}(X_n)]$ can diverge to $-\infty$. This issue can be rectified by imposing the following uniform integrability condition.

\begin{assumption}
\label{ass:plug_ui}
The sequence $(\log E_{\wh\theta_n}(X_n))_{n=1}^{\infty}$ is uniformly integrable.
\end{assumption}

A sufficient condition for Assumption \ref{ass:plug_ui} is that $\Theta$ is compact. In this case, Assumption \ref{ass:plug_ui} is implied by Lemma \ref{lem:berk_1}. Whenever Assumption \ref{ass:plug_ui} is satisfied, the following lemma can be used to lower bound the asymptotic expected growth rate of any consistent plug-in estimate. This time, we only require that the plug-in is weakly consistent.

\begin{lemma}
\label{lem:ex_consistent_growth}
Suppose that Assumptions \ref{ass:cont}, \ref{ass:int}, \ref{ass:comp} and \ref{ass:plug_ui} are satisfied. For any set $A \in \gB(\Theta)$, if $\lim_{n \to \infty}\hQ(\wh\theta_n \in A) = 1$, then
\begin{equation*}
\liminf_{n \to \infty}\frac{1}{n}\sE_{\hQ}[\log \Mp_n] \geq \inf_{\theta \in A}\eta(\theta)\,.
\end{equation*}
\end{lemma}

\begin{proof}
By Theorem 6.5.1 in \citet{resnick1999probability} (see also Lemma \ref{lem:ui_char}), the sequence $(\log E_{\wh\theta_n}(X_n))_{n=1}^{\infty}$ is uniformly integrable if and only if (i) $\sup_{n \geq 1}\sE_{\hQ}[|\log E_{\wh\theta_n}(X_n)|] < \infty$ and (ii) for every $\eps > 0$, there exists $\delta > 0$ such that $\hQ(B) < \delta$ implies that $\sup_{n \geq 1}\sE_{\hQ}[|\log E_{\wh\theta_n}(X_n)|\one\{B\}] < \eps$. By condition (i), we can use the tower rule to rewrite the expected growth rate as
\begin{equation}
\frac{1}{n}\sE_{\hQ}[\log \Mp_n] = \frac{1}{n}\sum_{t=1}^{n}\sE_{\hQ}[\one\{\wh\theta_t \in A\}\eta(\wh\theta_t)] + \frac{1}{n}\sum_{t=1}^{n}\sE_{\hQ}[\one\{\wh\theta_t \notin A\}\eta(\wh\theta_t)]\,.\label{eqn:ex_consistent_growth_1}
\end{equation}
The first term on the RHS of \eqref{eqn:ex_consistent_growth_1} can be lower bounded by
\begin{equation*}
\inf_{\theta \in A}\eta(\theta)\bigg(\frac{1}{n}\sum_{t=1}^{n}\hQ(\wh\theta_t \in A)\bigg)\,.
\end{equation*}
Since $\hQ(\wh\theta_n \in A) \to 1$, the limes inferior of the first term on the RHS of \eqref{eqn:ex_consistent_growth_1} must be at least $\inf_{\theta \in A}\eta(\theta)$. For any $\delta > 0$, we must have that $\hQ(\wh\theta_n \notin A) < \delta$ for all sufficiently large $n$. By condition (ii), the second term on the RHS of \eqref{eqn:ex_consistent_growth_1} must therefore converge to $0$.
\end{proof}

\section{The method of mixtures}
\label{sec:mix}

We determine the asymptotic (expected) growth rate of the mixture supermartingale under the conditions described in Section \ref{sec:standard_assumptions}. We then show that, its asymptotic (expected) growth rate is still at least $\eta^{\mathrm{ess}}$ under a much weaker prior-dependent integrability condition.

\subsection{Growth rates under the standard assumptions}

Under Assumptions \ref{ass:cont}, \ref{ass:int} and \ref{ass:comp}, and for every prior $\nu_1 \in \gM_1(\Theta)$, the asymptotic (expected) growth rate of the mixture supermartingale is equal to the essential supremum of the e-power.

\begin{theorem}
\label{thm:berk_mix_growth_rates}
Suppose that Assumptions \ref{ass:cont}, \ref{ass:int} and \ref{ass:comp} are satisfied. For every prior $\nu_1 \in \gM_1(\Theta)$,
\begin{equation*}
\lim_{n \to \infty}\frac{1}{n}\sE_{\hQ}[\log \Mm_n] = \eta^{\mathrm{ess}}\,, \qquad \frac{1}{n}\log \Mm_n \convas \eta^{\mathrm{ess}}\,.
\end{equation*}
\end{theorem}

\begin{proof}
Just as we did in the proof of Proposition \ref{pro:finite_mix_growth}, we can upper bound the growth rate at step $n$ by the essential supremum of the empirical e-power. In particular,
\begin{equation*}
\frac{1}{n}\log \Mm_n = \frac{1}{n}\log\int_{\Theta}\prod_{t=1}^{n}E_{\theta}(X_t)\nu_1(d\theta) \leq \frac{1}{n}\log\esssup_{\nu_1}\prod_{t=1}^{n}E_{\theta}(X_t) = \esssup_{\nu_1}L_n\,.
\end{equation*}
By the expression for the essential supremum of the empirical e-power in Lemma \ref{lem:esssup_of_e}, for any subset $A \subseteq \Theta$,
\begin{equation}
\esssup_{\nu_1}L_n = \sup_{\theta \in \supp(\nu_1)}L_n(\theta) = \max\bigg(\sup_{\theta \in \supp(\nu_1)\cap A}L_n(\theta), \sup_{\theta \in \supp(\nu_1)\cap A^{\mathsf{c}}}L_n(\theta)\bigg)\,.\label{eqn:berk_mix_1}
\end{equation}
By Lemma \ref{lem:co_compact_upper}, we can find an integer $m \geq 1$ and a co-compact subset $A \subseteq \Theta$ such that, with $\hQ$-probability one, $\sup_{\theta \in A}L_n(\theta) \leq U_n$ for all $n \geq m$, where $(U_n)_{n=1}^{\infty}$ is a sequence of random variables that converges $\hQ$-almost surely and in $L^1$ to a deterministic limit $u \leq \eta^{\mathrm{ess}}$. From this and \eqref{eqn:berk_mix_1}, for all $n \geq m$, we have
\begin{equation*}
\esssup_{\nu_1}L_n \leq \max\bigg(U_n, \sup_{\theta \in \supp(\nu_1) \cap A^{\mathsf{c}}}L_n(\theta)\bigg)\,. 
\end{equation*}
If we can show that each term inside the maximum on the RHS converges $\hQ$-almost surely and in $L^1$ to a deterministic limit that is less than or equal to $\eta^{\mathrm{ess}}$, then by Lemma \ref{lem:as_lim_of_max} and Lemma \ref{lem:l1_lim_of_max}, the asymptotic (expected) growth rate of the mixture supermartingale is at most $\eta^{\mathrm{ess}}$. This is the case for $U_n$, so we just need to consider the remaining term. We assume, as we may, that $\supp(\nu_1) \cap A^{\mathsf{c}}$ is non-empty. If it was empty, we could replace $A^{\mathsf{c}}$ with $A^{\mathsf{c}} \cup \{\theta_0\}$, where $\theta_0$ is any point in $\supp(\nu_1)$. By Lemma \ref{lem:measure_one_support}, $\supp(\nu_1)$ is closed. This means that $\supp(\nu_1)\cap A^{\mathsf{c}}$ is a closed subset of the compact set $A^{\mathsf{c}}$, so it must also be compact. Thus by the uniform laws of large numbers in Lemma \ref{lem:uniform_llns}, $\sup_{\theta \in \supp(\nu_1) \cap A^{\mathsf{c}}}L_n(\theta)$ converges $\hQ$-almost surely and in $L^1$ to $\sup_{\theta \in \supp(\nu_1) \cap A^{\mathsf{c}}}\eta(\theta)$, which is less than or equal to $\eta^{\mathrm{ess}}$ by Lemma \ref{lem:esssup_of_e}. Putting everything together, we can conclude that, with $\hQ$-probability one,
\begin{equation*}
\limsup_{n \to \infty}\frac{1}{n}\log \Mm_n \leq \eta^{\mathrm{ess}}\,,
\end{equation*}
and that
\begin{equation*}
\limsup_{n \to \infty}\frac{1}{n}\sE_{\hQ}[\log \Mm_n] \leq \eta^{\mathrm{ess}}\,.
\end{equation*}
To finish the proof, we need to lower bound the asymptotic (expected) growth rate. By definition of the essential supremum, for every $\eps > 0$, $\nu_1(\Theta_{\eps}^{\mathrm{ess}}) > 0$. Fix $\eps > 0$. By Lemma \ref{lem:berk_2}, $\Theta_{\eps/2}^{\mathrm{ess}}$ is compact, so Lemma \ref{lem:berk_1} tells us that $\sE_{\hQ}[\sup_{\theta \in \Theta_{\eps/2}^{\mathrm{ess}}}|\log E_{\theta}(X_1)|] < \infty$. In particular, for all $\theta \in \Theta_{\eps/2}^{\mathrm{ess}}$, $\sE_{\hQ}[|\log E_{\theta}(X_1)|] < \infty$, which means that $L_n(\theta) \convas \eta(\theta)$. By Fatou's lemma, with $\hQ$-probability one,
\begin{align*}
\liminf_{n \to \infty}\exp(n(\eps - \eta^{\mathrm{ess}}))\Mm_n &\geq \liminf_{n \to \infty}\int_{\Theta_{\eps/2}^{\mathrm{ess}}}\exp(n(\eps - \eta^{\mathrm{ess}} + L_n(\theta)))\nu_1(d\theta)\\
&\geq \int_{\Theta_{\eps/2}^{\mathrm{ess}}}\liminf_{n \to \infty}\exp(n(\eps - \eta^{\mathrm{ess}} + L_n(\theta)))\nu_1(d\theta) = \infty\,.
\end{align*}
This implies that $\hQ(\Mm_n \leq \exp(n(\eta^{\mathrm{ess}} - \eps)), ~\mathrm{i.o.}) = 0$, or equivalently, that with $\hQ$-probability one,
\begin{equation*}
\liminf_{n \to \infty}\frac{1}{n}\log \Mm_n \geq \eta^{\mathrm{ess}} - \eps\,.
\end{equation*}
Since $\eps$ was arbitrary, this gives the lower bound for the asymptotic growth rate that we wanted. Let us fix $\eps > 0$ and define the probability measure $\rho \in \gM_1(\Theta_{\eps}^{\mathrm{ess}})$ by $\rho(A) := \nu_1(A)/\nu_1(\Theta_{\eps}^{\mathrm{ess}})$ for all $A \in \gB(\Theta_{\eps}^{\mathrm{ess}})$. By Jensen's inequality,
\begin{align*}
\sE_{\hQ}[\log \Mm_n] &= \sE_{\hQ}\bigg[\log \int_{\Theta}\prod_{t=1}^{n}E_{\theta}(X_t)\nu_1(d\theta)\bigg]\\
&\geq \sE_{\hQ}\bigg[\log \int_{\Theta_{\eps}^{\mathrm{ess}}}\prod_{t=1}^{n}E_{\theta}(X_t)\nu_1(d\theta)\bigg]\\
&= \log \nu_1(\Theta_{\eps}^{\mathrm{ess}}) + \sE_{\hQ}\bigg[\log \int_{\Theta_{\eps}^{\mathrm{ess}}}\prod_{t=1}^{n}E_{\theta}(X_t)\rho(d\theta)\bigg]\\
&\geq \log \nu_1(\Theta_{\eps}^{\mathrm{ess}}) + \sE_{\hQ}\bigg[\int_{\Theta_{\eps}^{\mathrm{ess}}}\sum_{t=1}^{n}\log E_{\theta}(X_t)\rho(d\theta)\bigg]\,.
\end{align*}
Since (by Lemmas \ref{lem:berk_1} and \ref{lem:berk_2}), $\sE_{\hQ}[\sup_{\theta \in \Theta_{\eps}^{\mathrm{ess}}}|\log E_{\theta}(X_1)|] < \infty$, we can apply Fubini's theorem, which gives us
\begin{equation*}
\frac{1}{n}\sE_{\hQ}[\log \Mm_n] \geq \frac{1}{n}\log\nu_1(\Theta_{\eps}^{\mathrm{ess}}) + \frac{1}{n}\int_{\Theta_{\eps}^{\mathrm{ess}}}n\eta(\theta)\rho(d\theta) \geq \frac{1}{n}\log\nu_1(\Theta_{\eps}^{\mathrm{ess}}) + \eta^{\mathrm{ess}} - \eps\,.
\end{equation*}
Taking the limit as $n \to \infty$ gives us the lower bound for the asymptotic expected growth rate that we wanted.
\end{proof}

As a consequence of this and Lemma \ref{lem:esssup_of_e}, under Assumptions \ref{ass:cont}, \ref{ass:int} and \ref{ass:comp}, the asymptotic growth rate of the mixture supermartingale is equal to $\eta^*$ whenever the prior has full support.

\subsection{Growth rates under a generalized relative entropy condition}

Our proof of the lower bound for the asymptotic (expected) growth rate in Theorem \ref{thm:berk_mix_growth_rates} did not directly use any uniform laws of large numbers for the empirical e-power. Rather, we only required that the empirical e-power converges pointwise to $\eta$ for all $\theta \in \Theta_{\eps}^{\mathrm{ess}}$, for some $\eps > 0$ close to zero. This suggests that a similar argument may still work under weaker conditions than those imposed by Assumptions \ref{ass:cont}, \ref{ass:int} and \ref{ass:comp}. We show that the following condition is sufficient.

\begin{assumption}
\label{ass:int_geq_esssup}
The essential supremum of the e-power satisfies $\eta^{\mathrm{ess}} < \infty$ and there exists $\eps_0 > 0$ such that
\begin{equation*}
\int_{\Theta_{\eps_0}^{\mathrm{ess}}}\sE_{\hQ}[|\log E_{\theta}(X_1)|]\nu_1(d\theta) < \infty\,.
\end{equation*}
\end{assumption}

This condition is designed to be just strong enough such that, as in the proof of Theorem \ref{thm:berk_mix_growth_rates}, we still have $L_n(\theta) \convas \eta(\theta)$ for $\nu_1$-almost all $\theta \in \Theta_{\eps_0}^{\mathrm{ess}}$ and we can still apply Fubini's theorem to the empirical e-power.

\begin{theorem}
\label{thm:mix_geq_esssup}
For any prior $\nu_1$ such that Assumption \ref{ass:int_geq_esssup} is satisfied,
\begin{equation*}
\liminf_{n \to \infty}\frac{1}{n}\sE_{\hQ}[\log \Mm_n] \geq \eta^{\mathrm{ess}}\,.
\end{equation*}
In addition, with $\hQ$-probability one,
\begin{equation*}
\liminf_{n \to \infty}\frac{1}{n}\log \Mm_n \geq \eta^{\mathrm{ess}}\,.
\end{equation*}
\end{theorem}

The proof is more or less the same as the proof of the lower bound in Theorem \ref{thm:berk_mix_growth_rates}, and can be found in Appendix \ref{sec:mix_geq_proof}. The proof of the second claim is basically the same as the proof of Lemma 3 in \citet{shalizi2009dynamics}, which gives the limiting value of the marginal likelihood of a Bayesian model (with possibly non-i.i.d. observations). Instead of our Assumption \ref{ass:int_geq_esssup}, \citet{shalizi2009dynamics} uses an assumption that can be roughly translated to our setting as $L_n(\theta)$ converges almost surely to $\eta(\theta)$ for every $\theta \in \Theta$. Since we have i.i.d. observations, Assumption \ref{ass:int_geq_esssup} and the strong law of large numbers imply that $L_n(\theta)$ converges almost surely to $\eta(\theta)$ for $\nu_1$-almost all $\theta \in \Theta_{\eps_0}^{\mathrm{ess}}$, which is enough for the proof to go through.

If we also impose the condition that $\nu_1(\Theta_{\eps}) > 0$ for every $\eps > 0$, then by inspecting the proof of Theorem \ref{thm:mix_geq_esssup}, it is easy to see that the statement of Theorem \ref{thm:mix_geq_esssup} holds with $\eta^{\mathrm{ess}}$ replaced by $\eta^*$. As briefly discussed in Section \ref{sec:related}, this additional condition can be viewed as a generalization (from likelihood ratio e-variables to generic e-variables) of the condition from \citet{schwartz1965bayes} that the prior assigns positive mass to certain Kullback-Leibler neighborhoods. Indeed, this is one of the conditions used by \citet{miller2021asymptotic} to establish consistency of generalized posteriors.

\section{The posterior mode plug-in and the MLE plug-in}
\label{sec:mode_plug}

We consider the posterior mode plug-in and the MLE plug-in. Under only Assumptions \ref{ass:cont}, \ref{ass:int} and \ref{ass:comp}, an exact posterior mode or MLE may not exist, so we start by defining sequences of approximate posterior modes and approximate MLEs. We show that, under the conditions described in Section \ref{sec:standard_assumptions}, an approximate MLE plug-in is strongly consistent and an approximate posterior mode plug-in is strongly consistent whenever the density of the prior is bounded. Using results from Section \ref{sec:consistency}, we then determine the asymptotic growth rates of the corresponding plug-in supermartingales.

\subsection{Approximate posterior modes and approximate MLEs}
\label{sec:approx_mode_mle}

We construct a sequence of approximate MLEs and then use the same idea to construct a sequence of approximate posterior modes. If it exists, the exact MLE plug-in estimate $\wh\theta_n$ satisfies $L_{n-1}(\wh\theta_n) \geq \sup_{\theta \in \Theta}L_{n-1}(\theta)$. For a given error sequence $\eps_n \downarrow 0$, we call a sequence $(\wh\theta_n)_{n=1}^{\infty}$ of plug-in estimates an approximate MLE plug-in if, with $\hQ$-probability one, for all sufficiently large $n$,
\begin{equation}
L_{n-1}(\wh\theta_n) > \sup_{\theta \in \Theta}L_{n-1}(\theta) - \eps_n\,.\label{eqn:approx_mle}
\end{equation}
We show that when Assumptions \ref{ass:cont}, \ref{ass:int} and \ref{ass:comp} are satisfied, an approximate MLE plug-in can be constructed. We fix a point $\theta_0 \in \Theta$ and a sequence $(\eps_n)_{n=2}^{\infty}$ such that $\eps_n \downarrow 0$ and $\eps_n > 0$. If one exists, a point $\theta_0$ such that $E_{\theta_0}(x) \equiv 1$ could be a suitable choice. Since $\Theta$ is a Polish space, we can find a countable dense subset $D := \{\theta_1, \theta_2, \dots \} \subseteq \Theta$. The idea is that at every step $n$ in which the supremum of the empirical e-power $L_{n-1}$ is finite, we set $\wh\theta_n$ to be the first $\eps_n$-approximate maximizer of $L_{n-1}$ that occurs in $D$. At every other step, we set $\wh\theta_n = \theta_0$. We define this approximate MLE plug-in sequence more precisely as follows. For $n = 1$, let $\wh\theta_1 := \theta_0$. For each $n \geq 2$, let us define the random variable
\begin{equation*}
k_n := \one\{{\textstyle\sup_{k \geq 1}}L_{n-1}(\theta_k) < \infty\}\min\{k \geq 1: L_{n-1}(\theta_k) > {\textstyle\sup_{k^{\prime} \geq 1}}L_{n-1}(\theta_{k^{\prime}}) - \eps_n\}\,.
\end{equation*}
For all $n \geq 2$, let $\wh\theta_n := \theta_{k_n}$. Under Assumption \ref{ass:cont}, with $\hQ$-probability one, the map $\theta \mapsto L_n(\theta)$ is continuous on $\Theta$, which means that $\sup_{\theta \in D}L_n(\theta) = \sup_{\theta \in \Theta}L_n(\theta)$. By Corollary \ref{cor:uniform_upper}, with $\hQ$-probability one, $\sup_{\theta \in \Theta}L_n(\theta)$ is eventually finite. Therefore, the sequence $(\wh\theta_n)_{n=1}^{\infty}$ is indeed an approximate MLE plug-in. Let us now consider the posterior mode plug-in. We fix any reference measure $\lambda$ on $(\Theta, \gB(\Theta))$ and fix a version of the prior density, which we denote by $d\nu_1/d\lambda$. We introduce the notation
\begin{equation*}
f_n(\theta) := \frac{1}{n}\log\dd{}{\nu_1}{\lambda}(\theta) + L_{n}(\theta)\,,
\end{equation*}
for the logarithm of the unnormalized posterior density (scaled by the sample size). We prove in Lemma \ref{lem:finite_empirical_e} that $\hQ(\forall n \geq 1, \forall \theta \in \Theta, |L_n(\theta)| < \infty) = 1$, so $f_n(\theta)$ is well-defined even when the prior density is equal to zero or infinity. For a given error sequence $\eps_n \downarrow 0$, we call $(\wh\theta_n)_{n=1}^{\infty}$ an approximate posterior mode plug-in if, with $\hQ$-probability one, for all sufficiently large $n$,
\begin{equation}
f_{n-1}(\wh\theta_n) > \sup_{\theta \in \Theta}f_{n-1}(\theta) - \eps_n\,.\label{eqn:approx_mode}
\end{equation}
As we did with the MLE, we will fix a countable subset $D$ of the parameter space, and then take $\wh\theta_n$ to be the first element in $D$ that is within $\eps_n$ of the supremum of $f_{n-1}(\theta)$, or a default parameter if the supremum of $f_{n-1}(\theta)$ is infinite. If the prior density is unbounded above, then the supremum of $f_n$ over $\Theta$ may be infinite for every $n$, which means that $\wh\theta_n$ will be equal to the default parameter for every $n$. For this reason, we assume that the prior density is bounded above.
\begin{assumption}
\label{ass:bounded_density}
There exists a real number $M > 0$ such that for all $\theta \in \Theta$, $\dd{}{\nu_1}{\lambda}(\theta) \leq M$.
\end{assumption}

We show that when Assumptions \ref{ass:cont}, \ref{ass:int}, \ref{ass:comp} and \ref{ass:bounded_density} are satisfied, an approximate posterior mode plug-in can be constructed. We fix a point $\theta_0 \in \Theta$ and an error sequence $(\eps_n)_{n=2}^{\infty}$ such that $\eps_n \downarrow 0$ and $\eps_n > 0$. Since the prior density is not necessarily continuous, the choice of the countable subset $D \subset \Theta$ requires a bit more care. Consider, for instance, the case where $\Theta = [0,1]$, $\nu_1$ is the uniform distribution on $[0,1]$ and $\lambda = \nu_1$, and suppose that we take $D = \sQ \cap [0,1]$. Since $\nu_1(D) = 0$, $d\nu_1/d\lambda(\theta) = \one\{\theta \notin D\}$ is a version of the prior density such that $\sup_{\theta \in D}\log d\nu_1/d\lambda(\theta) = -\infty$. To avoid this situation, we specify $D$ after the version of $d\nu_1/d\lambda$ has been fixed. For each positive rational number $q$, define the set $T_{q} := \{\theta \in \Theta: d\nu_1/d\lambda(\theta) > q\}$. Since every subspace of a Polish space is separable (cf. Lemma \ref{lem:sub_sep}), we can find a countable dense subset $D_q$ of $T_q$. We set $D := \cup_{q \in \sQ_{>0}}D_q$. Enumerating $D$ as $D = \{\theta_k: k \in \sN\}$, we can now define an approximate posterior mode plug-in sequence. For $n = 1$, let $\wh\theta_1 := \theta_0$. For each $n \geq 2$, let us define the random variable
\begin{equation*}
m_n := \one\{{\textstyle\sup_{k \geq 1}}f_{n-1}(\theta_k) < \infty\}\min\{k \geq 1: f_{n-1}(\theta_k) > {\textstyle\sup_{k^{\prime} \geq 1}}f_{n-1}(\theta_{k^{\prime}}) - \eps_n\}\,.
\end{equation*}
For all $n \geq 2$, let $\wh\theta_n := \theta_{m_n}$. We verify that, for all sufficiently large $n$, $(\wh\theta_n)_{n=1}^{\infty}$ satisfies \eqref{eqn:approx_mode}. Fix any point $\theta \in \Theta$ such that $d\nu_1/d\lambda(\theta) > 0$. For any $0 < q < d\nu_1/d\lambda(\theta)$, with $\hQ$-probability one,
\begin{equation*}
\sup_{\vartheta \in D}f_n(\vartheta) \geq \frac{1}{n}\log q + \sup_{\vartheta \in D_q}L_n(\vartheta) \geq \frac{1}{n}\log q + L_n(\theta)\,,
\end{equation*}
where we used continuity of $L_n$ on $T_q$ (due to Assumption \ref{ass:cont}). Since $q$ was arbitrary, it follows that $\sup_{\vartheta \in D}f_n(\vartheta) \geq f_n(\theta)$. If $d\nu_1/d\lambda(\theta) = 0$, then $f_n(\theta) = -\infty$. Thus we have shown that $\sup_{\theta \in D}f_n(\theta) \geq \sup_{\theta \in \Theta}f_n(\theta)$. By Corollary \ref{cor:uniform_upper} and Assumption \ref{ass:bounded_density}, $\sup_{\theta \in \Theta}f_n(\theta)$ is eventually finite. Therefore, $(\wh\theta_n)_{n=1}^{\infty}$ is an approximate posterior mode plug-in.

\begin{remark}
The approximate MLE and the approximate posterior mode plug-in constructed here do not lend themselves readily to computation. For specific problems of interest, where additional boundedness, compactness or continuity conditions are satisfied, it may be possible to come up with a more practical approximate MLE or posterior mode plug-in estimate. As long as, with $\hQ$-probability one, the inequality in either \eqref{eqn:approx_mle} or \eqref{eqn:approx_mode} holds for all sufficiently large $n$, the results in later subsections hold without alteration for any other approximate MLE or posterior mode plug-in.
\end{remark}

\subsection{Consistency}

We show that under the standard assumptions, any approximate MLE plug-in is strongly consistent.

\begin{lemma}
\label{lem:berk_mle_consistency}
Suppose that Assumptions \ref{ass:cont}, \ref{ass:int} and \ref{ass:comp} are satisfied. If $(\wh\theta_n)_{n=1}^{\infty}$ is an approximate MLE plug-in, then for every $\eps > 0$, $\hQ(\wh\theta_n \in \Theta_{\eps}, ~\mathrm{ev}) = 1$. 
\end{lemma}

We give the full proof in Appendix \ref{sec:mle_cons}, but we sketch the main argument here. The first step is to show that with $\hQ$-probability one, $\liminf_{n \to \infty}L_n(\wh\theta_{n+1})$ is greater than or equal to $\eta^*$. Fix $\eps > 0$. By Corollary \ref{cor:co_compact_upper}, there exists a co-compact set $A \subseteq \Theta$ such that
\begin{equation*}
\limsup_{n \to \infty}\sE_{\hQ}[{\textstyle \sup_{\theta \in A}}L_n(\theta)] < \eta^* - \eps\,,
\end{equation*}
and, with $\hQ$-probability one,
\begin{equation*}
\limsup_{n \to \infty}\sup_{\theta \in A}L_n(\theta) < \eta^* - \eps\,.
\end{equation*}
For any $\theta \in A$,
\begin{equation*}
\eta(\theta) = \limsup_{n \to \infty}\sE_{\hQ}[L_n(\theta)] \leq \limsup_{n \to \infty}\sE_{\hQ}[{\textstyle \sup_{\theta \in A}}L_n(\theta)] < \eta^* - \eps\,,
\end{equation*}
which means that $\theta \notin \Theta_{\eps}$. Therefore, $\Theta_{\eps} \subseteq A^{\mathsf{c}}$. With $\hQ$-probability one, for all sufficiently large $n$, $\wh\theta_{n+1}$ is an $\eps_{n+1}$-approximate maximizer of $L_n$, so
\begin{equation*}
L_n(\wh\theta_{n+1}) > \sup_{\theta \in A^{\mathsf{c}}}L_n(\theta) - \eps_{n+1} \geq \sup_{\theta \in A^{\mathsf{c}}}\eta(\theta) - \sup_{\theta \in A^{\mathsf{c}}}|L_n(\theta) - \eta(\theta)| - \eps_{n+1}\,.
\end{equation*}
Since $\Theta_{\eps} \subseteq A^{\mathsf{c}}$ and $\eps_n \downarrow 0$, with $\hQ$-probability one, $\liminf_{n \to \infty}L_n(\wh\theta_{n+1})$ must be at least $\eta^*$. For large enough $n$, $\eta^*$ is strictly greater than $\sup_{\theta \in A}L_n(\theta)$, which means that $\wh\theta_{n+1}$ is in $A^{\mathsf{c}}$. Thus with $\hQ$-probability one, and for all large enough $n$,
\begin{equation*}
\eta(\wh\theta_{n+1}) \geq L_n(\wh\theta_{n+1}) - \sup_{\theta \in A^{\mathsf{c}}}|L_n(\theta) - \eta(\theta)| \geq \eta^* - \eps\,.
\end{equation*}
Hence, with $\hQ$-probability one, for all sufficiently large $n$, $\wh\theta_n \in \Theta_{\eps}$. As long as the prior density is upper bounded, we can extend this argument to prove that the posterior mode plug-in is also strongly consistent.

\begin{lemma}
\label{lem:berk_mode_consistency}
Suppose that Assumptions \ref{ass:cont}, \ref{ass:int}, \ref{ass:comp} and \ref{ass:bounded_density} are satisfied. If $(\wh\theta_n)_{n=1}^{\infty}$ is an approximate posterior mode plug-in, then for every $\eps > 0$, $\hQ(\wh\theta_n \in \Theta_{\eps}^{\mathrm{ess}}, ~\mathrm{ev}) = 1$. 
\end{lemma}

The proof is the same as the proof of Lemma \ref{lem:berk_mle_consistency}, except we also need to deal with the logarithm of the prior density. We sketch the main argument here. The full proof is in Appendix \ref{sec:mode_cons}. The first step is to show that, with $\hQ$-probability one, $\liminf_{n \to \infty}f_n(\wh\theta_{n+1})$ is greater than or equal to $\eta^{\mathrm{ess}}$. In the proof of Lemma \ref{lem:berk_mle_consistency}, we used the fact that $L_n$ converges uniformly to $\eta$ on compact subsets of $\Theta$ to show that when $\wh\theta_n$ is an approximate MLE, $\liminf_{n \to \infty}L_n(\wh\theta_{n+1})$ is greater than or equal to $\eta^*$. Since $n^{-1}\log d\nu_1/d\lambda(\theta)$ may not converge uniformly to zero on an arbitrary compact subset of $\Theta$, the argument used in the proof of Lemma \ref{lem:berk_mle_consistency} needs to be modified slightly. For each $n \geq 1$, let us define the set $B_n := \{\theta \in \Theta: d\nu_1/d\lambda(\theta) \geq 1/n\}$. Since the prior density is at least $1/n$ on $B_n$,
\begin{equation*}
f_n(\wh\theta_{n+1}) > \sup_{\theta \in \Theta_{\eps}^{\mathrm{ess}}\cap B_n}f_n(\theta) - \eps_{n+1} \geq \sup_{\theta \in \Theta_{\eps}^{\mathrm{ess}}\cap B_n}L_n(\theta) - \frac{1}{n}\log n - \eps_{n+1}\,.
\end{equation*}
By Lemma \ref{lem:berk_2}, $\Theta_{\eps}^{\mathrm{ess}}$ is compact, so with $\hQ$-probability one,
\begin{equation*}
\liminf_{n \to \infty}f_n(\wh\theta_{n+1}) \geq \liminf_{n \to \infty}\sup_{\theta \in \Theta_{\eps}^{\mathrm{ess}}\cap B_n}\eta(\theta)\,.
\end{equation*}
Let us fix an arbitrary $\delta > 0$. By Lemma \ref{lem:esssup_of_e}, $\eta^{\mathrm{ess}} = \sup_{\theta \in \supp(\nu_1)}\eta(\theta)$. We can therefore find $\vartheta_1 \in \supp(\nu_1)$ such that $\eta(\vartheta_1) > \eta^{\mathrm{ess}} - \delta$. By Lemma \ref{lem:berk_2} again, $\eta$ is continuous, so we can find a neighborhood $V$ of $\vartheta_1$ such that for all $\theta \in V$,
\begin{equation*}
\eta(\theta) > \eta(\vartheta_1) - \delta > \eta^{\mathrm{ess}} - 2\delta\,.
\end{equation*}
Since $\vartheta_1$ is in the support of $\nu_1$, we must have $\nu_1(V) > 0$, which means that there must be a point $\vartheta_2 \in V$ such that $d\nu_1/d\lambda(\vartheta_2) > 0$. Hence, for sufficiently large $n$, $\vartheta_2 \in B_n$. For sufficiently small $\delta$, we also have $\vartheta_2 \in \Theta_{\eps}^{\mathrm{ess}}$. Since $\delta$ was arbitrary, we get $\liminf_{n \to \infty}\sup_{\theta \in \Theta_{\eps}^{\mathrm{ess}}\cap B_n}\eta(\theta) \geq \eta^{\mathrm{ess}}$. Putting everything together, with $\hQ$-probability one,
\begin{equation*}
\liminf_{n \to \infty}f_n(\wh\theta_{n+1}) \geq \eta^{\mathrm{ess}}\,.
\end{equation*}
The rest of the argument is similar to the argument in the proof of Lemma \ref{lem:berk_mle_consistency}. Using the same argument as before, we can find a co-compact set $A$ such that $\Theta_{\eps}^{\mathrm{ess}} \subseteq A^{\mathsf{c}}$ and, with $\hQ$-probability one, $\limsup_{n \to \infty}\sup_{\theta \in A}f_n(\theta) < \eta^{\mathrm{ess}} - \eps$. Hence, with $\hQ$-probability one, for all sufficiently large $n$, $f_n(\wh\theta_{n+1}) > \sup_{\theta \in A}f_n(\theta)$, which means $\wh\theta_{n+1} \in A^{\mathsf{c}}$. Thus with $\hQ$-probability one, and for all large enough $n$,
\begin{equation*}
\eta(\wh\theta_{n+1}) \geq f_n(\wh\theta_{n+1}) - \sup_{\theta \in A^{\mathsf{c}}}|\eta(\theta) - L_n(\theta)| - \frac{1}{n}\log M\,.
\end{equation*}
Since $A^{\mathsf{c}}$ is compact, we can conclude that, with $\hQ$-probability one, $\liminf_{n \to \infty}\eta(\wh\theta_n) \geq \eta^{\mathrm{ess}}$.

We have seen that if the prior density is unbounded, then it is generally not possible to construct an approximate posterior mode plug-in, which is to say, a plug-in sequence $(\wh\theta_n)_{n=1}^{\infty}$ that satisfies \eqref{eqn:approx_mode}. Setting this difficulty aside for a moment, one may wonder whether an upper bound for the prior density is necessary for the posterior mode to have this consistency property. Suppose that the prior density has a pole at some point $\vartheta \in \Theta$ (and define $\log d\nu_1/d\lambda(\vartheta) = \infty$). By Lemma \ref{lem:finite_empirical_e}, $L_n(\vartheta)$ is $\hQ$-almost surely finite for every $n \geq 1$, so $f_n(\vartheta) = \infty$ for every $n$. If we define $(\wh\theta_n)_{n=1}^{\infty}$ by $\wh\theta_n := \vartheta$, then $\wh\theta_n$ is an exact posterior mode for every $n \geq 1$. However, unless $\vartheta \in \Theta_{\eps}^{\mathrm{ess}}$ for every $\eps > 0$, the consistency property fails again. Note that if one is interested in the mixture supermartingale, there are situations in which it is desirable to use a prior with a pole \citep{robbins1972class, robbins1974expected}. We can conclude from this that the prior plays different roles for the mixture supermartingale and the posterior mode plug-in supermartingale.

\subsection{Asymptotic growth rates}

We can now prove that under the standard assumptions in Section \ref{sec:standard_assumptions}, any approximate MLE plug-in supermartingale has an asymptotic growth rate equal to $\eta^*$.

\begin{theorem}
\label{thm:berk_mle_growth}
Suppose that Assumptions \ref{ass:cont}, \ref{ass:int} and \ref{ass:comp} are satisfied. If $(\wh\theta_n)_{n=1}^{\infty}$ is any approximate MLE plug-in, then
\begin{equation*}
\frac{1}{n}\log \Mp_n \convas \eta^{*}\,.
\end{equation*}
If, in addition, Assumption \ref{ass:plug_ui} is satisfied, then
\begin{equation*}
\lim_{n \to \infty}\frac{1}{n}\sE_{\hQ}[\log \Mp_n] = \eta^*\,.
\end{equation*}
\end{theorem}

\begin{proof}
Fix $\eps > 0$. By Lemma \ref{lem:berk_2} and Lemma \ref{lem:berk_mle_consistency}, $\Theta_{\eps}$ is compact and $\hQ(\wh\theta_n \in \Theta_{\eps}, ~\mathrm{ev}) = 1$. All the conditions of Lemma \ref{lem:as_consistent_growth} are satisfied, so with $\hQ$-probability one,
\begin{equation*}
\liminf_{n \to \infty}\frac{1}{n}\log \Mp_n \geq \eta^* - \eps\,.
\end{equation*}
Since $\eps$ was arbitrary, we can conclude that the asymptotic growth rate is at least $\eta^*$. By a similar argument (see Remark \ref{rem:consistent_growth_limsup}), we also have a matching upper bound for the asymptotic growth rate. The limiting value of the expected growth rate is determined in the same way, except we use Lemma \ref{lem:ex_consistent_growth} instead of Lemma \ref{lem:as_consistent_growth}.
\end{proof}

By the same argument, we find that, as long as the density of $\nu_1$ is upper bounded, any approximate posterior mode plug-in supermartingale has an asymptotic growth rate equal to $\eta^{\mathrm{ess}}$.

\begin{theorem}
\label{thm:berk_mode_growth}
Suppose that Assumptions \ref{ass:cont}, \ref{ass:int}, \ref{ass:comp} and \ref{ass:bounded_density} are satisfied. If $(\wh\theta_n)_{n=1}^{\infty}$ is an approximate posterior mode plug-in, then with $\hQ$-probability one,
\begin{equation*}
\liminf_{n \to \infty}\frac{1}{n}\log \Mp_n \geq \eta^{\mathrm{ess}}\,.
\end{equation*}
If, in addition, Assumption \ref{ass:plug_ui} is satisfied, then
\begin{equation*}
\liminf_{n \to \infty}\frac{1}{n}\sE_{\hQ}[\log \Mp_n] \geq \eta^{\mathrm{ess}}\,.
\end{equation*}
\end{theorem}

The proof is basically the same as the proof of Theorem \ref{thm:berk_mle_growth}, so we omit it. Notice that we only obtain lower bounds for the asymptotic growth rate of a posterior mode plug-in supermartingale. It can happen that the asymptotic (expected) growth rate exceeds the essential supremum of the e-power. In fact, if $\Theta$ has infinite cardinality, then depending on which version of the prior density is used, under Assumptions \ref{ass:cont}, \ref{ass:int}, \ref{ass:comp} and \ref{ass:bounded_density}, the asymptotic growth rate of the posterior mode plug-in supermartingale can be equal to any value between $\eta^{\mathrm{ess}}$ and $\eta^*$. By Lemma \ref{lem:esssup_of_e}, if we use a prior with full support, then $\eta^{\mathrm{ess}} = \eta^*$ and the asymptotic (expected) growth rate is equal to $\eta^*$.

\section{The posterior mean plug-in}
\label{sec:mean_plug}

We consider the posterior mean plug-in. In order to define the mean of the posterior as the expected value of the identity map on $\Theta$, we need $\Theta$ to be a subset of a vector space so that we can define the integral of a $\Theta$-valued function. We assume that $\Theta$ is a suitable subset of a separable Banach space, which allows us to define the posterior mean via the Bochner integral. We give an example in which the standard assumptions from Section \ref{sec:standard_assumptions} are satisfied and yet the posterior mean plug-in is not consistent. We identify an additional sufficient condition for strong consistency of the posterior mean plug-in. We then determine the asymptotic growth rates of the corresponding plug-in supermartingales.

\subsection{Definition of the posterior mean plug-in}

For any probability measure $\nu \in \gM_1(\Theta)$, we would like to define the mean of $\nu$ as the integral of the identity map with respect to $\nu$. If we assume that $\Theta$ is a subset of a separable Banach space $(\gS, \|\cdot\|)$, then we can define the mean of $\nu$ via the Bochner integral, which, similarly to the Lebesgue integral, can be defined as the limit of a sequence of integrals of simple $\gS$-valued functions (see e.g. Section 11.8 in \citealp{aliprantis2006infinite}). By Theorem 11.44 in \citet{aliprantis2006infinite}, a measurable function $f: \Theta \to \gS$ is Bochner integrable if and only if
\begin{equation*}
\int_{\Theta}\|f(\theta)\|\nu(d\theta) < \infty\,,
\end{equation*}
where the LHS is the Lebesgue integral of the norm function $\theta \mapsto \|f(\theta)\|$. Thus for any $\nu \in \gM_1(\Theta)$ such that $\int_{\Theta}\|\theta\|\nu(d\theta) < \infty$, we can define the mean of $\nu$ to be the Bochner integral $\int_{\Theta}\theta \nu(d\theta)$ of the identity map.

We would like $\Theta$ to possess a couple of desirable properties. First, we would like $\Theta$ (with its subspace topology as a subset of $\gS$) to be a Polish space so that all the results in Section \ref{sec:berk} still apply. Since $\gS$ is a separable Banach space, it is also a Polish space. It turns out that there is a characterization of exactly which subsets of a Polish space are themselves Polish spaces. In particular, Theorem 3.11 in \citet{kechris2012classical} tells us that $\Theta \subseteq \gS$ is a Polish space if and only if it can be represented as a countable intersection of open sets in $\gS$, or in other words, if and only if $\Theta$ is a $G_{\delta}$ set.

Second, for every $\nu \in \gM_1(\Theta)$ such that $\int_{\Theta}\|\theta\|\nu(d\theta) < \infty$, the mean $\int_{\Theta}\theta \nu(d\theta)$ should be an element of $\Theta$. If this were not the case, then the mean of $\nu$ might not be associated with any e-variable in $\gE_{\Theta}$. It is clear that $\Theta$ must necessarily be a convex set. However, it is insufficient to impose that $\Theta$ is both convex and a countable intersection of open subsets of $\gS$. A counterexample can be found in Proposition 4.3 of \citet{dostal2006measure}. A somewhat stronger condition is sufficient. In particular, if $\Theta$ is a countable intersection of convex open subsets of $\gS$, then for every $\nu \in \gM_1(\Theta)$ such that $\int_{\Theta}\|\theta\|\nu(d\theta) < \infty$, $\int_{\Theta}\theta \nu(d\theta) \in \Theta$. This is stated in Lemma \ref{lem:measure_convex} in Appendix \ref{sec:bochner}, where we also list some useful properties of the Bochner integral. We are thus led to impose the following assumption on $\Theta$.

\begin{assumption}
\label{ass:banach}
$\Theta$ is a countable intersection of convex open subsets of a separable Banach space $\gS$.
\end{assumption}

One can verify that Assumption \ref{ass:banach} is satisfied if, for instance, $\Theta$ is any open/closed/half-open interval in $\sR$. We can now define the posterior mean plug-in. We assume that the prior $\nu_1 \in \gM_1(\Theta)$ is such that $\int_{\Theta}\|\theta\|\nu_1(d\theta) < \infty$. For each $n \geq 1$, we set
\begin{equation}
\wh\theta_n := \left\{\begin{array}{cc} \int_{\Theta}\theta \nu_n(d\theta) & \int_{\Theta}\|\theta\| \nu_n(d\theta) < \infty\\
\int_{\Theta}\theta \nu_1(d\theta) & \text{otherwise}
\end{array}\right.\,,\label{eqn:post_mean}
\end{equation}
where $\nu_n$ is the posterior probability kernel defined in \eqref{eqn:nu_posterior_2}. In words, if the posterior at step $n$ has a mean, then $\wh\theta_n$ is equal to the mean of the posterior, and if not, it is equal to the mean of the prior. In the following lemma, we verify that, with $\hQ$-probability one, $\int_{\Theta}\|\theta\|\nu_n(d\theta)$ is eventually finite, which means that $\wh\theta_n$ is eventually equal to the mean of $\nu_n$.

\begin{lemma}
\label{lem:eventually_mean}
If Assumptions \ref{ass:cont}, \ref{ass:int}, \ref{ass:comp} and \ref{ass:banach} are satisfied, then with $\hQ$-probability one, for all sufficiently large $n$,
\begin{equation*}
\wh\theta_n = \int_{\Theta}\theta\nu_n(d\theta)\,.
\end{equation*}
\end{lemma}

\begin{proof}
We need to show that, with $\hQ$-probability one, $\int_{\Theta}\|\theta\|\nu_n(d\theta)$ is eventually finite. By Corollary \ref{cor:usual_posterior}, there exists a random variable $N_1: \Omega \to \sN$ such that, with $\hQ$-probability one, for all $n \geq N_1$, the Radon-Nikodym derivative of the posterior with respect to the prior is given by (up to $\nu_1$-null sets)
\begin{equation*}
\dd{}{\nu_n}{\nu_1}(\theta) = \frac{M_{n-1}(\theta)}{\int_{\Theta}M_{n-1}(\theta)\nu_1(d\theta)}\,.
\end{equation*}
By Corollary \ref{cor:uniform_upper}, there is another random variable $N_2: \Omega \to \sN$ such that, with $\hQ$-probability one, for all $n \geq N_2$
\begin{equation*}
\sup_{\theta \in \Theta}M_{n-1}(\theta) \leq \exp((n-1)(\eta^* + 1)) < \infty\,.
\end{equation*}
Therefore, with $\hQ$-probability one, for all $n \geq \max(N_1, N_2)$, we have
\begin{equation*}
\int_{\Theta}\|\theta\|\nu_n(d\theta) = \frac{\int_{\Theta}\|\theta\|M_{n-1}(\theta)\nu_1(d\theta)}{\int_{\Theta}M_{n-1}(\theta)\nu_1(d\theta)} \leq \frac{\exp((n-1)(\eta^* + 1))\int_{\Theta}\|\theta\|\nu_1(d\theta)}{\int_{\Theta}M_{n-1}(\theta)\nu_1(d\theta)} < \infty\,.
\end{equation*}
This concludes the proof.
\end{proof}

\subsection{Consistency}

Under the standard assumptions from Section \ref{sec:standard_assumptions} and Assumption \ref{ass:banach}, the posterior mean plug-in may fail to be even weakly consistent. Consider the following example. The null is $\hP = \mathrm{Ber}(1/2)$ and the alternative is $\hQ = \mathrm{Ber}(3/4)$. We set $\Theta = (-1, 1)$ and define $E: \Theta \times \gX \to [0, \infty]$ by
\begin{equation*}
E(\theta, x) := (1 - |\theta|)\one\{x = 0\} + (1 + |\theta|)\one\{x = 1\}\,,
\end{equation*}
which is the likelihood ratio e-variable where the numerator is the mass function of a Bernoulli distribution with mean $(1 + |\theta|)/2$ and the denominator is the mass function of a Bernoulli distribution with mean $1/2$. The e-power function is
\begin{equation*}
\eta(\theta) = \frac{1}{4}\log(1 - |\theta|) + \frac{3}{4}\log(1 + |\theta|)\,.
\end{equation*}
Finally, we set $\nu_1$ to be the uniform prior on $\Theta$. Since $\eta$ is continuous and $\nu_1$ has full support, $\eta^{\mathrm{ess}} = \eta^* = (1/4)\log(1/2) + (3/4)\log(3/2) > 1/8$, which is achieved when $\theta \in \{-1/2, 1/2\}$. Since $E_{\theta}(x)$ is symmetric, in the sense that $E_{-\theta}(x) = E_{\theta}(x)$, we have $M_n(-\theta) = M_n(\theta)$ for every $n \geq 1$. Therefore, for all $n \geq 2$, the posterior mean is
\begin{equation*}
\int_{\Theta}\theta\nu_n(d\theta) = \frac{\int_{-1}^{1}tM_{n-1}(t)dt}{\int_{-1}^{1}M_{n-1}(t)dt} = \frac{\int_{0}^{1}tM_{n-1}(t)dt - \int_{0}^{1}tM_{n-1}(t)dt}{\int_{-1}^{1}M_{n-1}(t)dt} = 0\,.
\end{equation*}
For $n = 1$, the posterior mean is the prior mean, which is also zero. Since $\eta(0) = 0$, for every $\eps < 1/8$ and every $n \geq 1$, $\hQ(\wh\theta_n \in \Theta_{\eps}^{\mathrm{ess}}) = 0$, so the posterior mean plug-in is not consistent. In fact, the posterior mean plug-in supermartingale is $\Mp_n = M_n(0) = 1$, which has an asymptotic (expected) growth rate of zero. In contrast, if we use a version of the prior density (w.r.t. the Lebesgue measure) which is bounded, then the posterior mode plug-in is strongly consistent by Lemma \ref{lem:berk_mode_consistency}. One can verify that Assumptions \ref{ass:cont}, \ref{ass:int}, \ref{ass:comp} and \ref{ass:banach} are all satisfied.

The problem is that for all sufficiently small $\eps > 0$, $\Theta_{\eps}^{\mathrm{ess}}$ is a non-convex set. The main theorem from \citet{berk1966limiting} (cf. Lemma \ref{lem:consistent_posterior}) tells us that as $n$ tends to infinity, $\nu_n(\Theta_{\eps}^{\mathrm{ess}}) \convas 1$, and so the posterior places more and more of its mass inside $\Theta_{\eps}^{\mathrm{ess}}$. However, even if $\nu_n(\Theta_{\eps}^{\mathrm{ess}}) = 1$, if $\Theta_{\eps}^{\mathrm{ess}}$ is non-convex, then the mean of $\nu_n$ may lie outside $\Theta_{\eps}^{\mathrm{ess}}$. In this particular example, as $\eps \to 0$, the sets $\Theta_{\eps}^{\mathrm{ess}}$ start to resemble the set $\{-1/2, 1/2\}$ of maximizers of the e-power function. Due to the symmetry of $\theta \mapsto E_{\theta}(x)$ and the choice of the prior, $\nu_n$ assigns equal mass to each half of $\Theta_{\eps}^{\mathrm{ess}}$, and so the posterior mean is always zero. Notice that this behavior can be fixed if we use a prior whose support contains either $-1/2$ or $1/2$, but not both. Based on this insight, we might expect that the posterior mean is consistent if we insist that $\Theta_{\eps}^{\mathrm{ess}}$, or perhaps $\Theta_{\eps}^{\mathrm{ess}} \cap \supp(\nu_1)$, is convex for all sufficiently small $\eps > 0$. We will show that this is the case.

\begin{assumption}
\label{ass:convex_superlevel}
There exists $\eps_0 > 0$ such that, for every $\eps \in [0, \eps_0]$, either $\Theta_{\eps}^{\mathrm{ess}}$ or $\Theta_{\eps}^{\mathrm{ess}} \cap \supp(\nu_1)$ is convex.
\end{assumption}

If $\nu_1$ has full support and Assumptions \ref{ass:cont}, \ref{ass:int} and \ref{ass:comp} are satisfied, so that $\eta^{\mathrm{ess}} = \eta^*$ and $\Theta_{\eps}^{\mathrm{ess}} \cap \supp(\nu_1) = \Theta_{\eps}$, then Assumption \ref{ass:convex_superlevel} is roughly equivalent to the condition that $\eta$ is quasiconcave near its maximum. We say that $\eta$ is quasiconcave on a convex set $A \subseteq \Theta$ if for all $\theta, \theta^{\prime} \in A$ and all $t \in (0, 1)$
\begin{equation*}
\eta(t\theta + (1-t)\theta^{\prime}) \geq \min(\eta(\theta), \eta(\theta^{\prime}))\,.
\end{equation*}
Equivalently, $\eta$ is quasiconcave on $A$ if for every $x \in \sR$, the set $T_{x} \cap A$ is convex, where $T_{x} := \{\theta \in \Theta: \eta(\theta) \geq x\}$ is a superlevel set of $\eta$. Notice that for every $x \in \sR$, $T_x \cap \Theta_{\eps_0} = \Theta_{\min(\eta^* - x, \eps_0)}$, which is empty (and hence vacuously convex) if $x > \eta^*$. If, for some $\eps_0 > 0$, $\Theta_{\eps_0}$ is convex and $\eta$ is quasiconcave on $\Theta_{\eps_0}$, then for every $x \in \sR$, $T_x \cap \Theta_{\eps_0} = \Theta_{\min(\eta^* - x, \eps_0)}$ is convex. Hence Assumption \ref{ass:convex_superlevel} is satisfied. Conversely, if Assumption \ref{ass:convex_superlevel} is satisfied, then for every $x \in \sR$, $T_x \cap \Theta_{\eps_0} = \Theta_{\min(\eta^* - x, \eps_0)}$ is convex. Therefore, $\eta$ is quasiconcave on $\Theta_{\eps_0}$.

As promised, we show that with the addition of Assumption \ref{ass:convex_superlevel}, the posterior mean plug-in is strongly consistent.

\begin{lemma}
\label{lem:mean_consistent}
Suppose that Assumptions \ref{ass:cont}, \ref{ass:int}, \ref{ass:comp}, \ref{ass:banach} and \ref{ass:convex_superlevel} are satisfied and that the prior $\nu_1$ is such that $\int_{\Theta}\|\theta\|\nu_1(d\theta) < \infty$. If $(\wh\theta_n)_{n=1}^{\infty}$ is the posterior mean plug-in defined in \eqref{eqn:post_mean}, then for every $\eps > 0$, $\hQ(\wh\theta_n \in \Theta_{\eps}^{\mathrm{ess}}, ~\mathrm{ev}) = 1$.
\end{lemma}

We sketch the proof here, and give a full proof in Appendix \ref{sec:mean_consistent_proof}. We fix $\eps \in (0, 2\eps_0)$ and introduce a normalized restriction of the posterior $\nu_n$ to $\Theta_{\eps/2}^{\mathrm{ess}}$. We define a probability kernel $\rho_n$ such that, with $\hQ$-probability one, for all sufficiently large $n$ and all measurable subsets $A$ of $\Theta_{\eps/2}^{\mathrm{ess}}$,
\begin{equation*}
\rho_n(A) = \nu_n(A)/\nu_n(\Theta_{\eps/2}^{\mathrm{ess}})\,.
\end{equation*}
The main theorem from \citet{berk1966limiting} tells us that $\nu_n(\Theta_{\eps/2}^{\mathrm{ess}}) \convas 1$, so for all sufficiently large $n$, $\rho_n(A)$ will be approximately equal to $\nu_n(A)$ for every measurable subset $A$ of $\Theta_{\eps/2}^{\mathrm{ess}}$. We can therefore expect that, for all sufficiently large $n$, $\rho_n$ will be a good approximation of $\nu_n$, and in particular, that the mean of $\rho_n$ will be close to the posterior mean plug-in. We use $\mu_n$ to denote the mean of $\rho_n$, so
\begin{equation*}
\mu_n := \int_{\Theta_{\eps/2}^{\mathrm{ess}}}\theta\rho_n(d\theta)\,.
\end{equation*}
The remainder of the proof consists of two steps. First, we use Assumption \ref{ass:convex_superlevel} to show that, for every $n \geq 1$, $\mu_n$ lies in $\Theta_{\eps/2}^{\mathrm{ess}}$. After that, we show that the distance between the posterior mean plug-in and $\mu_n$ converges $\hQ$-almost surely to zero, and then, that the posterior mean must eventually lie in $\Theta_{\eps}^{\mathrm{ess}}$. By Assumption \ref{ass:convex_superlevel}, at least one of $\Theta_{\eps/2}^{\mathrm{ess}}$ or $\Theta_{\eps/2}^{\mathrm{ess}} \cap \supp(\nu_1)$ is convex. Let us assume that $\Theta_{\eps/2}^{\mathrm{ess}}$ is convex. By definition of the Bochner integral, $\mu_n$ is the limit of a sequence of integrals of simple (piecewise constant) functions. In particular, we can write
\begin{equation*}
\mu_n = \lim_{k \to \infty}\sum_{j=1}^{m_k}\theta_{j,k}\rho_n(B_{j,k})\,,
\end{equation*}
where, for each $k$, $\theta_{1,k}, \dots, \theta_{m_k,k}$ are points in $\Theta_{\eps/2}^{\mathrm{ess}}$ and the sets $B_{1,k}, \dots, B_{m_k,k}$ is a partition of measurable subsets of $\Theta_{\eps/2}^{\mathrm{ess}}$. We notice that each sum inside the limit on the RHS is a convex combination of points in $\Theta_{\eps/2}^{\mathrm{ess}}$, so by convexity, each of these sums must be an element of $\Theta_{\eps/2}^{\mathrm{ess}}$. Since $\Theta_{\eps/2}^{\mathrm{ess}}$ is also closed, the limit of this sequence of sums must also be an element of $\Theta_{\eps/2}^{\mathrm{ess}}$, so $\mu_n \in \Theta_{\eps/2}^{\mathrm{ess}}$. A similar argument gives the same conclusion whenever $\Theta_{\eps/2}^{\mathrm{ess}} \cap \supp(\nu_1)$ is convex.

Next, we show that the distance between the posterior mean plug-in and $\mu_n$ converges $\hQ$-almost surely to zero. By Lemma \ref{lem:eventually_mean}, with $\hQ$-probability one, for all sufficiently large $n$,
\begin{equation}
\|\wh\theta_n - \mu_n\| \leq \bigg\|\int_{\Theta_{\eps/2}^{\mathrm{ess}}}\theta\nu_n(d\theta) - \int_{\Theta_{\eps/2}^{\mathrm{ess}}}\theta\rho_n(d\theta)\bigg\| + \bigg\|\int_{(\Theta_{\eps/2}^{\mathrm{ess}})^{\mathsf{c}}}\theta\nu_n(d\theta)\bigg\|\,.\label{eqn:mean_consistent_5}
\end{equation}
On $\Theta_{\eps/2}^{\mathrm{ess}}$, $d\rho_n/d\nu_n(\theta) = 1/\nu_n(\Theta_{\eps/2}^{\mathrm{ess}})$, so we can use the Radon-Nikodym formula (cf. Lemma \ref{lem:bochner_rd}) to rewrite the first term as
\begin{equation*}
\bigg\|\int_{\Theta_{\eps/2}^{\mathrm{ess}}}\theta\nu_n(d\theta) - \int_{\Theta_{\eps/2}^{\mathrm{ess}}}\theta\rho_n(d\theta)\bigg\| = \bigg|1 - \frac{1}{\nu_n(\Theta_{\eps/2}^{\mathrm{ess}})}\bigg|\bigg\|\int_{\Theta_{\eps/2}^{\mathrm{ess}}}\theta\nu_n(d\theta)\bigg\|\,.
\end{equation*}
The set $\Theta_{\eps/2}^{\mathrm{ess}}$ is a compact subset of the metric space $\gS$, so it must be bounded. Together with the fact that $\nu_n$ is a probability measure, this means that the norm of the integral on the RHS is bounded. By Lemma \ref{lem:consistent_posterior}, $\nu_n(\Theta_{\eps/2}^{\mathrm{ess}}) \convas 1$, so the RHS converges almost surely to zero. We turn our attention to the second term on the RHS of \eqref{eqn:mean_consistent_5}. By the triangle inequality for the Bochner integral (cf. Lemma \ref{lem:bochner_triangle}),
\begin{equation*}
\bigg\|\int_{(\Theta_{\eps/2}^{\mathrm{ess}})^{\mathsf{c}}}\theta\nu_n(d\theta)\bigg\| \leq \int_{(\Theta_{\eps/2}^{\mathrm{ess}})^{\mathsf{c}}}\|\theta\|\nu_n(d\theta) \leq \sup_{\theta \in (\Theta_{\eps/2}^{\mathrm{ess}})^{\mathsf{c}}}\dd{}{\nu_n}{\nu_1}(\theta)\int_{\Theta}\|\theta\|\nu_1(d\theta)\,.
\end{equation*}
The density of the posterior with respect to the prior is (up to $\nu_1$-null sets)
\begin{equation*}
\dd{}{\nu_n}{\nu_1}(\theta) = \frac{\exp((n-1)L_{n-1}(\theta))}{\Mm_{n-1}}\,.
\end{equation*}
By partitioning $(\Theta_{\eps/2}^{\mathrm{ess}})^{\mathsf{c}}$ into a compact part and a co-compact part and then using Corollary \ref{cor:co_compact_upper} and Lemma \ref{lem:uniform_llns}, we can show that, with $\hQ$-probability one, $\limsup_{n \to \infty}\sup_{\theta \in (\Theta_{\eps/2}^{\mathrm{ess}})^{\mathsf{c}}}L_n(\theta) \leq \eta^{\mathrm{ess}} - \eps/2$. By Theorem \ref{thm:berk_mix_growth_rates}, we also have $n^{-1}\log \Mm_n \convas \eta^{\mathrm{ess}}$. In particular, with $\hQ$-probability one, $d\nu_n/d\nu_1(\theta)$ converges uniformly to zero on $(\Theta_{\eps/2}^{\mathrm{ess}})^{\mathsf{c}}$. This means that the second term on the RHS of \eqref{eqn:mean_consistent_5} converges $\hQ$-almost surely to zero, and hence, that $\|\wh\theta_n - \mu_n\| \convas 0$. The final step is to show that $\hQ(\wh\theta_n \in \Theta_{\eps}^{\mathrm{ess}}, ~\mathrm{ev}) = 1$. For any point $\theta \notin \Theta_{\eps}^{\mathrm{ess}}$,
\begin{equation*}
\|\theta - \mu_n\| \geq \inf_{\vartheta_1 \in \Theta_{\eps/2}^{\mathrm{ess}}}\inf_{\vartheta_2 \in (\Theta_{\eps}^{\mathrm{ess}})^{\mathsf{c}}}\|\vartheta_1 - \vartheta_2\|\,.
\end{equation*}
By continuity of $\eta$ and compactness of $\Theta_{\eps/2}^{\mathrm{ess}}$ we can show that the RHS is strictly positive. With $\hQ$-probability one, $\|\wh\theta_n - \mu_n\|$ is eventually arbitrarily close to zero, so for all large enough $n$, $\wh\theta_n$ cannot be an element of $(\Theta_{\eps}^{\mathrm{ess}})^{\mathsf{c}}$. In particular, $\hQ(\wh\theta_n \in \Theta_{\eps}^{\mathrm{ess}}, ~\mathrm{ev}) = 1$, so we are done.

\subsection{Asymptotic growth rates}

We can now prove that under the standard assumptions from Section \ref{sec:standard_assumptions} and Assumptions \ref{ass:banach} and \ref{ass:convex_superlevel}, the asymptotic growth rate of the posterior mean plug-in supermartingale is at least $\eta^{\mathrm{ess}}$.
\begin{theorem}
\label{thm:berk_mean_growth}
Suppose that Assumptions \ref{ass:cont}, \ref{ass:int}, \ref{ass:comp}, \ref{ass:banach} and \ref{ass:convex_superlevel} are satisfied. If $(\wh\theta_n)_{n=1}^{\infty}$ is the posterior mean plug-in, then with $\hQ$-probability one,
\begin{equation*}
\liminf_{n \to \infty}\frac{1}{n}\log \Mp_n \geq \eta^{\mathrm{ess}}\,.
\end{equation*}
If, in addition, Assumption \ref{ass:plug_ui} is satisfied, then
\begin{equation*}
\liminf_{n \to \infty}\frac{1}{n}\sE_{\hQ}[\log \Mp_n] \geq \eta^{\mathrm{ess}}\,.
\end{equation*}
\end{theorem}

The proof is basically the same as the proof of Theorem \ref{thm:berk_mode_growth}, so we omit it. Once again, by Lemma \ref{lem:esssup_of_e}, if we use a prior with full support, then $\eta^{\mathrm{ess}} = \eta^*$ and the asymptotic (expected) growth rate is equal to $\eta^*$.

\section{The posterior sampling plug-in}
\label{sec:sampling}

We consider the posterior sampling plug-in. We have seen that the posterior mode plug-in and the posterior mean plug-in are both strongly consistent. However, each of these plug-in estimates required additional conditions beyond just the standard assumptions in Section \ref{sec:standard_assumptions}. We show that the posterior sampling plug-in is weakly consistent whenever the standard assumptions are satisfied.

\subsection{Definition of the posterior sampling plug-in}

In Section \ref{sec:prelim}, we informally defined the posterior sampling plug-in as a sequence $(\wh\theta_n)_{n=1}^{\infty}$ of random variables such that, for each $n \geq 1$, the conditional distribution of $\wh\theta_n$ is given by the posterior $\nu_n$. In particular, we say that $(\wh\theta_n)_{n=1}^{\infty}$ is a posterior sampling plug-in if, with $\hQ$-probability one, for every $n \geq 1$ and every $A \in \gB(\Theta)$,
\begin{equation*}
\hQ(\wh\theta_n \in A\mid \gF_{n-1}) = \nu_n(X_{1:n-1}, A)\,,
\end{equation*}
where $\nu_n: \gX^{n-1} \times \gB(\Theta) \to [0, 1]$ is the posterior probability kernel defined in \eqref{eqn:nu_posterior_2}. To ensure that a posterior sampling plug-in exists, we need to verify that, for each $n \geq 1$, there exists a measurable function $\wh\theta_n: \gX^{n-1} \times [0, 1] \to \Theta$ such that, for all $x_1, \dots, x_{n-1} \in \gX$ and $A \in \gB(\Theta)$,
\begin{equation*}
\hQ(\wh\theta_n(x_1, \dots, x_{n-1}, Y_n) \in A) = \nu_n(x_{1:n-1}, A)\,.
\end{equation*}
Since $\Theta$ is a Polish space (and hence a Borel space), this follows from Lemma 4.22 in \citet{kallenberg2021foundations}.

\subsection{Consistency}

We show that under the standard assumptions from Section \ref{sec:standard_assumptions}, and without any further assumptions, any posterior sampling plug-in is weakly consistent. The proof follows immediately from the fact that the posterior itself is consistent.

\begin{lemma}
\label{lem:samp_consistency}
Suppose that Assumptions \ref{ass:cont}, \ref{ass:int} and \ref{ass:comp} are satisfied. If $(\wh\theta_n)_{n=1}^{\infty}$ is a posterior sampling plug-in, then for every $\eps > 0$, $\lim_{n \to \infty}\hQ(\wh\theta_n \in \Theta_{\eps}^{\mathrm{ess}}) = 1$.
\end{lemma}

\begin{proof}
Fix $\eps > 0$. Recall that we say that $\nu_n$ is consistent if, for every $\eps > 0$, with $\hQ$-probability one, $\lim_{n \to \infty}\nu_n(\Theta_{\eps}^{\mathrm{ess}}) = 1$. The main theorem from \citet{berk1966limiting} (cf. Lemma \ref{lem:consistent_posterior}) states that $\nu_n$ is consistent under Assumptions \ref{ass:cont}, \ref{ass:int} and \ref{ass:comp}. By the tower rule and the dominated convergence theorem,
\begin{equation*}
\lim_{n \to \infty}\hQ(\wh\theta_n \in \Theta_{\eps}^{\mathrm{ess}}) = \lim_{n \to \infty}\sE_{\hQ}[\nu_n(\Theta_{\eps}^{\mathrm{ess}})] = \sE_{\hQ}\bigg[\lim_{n \to \infty}\nu_n(\Theta_{\eps}^{\mathrm{ess}})\bigg] = 1\,.
\end{equation*}
This concludes the proof.
\end{proof}

\subsection{Asymptotic growth rates}

We prove that if the standard assumptions in Section \ref{sec:standard_assumptions} are satisfied and the uniform integrability condition in Assumption \ref{ass:plug_ui} is satisfied, then the asymptotic expected growth rate of the posterior sampling plug-in supermartingale is at least $\eta^{\mathrm{ess}}$.

\begin{theorem}
\label{thm:berk_sampling_growth}
Suppose that Assumptions \ref{ass:cont}, \ref{ass:int} and \ref{ass:comp} are satisfied. If $(\wh\theta_n)_{n=1}^{\infty}$ is a posterior sampling plug-in and Assumption \ref{ass:plug_ui} is satisfied, then
\begin{equation*}
\liminf_{n \to \infty}\frac{1}{n}\sE_{\hQ}[\log \Mp_n] \geq \eta^{\mathrm{ess}}\,.
\end{equation*}
\end{theorem}

The proof is basically the same as the proof of Theorem \ref{thm:berk_mle_growth}, so we omit it.

\section{Examples}
\label{sec:examples}

\subsection{Testing the mean of a bounded random variable with a uniform prior}

Suppose we know that the observations $X_1, X_2, \dots$ are i.i.d. and take values in $[0, 1]$. We consider the problem of testing the null hypothesis that the mean of $X_1$ is equal to $1/2$.

\begin{example}
\label{ex:bounded_mean}
The sample space is $\gX = [0,1]$ and the null hypothesis is
\begin{equation*}
\gP := \{\hP \in \gM_1(\gX): \sE_{\hP}[X_1] = 1/2\}\,.
\end{equation*}
The parameter space is $\Theta = (-2, 2)$ and we consider the set $\gE_{\Theta}$ of e-variables given by
\begin{equation*}
E(\theta, x) := 1 + \theta(x - 1/2)\,.
\end{equation*}
We consider growth rates under the alternative $\hQ = \mathrm{Ber}(3/4)$.
\end{example}

The set of e-variables in Example \ref{ex:bounded_mean} has been used in several estimation by betting methods \citep{orabona2023tight, waudbysmith2024estimating}. This set of e-variables is also motivated by recent results from the literature that characterize the sets of all admissible e-variables for hypotheses generated by constraints \citep{clerico2024optimal, clerico2025optimality, larsson2026testing}. By either Theorem 1 in \citet{clerico2025optimality} or Theorem 3.1 in \citet{larsson2026testing}, for every e-variable $E$ for $\gP$, there exists $\theta \in [-2, 2]$ such that $E_{\theta}(x) \geq E(x)$ for all $x \in \gX$. We verify that Example \ref{ex:bounded_mean} satisfies the three standard assumptions. A proof can be found in Appendix \ref{sec:bounded_mean_proofs}.

\begin{lemma}
\label{lem:bounded_mean_assumptions}
Example \ref{ex:bounded_mean} satisfies Assumptions \ref{ass:cont}, \ref{ass:int} and \ref{ass:comp}.
\end{lemma}

We use this example to demonstrate that, even with a seemingly reasonable prior, it can happen that the posterior mode plug-in is strongly consistent yet the posterior mode plug-in supermartingale has an asymptotic expected growth rate strictly less than $\eta^{\mathrm{ess}}$. We choose $\nu_1$ to be the uniform prior on $\Theta = (-2, 2)$. We choose $\lambda$ to be the Lebesgue measure on $(-2, 2)$ and we choose the density $d\nu_1/d\lambda(\theta) = 1/4$. The conditions for Lemma \ref{lem:berk_mode_consistency} and for the first part of Theorem \ref{thm:berk_mode_growth} are satisfied, so any approximate posterior mode plug-in is strongly consistent and
\begin{equation*}
\frac{1}{n}\log \Mp_n \convas \eta^*\,.
\end{equation*}

However, if the sequence of errors $(\eps_n)_{n=2}^{\infty}$ used to define the approximate posterior mode approaches zero too quickly, then the uniform integrability condition in Assumption \ref{ass:plug_ui} is violated. This means that we cannot apply the second part of Theorem \ref{thm:berk_mode_growth} to get a lower bound for the asymptotic expected growth rate of the posterior mode plug-in supermartingale. In fact, with this prior, the asymptotic expected growth rate of the posterior mode plug-in supermartingale is $-\infty$ if the sequence of errors approaches zero sufficiently quickly.

\begin{proposition}
\label{pro:bounded_mean_mode_not_ui}
In Example \ref{ex:bounded_mean}, if the prior density is $d\nu_1/d\lambda(\theta) = 1/4$ and if, for every $n \geq 1$, the error sequence satisfies
\begin{equation}
\eps_{n+1} \leq \log\bigg(\frac{1}{1 - (1/2)\exp(-n(4/3)^n)}\bigg)\,,\label{eqn:small_error}
\end{equation}
then for the approximate posterior mode plug-in defined in Section \ref{sec:approx_mode_mle},
\begin{equation*}
\limsup_{n \to \infty}\frac{1}{n}\sE_{\hQ}[\log \Mp_n] = -\infty\,.
\end{equation*}
\end{proposition}

A proof can be found in Appendix \ref{sec:bounded_mean_proofs}. We describe the argument here. For all $n \geq 1$,
\begin{equation*}
\sup_{\theta \in \Theta}f_n(\theta) = \sup_{\theta \in \Theta}\bigg\{\frac{1}{n}\log\frac{1}{4} + \frac{1}{n}\sum_{t=1}^{n}\log(1 + \theta(X_t - 1/2))\bigg\} \leq \frac{1}{n}\log\frac{1}{4} + \log(2) < \infty\,.
\end{equation*}
Therefore, with $\hQ$-probability one, for all $n \geq 1$, the approximate posterior mode plug-in $(\wh\theta_n)_{n=1}^{\infty}$ defined in Section \ref{sec:approx_mode_mle} must satisfy $f_n(\wh\theta_{n+1}) > \sup_{\theta \in \Theta}f_n(\theta) - \eps_{n+1}$. On the event $A_n = \{\min_{1 \leq t \leq n-1}X_t = 1\}$,
\begin{equation*}
f_n(\theta) = n^{-1}\log(1/4) + \log(1 + \theta/2)\,,
\end{equation*}
so by choosing a sufficiently small $\eps_{n+1} > 0$ we can force $\wh\theta_{n+1}$ to be arbitrarily close to $2$. Since $\eta(\theta) \to -\infty$ as $\theta \to 2$, for any $a_{n+1} \in \sR$, we can choose $\eps_{n+1} > 0$ such that, on the event $A_n$, $\eta(\wh\theta_{n+1}) \leq a_{n+1}$. If we set each $\eps_{n+1}$ such that \eqref{eqn:small_error} holds, then $\hQ(A_n)a_{n+1} \to -\infty$, which means that
\begin{equation*}
\sE_{\hQ}[\log E_{\wh\theta_{n+1}}(X_{n+1})] \leq \hQ(A_n)a_{n+1} + \hQ(A_n^{\mathsf{c}})\eta^* \to -\infty\,.
\end{equation*}
It follows from this that the asymptotic expected growth rate is $-\infty$.

We can compare this to the behavior of the mixture supermartingale and the posterior mean plug-in supermartingale with the same prior. Since $\nu_1$ has full support and all of the conditions for Theorem \ref{thm:berk_mix_growth_rates} are satisfied,
\begin{equation*}
\frac{1}{n}\log \Mm_n \convas \eta^*\,, \quad \text{and} \quad \lim_{n \to \infty}\frac{1}{n}\sE_{\hQ}[\log \Mm_n] = \eta^*\,.
\end{equation*}
Since $(-2, 2)$ is an open convex subset of the separable Banach space $\sR$ and $\eta$ is concave, Assumption \ref{ass:banach} and Assumption \ref{ass:convex_superlevel} are both satisfied (with any prior $\nu_1$). If we could verify that the uniform integrability condition in Assumption \ref{ass:plug_ui} is satisfied when $(\wh\theta_n)_{n=1}^{\infty}$ is the posterior mean plug-in, then we could use Theorem \ref{thm:berk_mean_growth} to determine the asymptotic (expected) growth rate of the posterior mean plug-in supermartingale. For this example, it turns out that there is an easier way to determine the growth rate of the posterior mean plug-in supermartingale. Since $\hQ \ll \gP$, Lemma \ref{lem:usual_posterior} tells us that, with $\hQ$-probability one, for every $n \geq 2$, the posterior $\nu_n$ is given by the expression
\begin{equation*}
\nu_n(A) = \frac{\int_{A}M_{n-1}(\theta)\nu_1(d\theta)}{\int_{\Theta}M_{n-1}(\theta)\nu_1(d\theta)}\,,
\end{equation*}
which means that, with $\hQ$-probability one, for all $n \geq 1$,
\begin{equation*}
\Mm_n = \int_{\Theta}\prod_{t=1}^{n}(1 + \theta(X_t - 1/2))\nu_1(d\theta) = \prod_{t=1}^{n}\int_{\Theta}(1 + \theta(X_t - 1/2))\nu_n(d\theta) = \prod_{t=1}^{n}(1 + \wh\theta_t(X_t - 1/2)) = \Mp_n\,,
\end{equation*}
where $(\wh\theta_n)_{n=1}^{\infty}$ is the posterior mean plug-in. Therefore, for the posterior mean plug-in with the uniform prior $\nu_1$ (or any other prior such that $1 \in \supp(\nu_1)$),
\begin{equation*}
\frac{1}{n}\log \Mp_n \convas \eta^*\,, \quad \text{and} \quad \lim_{n \to \infty}\frac{1}{n}\sE_{\hQ}[\log \Mp_n] = \eta^*\,.
\end{equation*}

We can conclude from this example that some additional condition besides the standard conditions and weak (or strong) consistency, such as Assumption \ref{ass:plug_ui}, is required for the statement of Lemma \ref{lem:ex_consistent_growth} to hold.

\subsection{Testing the mean of a sub-Gaussian random variable with a Gamma prior}

Suppose we know that the observations $X_1, X_2, \dots$ are i.i.d. and 1-sub-Gaussian. We consider the problem of testing the null hypothesis that the mean of $X_1$ is less than or equal to zero.

\begin{example}
\label{ex:sub-gaussian}
The sample space is $\gX = \sR$ and the null hypothesis is
\begin{equation*}
\gP := \{\hP \in \gM_1(\gX): \sE_{\hP}[\exp(\lambda X_1)] \leq \exp(\lambda^2/2), ~\forall \lambda \geq 0\}\,.
\end{equation*}
The parameter space is $\Theta = [0, \infty)$ and we consider the set $\gE_{\Theta}$ of e-variables given by
\begin{equation*}
E(\theta, x) := \exp(\theta x - \theta^2/2)\,.
\end{equation*}
We consider growth rates under the alternative $\hQ = \gN(1, 1)$.
\end{example}

The set of e-variables in Example \ref{ex:sub-gaussian} is the set of all Gaussian likelihood ratios, where the numerator is the density of a Gaussian with mean $\theta$ and variance $1$ and the denominator is the density of a Gaussian with mean $0$ and variance $1$. That $\gE_{\Theta}$ is a set of e-variables for $\gP$ follows from Theorem 4.3 in \citet{larsson2026testing}, which states that the set of all admissible e-variables for $\gP$ is the set of all mixture e-variables of the form $\int_{\Theta}E_{\theta}(x)\nu(d\theta)$. For the particular alternative $\hQ = \gN(1, 1)$ and the simple null $\hP = \gN(0, 1)$, the likelihood ratio e-variable $E_1$ is log-optimal (see e.g. Theorem 3.20 in \citealp{ramdas2025hypothesis}) and has e-power $\eta(1) = 1/2$. Hence $E_1$ is also log-optimal for testing $\gP$ against $\hQ$. Moreover, by Theorem 7.11 in \citet{ramdas2025hypothesis}, the likelihood ratio process $M_n(1) = \prod_{t=1}^{n}E_1(X_t)$ is the log-optimal e-process for testing $\gP$ against $\hQ$. We verify that Example \ref{ex:sub-gaussian} satisfies all three standard assumptions. A proof can be found in Appendix \ref{sec:sub-gaussian_proofs}.

\begin{lemma}
\label{lem:sub-gaussian_assumptions}
Example 2 satisfies Assumptions \ref{ass:cont}, \ref{ass:int} and \ref{ass:comp}.
\end{lemma}

We use this example to demonstrate what can happen to the posterior mode plug-in when the density of the prior is unbounded above. We take $\lambda$ to be the Lebesgue measure on $[0, \infty)$ and use the prior $\nu_1 = \mathrm{Gamma}(1/2, 1)$ with density $d\nu_1/d\lambda(\theta) \propto \theta^{-1/2}\exp(-\theta)$ and $d\nu_1/d\lambda(0) := \infty$. With this choice, any approximate posterior mode plug-in supermartingale fails to achieve the optimal asymptotic (expected) growth rate of $1/2$, unless the default parameter is $\theta_0 = 1$.

\begin{proposition}
\label{pro:mode_counterexample}
If $(\wh\theta_n)_{n=1}^{\infty}$ is a sequence of exact posterior modes, then \begin{equation*}
\log \Mp_n = 0\,, \qquad \sE_{\hQ}[\log \Mp_n] = 0\,.
\end{equation*}
If $(\wh\theta_n)_{n=1}^{\infty}$ is a sequence of approximate posterior modes (as defined in Section \ref{sec:approx_mode_mle}) with default parameter $\theta_0$, then
\begin{equation*}
\frac{1}{n}\log \Mp_n \convas \eta(\theta_0)\,, \qquad \lim_{n \to \infty}\frac{1}{n}\sE_{\hQ}[\log \Mp_n] = \eta(\theta_0)\,.
\end{equation*}
\end{proposition}

\begin{proof}
The posterior has the density
\begin{equation*}
\dd{}{\nu_{n+1}}{\lambda}(\theta) \propto \dd{}{\nu_1}{\lambda}(\theta)\prod_{t=1}^{n}E_{\theta}(X_t) \propto \theta^{-1/2}\exp\bigg(-\frac{n}{2}\theta^2 + \bigg(\sum_{t=1}^{n}X_t - 1\bigg)\theta\bigg)\,.
\end{equation*}
This is the density function of a modified half-normal distribution \citep{sun2023modified} (and hence is normalizable). For every $n \geq 1$, $d\nu_n/d\lambda$ has a pole at $\theta = 0$. For every $n \geq 1$, $d\nu_n/d\lambda(\theta)$ is finite for all $\theta \in (0, \infty)$, so the exact posterior mode is $\wh\theta_n = 0$. Thus for the exact posterior mode plug-in, $\Mp_n = M_n(0) = 1$. Since $d\nu_n/d\lambda$ has a pole at $0$, for every $n \geq 1$,
\begin{equation*}
\sup_{\theta \in \Theta}f_n(\theta) = \sup_{\theta \in \Theta}\bigg\{\frac{1}{n}\log \dd{}{\nu_1}{\lambda}(\theta) + L_n(\theta)\bigg\} = \infty\,.
\end{equation*}
By definition, the approximate posterior mode plug-in is equal to the default parameter $\theta_0$ whenever the supremum of $f_n$ is infinite, so $\Mp_n = M_n(\theta_0)$. Since Assumption \ref{ass:int} is satisfied, $\sE_{\hQ}[|\log E_{\theta_0}(X_1)|] < \infty$, and so the asymptotic (expected) growth rate of $M_n(\theta_0)$ follows from the strong law of large numbers or linearity of expectation.
\end{proof}

In contrast, since $1 \in \supp(\nu_1)$ and the conditions of Theorem \ref{thm:berk_mix_growth_rates} are satisfied, the asymptotic (expected) growth rate of the mixture supermartingale is equal to $\eta^* = 1/2$.

\bibliography{main}

@inproceedings{agrawal2026eventually,
  title={Eventually {LIL} Regret: Almost Sure $\ln\ln T$ Regret for a sub-{G}aussian Mixture on Unbounded Data},
  author={Agrawal, Shubhada and Ramdas, Aaditya},
  booktitle={Proceedings of The 37th International Conference on Algorithmic Learning Theory},
  pages={1--26},
  year={2026},
  volume={313},
  series={Proceedings of Machine Learning Research},
  publisher={PMLR}
}

@article{agrawal2026stopping,
  title={On stopping times of power-one sequential tests: Tight lower and upper bounds},
  author={Agrawal, Shubhada and Ram, Ashwin and Ramdas, Aaditya},
  journal={arXiv preprint arXiv:2504.19952},
  year={2026}
}

@article{agrawal2026cover,
  title={Cover meets {R}obbins while Betting on Bounded Data: $\ln n$ Regret and Almost Sure $\ln\ln n$ Regret},
  author={Agrawal, Shubhada and Ramdas, Aaditya},
  journal={arXiv preprint arXiv:2604.20172},
  year={2026}
}

@book{aliprantis2006infinite,
  title={Infinite dimensional analysis: a hitchhiker's guide},
  author={Aliprantis, Charalambos D and Border, Kim C},
  year={2006},
  publisher={Springer Berlin, Heidelberg}
}

@article{berk1966limiting,
  title={Limiting behavior of posterior distributions when the model is incorrect},
  author={Berk, Robert H},
  journal={The Annals of Mathematical Statistics},
  volume={37},
  number={1},
  pages={51--58},
  year={1966},
  publisher={Institute of Mathematical Statistics}
}

@article{breiman1961optimal,
  title={Optimal gambling systems for favorable games},
  author={Breiman, Leo},
  journal={Proceedings of the Fourth Berkeley Symposium on Mathematical Statistics and Probability},
  year={1961}
}

@article{chow1967strong,
  title={On a strong law of large numbers for martingales},
  author={Chow, Yuan Shih},
  journal={Annals of Mathematical Statistics},
  volume={38},
  number={2},
  year={1967}
}

@article{clarke1990information,
  title={Information-theoretic asymptotics of {B}ayes methods},
  author={Clarke, Bertrand S and Barron, Andrew R},
  journal={IEEE Transactions on Information Theory},
  volume={36},
  number={3},
  pages={453--471},
  year={1990},
  publisher={IEEE}
}

@article{clerico2025optimality,
  title={On the optimality of coin-betting for mean estimation},
  author={Clerico, Eugenio},
  journal={International Journal of Approximate Reasoning},
  year={2025},
  publisher={Elsevier}
}

@article{clerico2024optimal,
  title={Optimal e-value testing for properly constrained hypotheses},
  author={Clerico, Eugenio},
  journal={arXiv preprint arXiv:2412.21125},
  year={2024}
}

@book{conway2007course,
  title={A course in functional analysis},
  author={Conway, John B},
  year={2007},
  publisher={Springer}
}

@article{cover1984algorithm,
  title={An algorithm for maximizing expected log investment return},
  author={Cover, Thomas},
  journal={IEEE Transactions on Information Theory},
  volume={30},
  number={2},
  pages={369--373},
  year={1984},
  publisher={IEEE}
}

@article{cover1987log,
  title={Log optimal portfolios},
  author={Cover, Thomas M},
  journal={Chapter in ``Gambling Research: Gambling and Risk Taking,'' Seventh International Conference},
  volume={4},
  year={1987}
}

@article{cover1991universal,
  title={Universal portfolios},
  author={Cover, Thomas M},
  journal={Mathematical Finance},
  volume={1},
  number={1},
  pages={1--29},
  year={1991},
  publisher={Wiley Online Library}
}

@article{dawid1984present,
  title={Present position and potential developments: Some personal views statistical theory the prequential approach},
  author={Dawid, A Philip},
  journal={Journal of the Royal Statistical Society: Series A (General)},
  volume={147},
  number={2},
  pages={278--290},
  year={1984},
  publisher={Wiley Online Library}
}

@article{doob1949application,
  title={Application of the theory of martingales},
  author={Doob, Joseph},
  journal={Le Calcul des Probabilites et ses Applications. Colloques Internationales du CNRS Paris},
  pages={22--28},
  year={1949}
}

@article{dostal2006measure,
  title={Measure convex and measure extremal sets},
  author={Dost{\'a}l, Petr and Luke{\v{s}}, Jaroslav and Spurn{\'y}, Ji{\v{r}}{\'\i}},
  journal={Canadian Mathematical Bulletin},
  volume={49},
  number={4},
  pages={536--548},
  year={2006},
  publisher={Cambridge University Press}
}

@article{fellouris2013almost,
  title={Almost optimal sequential tests of discrete composite hypotheses},
  author={Fellouris, Georgios and Tartakovsky, Alexander G},
  journal={Statistica Sinica},
  pages={1717--1741},
  year={2013}
}

@article{freedman1963asymptotic,
  title={On the asymptotic behavior of {B}ayes' estimates in the discrete case},
  author={Freedman, David A},
  journal={The Annals of Mathematical Statistics},
  volume={34},
  number={4},
  pages={1386--1403},
  year={1963},
  publisher={Institute of Mathematical Statistics}
}

@inproceedings{grunwald2005asymptotic,
  title={Asymptotic log-loss of prequential maximum likelihood codes},
  author={Gr{\"u}nwald, Peter and De Rooij, Steven},
  booktitle={International Conference on Computational Learning Theory},
  pages={652--667},
  year={2005},
  organization={Springer}
}

@book{grunwald2007minimum,
  title={The minimum description length principle},
  author={Gr{\"u}nwald, Peter D},
  year={2007},
  publisher={The MIT Press}
}

@article{grunwald2024safe,
  title={Safe testing},
  author={Gr{\"u}nwald, Peter and de Heide, Rianne and Koolen, Wouter},
  journal={Journal of the Royal Statistical Society Series B: Statistical Methodology},
  volume={86},
  number={5},
  pages={1091--1128},
  year={2024},
  publisher={Oxford University Press UK}
}

@book{hall1980martingale,
  title={Martingale limit theory and its application},
  author={Hall, Peter and Heyde, Christopher C},
  volume={12},
  year={1980},
  publisher={Elsevier}
}

@article{howard2021time,
  title={Time-uniform, nonparametric, nonasymptotic confidence sequences},
  author={Howard, Steven R and Ramdas, Aaditya and McAuliffe, Jon and Sekhon, Jasjeet},
  journal={The Annals of Statistics},
  volume={49},
  number={2},
  pages={1055--1080},
  year={2021},
  publisher={JSTOR}
}

@book{kallenberg2021foundations,
  title={Foundations of modern probability},
  author={Kallenberg, Olav},
  publisher={Springer},
  volume={3rd ed.},
  edition={3},
  year={2021}
}

@article{kelly1956new,
  title={A new interpretation of information rate},
  author={Kelly, John L},
  journal={Bell System Technical Journal},
  volume={35},
  number={4},
  pages={917--926},
  year={1956},
  publisher={Nokia Bell Labs}
}

@book{kechris2012classical,
  title={Classical descriptive set theory},
  author={Kechris, Alexander},
  publisher={Springer New York, NY},
  year={2012}
}

@article{kleijn2006misspecification,
  title={Misspecification in infinite-dimensional {B}ayesian statistics},
  author={Kleijn, Bas and van der Vaart, Aad},
  journal={The Annals of Statistics},
  volume={34},
  number={2},
  pages={837--877},
  year={2006}
}

@article{larsson2025numeraire,
  title={The numeraire e-variable and reverse information projection},
  author={Larsson, Martin and Ramdas, Aaditya and Ruf, Johannes},
  journal={The Annals of Statistics},
  volume={53},
  number={3},
  pages={1015--1043},
  year={2025},
  publisher={Institute of Mathematical Statistics}
}

@article{larsson2026testing,
  title={Testing hypotheses generated by constraints},
  author={Larsson, Martin and Ramdas, Aaditya and Ruf, Johannes},
  journal={Mathematics of Operations Research},
  doi = {10.1287/moor.2025.1129},
  year={2026}
}

@book{ledoux1991probability,
  title={Probability in Banach Spaces: isoperimetry and processes},
  author={Ledoux, Michel and Talagrand, Michel},
  volume={23},
  year={1991},
  publisher={Springer}
}

@article{long1990numeraire,
  title={The numeraire portfolio},
  author={Long Jr, John B},
  journal={Journal of Financial Economics},
  volume={26},
  number={1},
  pages={29--69},
  year={1990},
  publisher={Elsevier}
}

@article{lorden2005nonanticipating,
  title={Nonanticipating estimation applied to sequential analysis and changepoint detection},
  author={Lorden, Gary and Pollak, Moshe},
  journal={The Annals of Statistics},
  volume={33},
  number={3},
  pages={1422--1454},
  year={2005}
}

@article{miller2018detailed,
  title={A detailed treatment of {D}oob's theorem},
  author={Miller, Jeffrey W},
  journal={arXiv preprint arXiv:1801.03122},
  year={2018}
}

@article{miller2021asymptotic,
  title={Asymptotic normality, concentration, and coverage of generalized posteriors},
  author={Miller, Jeffrey W},
  journal={Journal of Machine Learning Research},
  volume={22},
  number={168},
  pages={1--53},
  year={2021}
}

@inproceedings{mourier1956random,
  title={{$L$}-random elements and {$L^*$}-random elements in {B}anach spaces},
  author={Mourier, Edith},
  booktitle={Proc. Third Berkeley Symp. Math. Statist. Prob},
  volume={2},
  pages={231--242},
  year={1956}
}

@article{orabona2023tight,
  title={Tight concentrations and confidence sequences from the regret of universal portfolio},
  author={Orabona, Francesco and Jun, Kwang-Sung},
  journal={IEEE Transactions on Information Theory},
  volume={70},
  number={1},
  pages={436--455},
  year={2023},
  publisher={IEEE}
}

@article{pollak1975approximations,
  title={Approximations to the expected sample size of certain sequential tests},
  author={Pollak, M and Siegmund, David},
  journal={The Annals of Statistics},
  pages={1267--1282},
  year={1975},
  publisher={JSTOR}
}

@article{pollak1999simple,
  title={A simple comparision of mixture vs. nonanticipating estimation},
  author={Pollak, Moshe and Yakir, Benjamin},
  journal={Sequential Analysis},
  volume={18},
  number={2},
  pages={157--164},
  year={1999},
  publisher={Taylor \& Francis}
}

@article{ram2026betting,
  title={The optimal betting wealth growth rate},
  author={Ram, Ashwin and Ramdas, Aaditya},
  journal={arXiv preprint arXiv:2604.25280},
  year={2026}
}

@article{ram2026optimal,
  title={Optimal sequential tests yield log-optimal e-processes},
  author={Ram, Ashwin and Ramdas, Aaditya},
  journal={arXiv preprint arXiv:2605.12720},
  year={2026}
}

@article{ramdas2023game,
  title={Game-theoretic statistics and safe anytime-valid inference},
  author={Ramdas, Aaditya and Gr{\"u}nwald, Peter and Vovk, Vladimir and Shafer, Glenn},
  journal={Statistical Science},
  volume={38},
  number={4},
  pages={576--601},
  year={2023},
  publisher={Institute of Mathematical Statistics}
}

@article{ramdas2025hypothesis,
  title={Hypothesis testing with e-values},
  author={Ramdas, Aaditya and Wang, Ruodu},
  journal={Foundations and Trends{\textregistered} in Statistics},
  volume={1},
  number={1-2},
  pages={1--390},
  year={2025},
  publisher={Emerald Publishing Limited}
}

@book{resnick1999probability,
  title={A probability path},
  author={Resnick, Sidney I},
  volume={100},
  year={1999},
  publisher={Springer}
}

@article{rissanen1978modeling,
  title={Modeling by shortest data description},
  author={Rissanen, Jorma},
  journal={Automatica},
  volume={14},
  number={5},
  pages={465--471},
  year={1978},
  publisher={Elsevier}
}

@article{rissanen1984universal,
  title={Universal coding, information, prediction, and estimation},
  author={Rissanen, Jorma},
  journal={IEEE Transactions on Information Theory},
  volume={30},
  number={4},
  pages={629--636},
  year={1984},
  publisher={IEEE}
}

@article{rissanen1996fisher,
  title={Fisher information and stochastic complexity},
  author={Rissanen, Jorma},
  journal={IEEE Transactions on Information Theory},
  volume={42},
  number={1},
  pages={40--47},
  year={1996},
  publisher={IEEE}
}

@inproceedings{robbins1972class,
  title={A class of stopping rules for testing parametric hypotheses},
  author={Robbins, Herbert and Siegmund, David},
  booktitle={Proceedings of the Sixth Berkeley Symposium on Mathematical Statistics and Probability, Volume 4: Biology and Health},
  volume={6},
  pages={37--42},
  year={1972},
  organization={University of California Press}
}

@article{robbins1974expected,
  title={The expected sample size of some tests of power one},
  author={Robbins, Herbert and Siegmund, David},
  journal={The Annals of Statistics},
  pages={415--436},
  year={1974},
  publisher={JSTOR}
}

@article{schwartz1965bayes,
  title={On {B}ayes procedures},
  author={Schwartz, Lorraine},
  journal={Zeitschrift f{\"u}r Wahrscheinlichkeitstheorie und verwandte Gebiete},
  volume={4},
  number={1},
  pages={10--26},
  year={1965},
  publisher={Springer}
}

@book{serfling2009approximation,
  title={Approximation theorems of mathematical statistics},
  author={Serfling, Robert J},
  year={2009},
  publisher={John Wiley \& Sons}
}

@article{shalizi2009dynamics,
  title={Dynamics of {B}ayesian updating with dependent data and misspecified models},
  author={Shalizi, Cosma Rohilla},
  journal={Electronic Journal of Statistics},
  volume={3},
  pages={1039--1074},
  year={2009}
}

@article{shtarkov1987universal,
  title={Universal sequential coding of single messages},
  author={Shtarkov, Yurii Mikhailovich},
  journal={Problems of Information Transmission},
  volume={23},
  number={3},
  pages={3--17},
  year={1987}
}

@book{simmons1963introduction,
  title={Introduction to topology and modern analysis},
  author={Simmons, George F.},
  year={1963},
  publisher={McGraw-Hill}
}

@article{sun2023modified,
  title={The Modified-Half-Normal distribution: Properties and an efficient sampling scheme},
  author={Sun, Jingchao and Kong, Maiying and Pal, Subhadip},
  journal={Communications in Statistics-Theory and Methods},
  volume={52},
  number={5},
  pages={1591--1613},
  year={2023},
  publisher={Taylor \& Francis}
}

@article{vovk2024nonparametric,
  title={Nonparametric e-tests of symmetry},
  author={Vovk, Vladimir and Wang, Ruodu},
  journal={The New England Journal of Statistics in Data Science},
  volume={2},
  number={2},
  pages={261--270},
  year={2024},
  publisher={New England Statistical Society}
}

@article{wang2026backtesting,
  title={E-backtesting},
  author={Wang, Qiuqi and Wang, Ruodu and Ziegel, Johanna},
  journal={Management Science},
  volume={72},
  number={6},
  pages={4952--4973},
  year={2026},
  publisher={INFORMS}
}

@article{waudbysmith2024estimating,
  title={Estimating means of bounded random variables by betting},
  author={Waudby-Smith, Ian and Ramdas, Aaditya},
  journal={Journal of the Royal Statistical Society Series B: Statistical Methodology},
  volume={86},
  number={1},
  year={2024}
}

@article{waudbysmith2026instance,
  title={Instance-log-optimality of portfolio-based e-processes and their sequential hypothesis tests},
  author={Waudby-Smith, Ian and Sandoval, Ricardo J and Jordan, Michael I},
  journal={arXiv preprint arXiv:2504.02818},
  year={2026}
}
\bibliographystyle{apalike}

\appendix

\section{Proofs for Section \ref{sec:finite}}
\label{sec:proofs_for_finite}

We use the following well-known fact about maxima of finitely many almost surely convergent random variables.

\begin{lemma}
\label{lem:as_lim_of_max}
Let $(X_n^{(1)})_{n=1}^{\infty}, \dots, (X_n^{(m)})_{n=1}^{\infty}$ be sequences of random variables defined on a probability space $(\Omega, \gF, \sP)$. If for every $j \in [m]$, $X_n^{(j)} \convas X^{(j)}$, then
\begin{equation*}
\max_{j \in [m]}|X_n^{(j)} - X^{(j)}| \convas 0\,.
\end{equation*}
As a corollary, we also have
\begin{equation*}
\max_{j \in [m]}X_n^{(j)} \convas \max_{j \in [m]}X^{(j)}\,.
\end{equation*}
\end{lemma}

\begin{proof}
Fix $\eps > 0$. For each $j \in [m]$, there exists a random variable $N_j$ and a $\sP$-null set $A_j$ such that for all $\omega \in \Omega \setminus A_j$ and all $n \geq N_j(\omega)$, $|X_n^{(j)}(\omega) - X^{(j)}(\omega)| < \eps$. Let us define the set $A := \cup_{j \in [m]}A_j$ and the random variable $N := \max_{j \in [m]}N_j$. For all $\omega \in \Omega \setminus A$ and all $n \geq N(\omega)$, $\max_{j \in [m]}|X_n^{(j)}(\omega) - X^{(j)}(\omega)| < \eps$. Since a union of finitely many null sets is also a null set and $\eps$ was arbitrary, this concludes the proof of the first claim. For every $\omega \in \Omega$,
\begin{equation*}
\bigg|\max_{j \in [m]}X_n^{(j)}(\omega) - \max_{j \in [m]}X^{(j)}(\omega)\bigg| \leq \max_{j \in [m]}|X_n^{(j)}(\omega) - X^{(j)}(\omega)|\,.
\end{equation*}
Hence the second claim follows from the first part.
\end{proof}

\begin{lemma}
\label{lem:l1_lim_of_max}
Let $(X_n^{(1)})_{n=1}^{\infty}, \dots, (X_n^{(m)})_{n=1}^{\infty}$ be sequences of random variables defined on a probability space $(\Omega, \gF, \sP)$. If for every $j \in [m]$,
\begin{equation*}
\lim_{n \to \infty}\sE[|X_{n}^{(j)} - X^{(j)}|] = 0\,,
\end{equation*}
then
\begin{equation*}
\lim_{n \to \infty}\sE[{\textstyle \max_{j \in [m]}}|X_n^{(j)} - X^{(j)}|] = 0\,.
\end{equation*}
As a corollary, we also have
\begin{equation*}
\lim_{n \to \infty}\sE[|\max(X_n^{(1)}, \dots, X_n^{(m)}) - \max(X^{(1)}, \dots, X^{(m)})|] = 0\,.
\end{equation*}
\end{lemma}

\begin{proof}
Let us define $Y_n := \max(X_n^{(1)}, \dots, X_n^{(m)})$ and $Y := \max(X^{(1)}, \dots, X^{(m)})$. For every $n \geq 1$,
\begin{equation*}
|Y_n - Y| \leq \max_{j \in [m]}|X_n^{(j)} - X^{(j)}| \leq \sum_{j=1}^{m}|X_n^{(j)} - X^{(j)}|\,.
\end{equation*}
Therefore,
\begin{equation*}
\limsup_{n \to \infty}\sE[|Y_n - Y|] \leq \limsup_{n \to \infty}\sE[{\textstyle \max_{j \in [m]}}|X_n^{(j)} - X^{(j)}|] \leq \sum_{j=1}^{m}\limsup_{n \to \infty}\sE[|X_n^{(j)} - X^{(j)}|] = 0\,.
\end{equation*}
This concludes the proof.
\end{proof}

\section{Proofs for Section \ref{sec:berk}}

\subsection{Essential suprema}
\label{sec:esssup}

We show that $\eta^{\mathrm{ess}}$ can be expressed as the supremum of $\eta$ over the support of the prior. We will use the fact that (since $\Theta$ is a Polish space) the support of any measure $\nu \in \gM_1(\Theta)$ is a set with $\nu$-probability one. This follows from, for example, Lemma 1.19 in \citet{kallenberg2021foundations}. We give a proof here anyway because it illustrates that $\supp(\nu)$ is closed.

\begin{lemma}
\label{lem:measure_one_support}
For every $\nu \in \gM_1(\Theta)$, $\nu(\mathrm{supp}(\nu)) = 1$ and $\supp(\nu)$ is closed.
\end{lemma}

\begin{proof}
We rewrite the support of $\nu$ as the complement of a union of open null sets. Let us define the set $A \subseteq \Theta$ by 
\begin{equation*}
A := \{\theta \in \Theta: ~\text{there exists a neighborhood} ~G ~\text{of} ~\theta ~\text{s.t.} ~\nu(G) = 0\}\,.
\end{equation*}
From the definition of the support we see that $\supp(\nu) = A^{\mathsf{c}}$. We claim that $A$ is equal to the union of the class $\{G_i\}$ of all open subsets of $\Theta$ such that $\nu(G_i) = 0$. If $\theta \in \cup_iG_i$, then for some $j$, $\theta \in G_j$. Since $G_j$ is a neighborhood of $\theta$ and $\nu(G_j) = 0$, $\theta \in A$. If $\theta \in A$, then there is some neighborhood $G$ of $\theta$ such that $\nu(G) = 0$. We must have $G \in \{G_i\}$, so $\theta \in \cup_iG_i$. We can conclude that $A = \cup_iG_i$. The set $A$ is therefore open, which means that $\supp(\nu)$ must be closed. Since $\Theta$ is a Polish space, it is homeomorphic to a separable metric space, and hence second countable (see e.g. Theorem C in Section 18 of \citealp{simmons1963introduction}). Thus by Lindel\"{o}f's theorem (see e.g. Theorem A in Section 18 of \citealp{simmons1963introduction}), $\cup_iG_i$ can be represented as a countable union of $G_i$'s. In particular, $A$ is a countable union of $\nu$-null sets, so it must also be a $\nu$-null set. The support of $\nu$ must therefore have $\nu$-probability one.
\end{proof}

We will also use the following equivalent expression for the essential supremum of any measurable function $f$.

\begin{lemma}
\label{lem:esssup_equiv}
The essential supremum of any measurable function $f$ can be expressed as
\begin{equation*}
\esssup_{\nu}f = \sup_{A \in \gB(\Theta): \nu(A) > 0}\inf_{\theta \in A}f(\theta)\,.
\end{equation*}
\end{lemma}

\begin{proof}
Let us define
\begin{equation*}
\alpha := \esssup_{\nu}f\,, \quad \text{and} \quad \beta := \sup_{A: \nu(A) > 0}\inf_{\theta \in A}f(\theta)\,.
\end{equation*}
First, fix any $t < \alpha$ and consider the measurable set $A_t := \{\theta: f(\theta) > t\}$. Suppose for the sake of contradiction that $\nu(A_t) = 0$. It follows that $f(\theta) \leq t$ $\nu$-almost everywhere. Since $\alpha = \inf\{M: f(\theta) \leq M ~\nu\text{-a.e.}\}$ and $t < \alpha$, this is a contradiction, which means we must have $\nu(A_t) > 0$. By definition of $A_t$, $\inf_{\theta \in A_t}f(\theta) \geq t$. Therefore,
\begin{equation*}
\beta = \sup_{A: \nu(A) > 0}\inf_{\theta \in A}f(\theta) \geq \inf_{\theta \in A_t}f(\theta) \geq t\,.
\end{equation*}
Since $t < \alpha$ was arbitrary, we can conclude that $\beta \geq \alpha$. Now let $A$ be any measurable set such that $\nu(A) > 0$. Suppose for the sake of contradiction that $\inf_{\theta \in A}f(\theta) > \alpha$. We can find $t$ such that $\alpha < t < \inf_{\theta \in A}f(\theta)$. This means that $A \subseteq \{f(\theta) > t\}$, and so $\nu(\{f(\theta) > t\}) > 0$. We have shown that there exists $t > \alpha$ such that $f(\theta) > t$ with positive $\nu$-probability, a contradiction. We can conclude that for every measurable set $A$ such that $\nu(A) > 0$, $\inf_{\theta \in A}f(\theta) \leq \alpha$. In particular, $\beta \leq \alpha$.
\end{proof}

We can now show that if $f$ is any continuous real-valued function on $\Theta$, then $\esssup_{\nu}f$ can be expressed as the supremum of $f$ over the support of $\nu$.

\begin{lemma}
\label{lem:esssup_sup_supp}
For any continuous function $f$ on $\Theta$ and any $\nu \in \gM_1(\Theta)$,
\begin{equation*}
\esssup_{\nu}f = \sup_{\theta \in \mathrm{supp}(\nu)}f(\theta)\,.
\end{equation*}
\end{lemma}

\begin{proof}
First, we show that $\esssup_{\nu}f \geq \sup_{\theta \in \mathrm{supp}(\nu)}f(\theta)$. We assume, as we may, that $\sup_{\theta \in \mathrm{supp}(\nu)}f(\theta) > -\infty$. If this was not the case, then this part of the claim would be trivial. For any real number $a < \sup_{\theta \in \mathrm{supp}(\nu)}f(\theta)$, we can find $\theta_0 \in \mathrm{supp}(\nu)$ such that $f(\theta_0) > a$. Since $f$ is continuous, $G := \{\theta \in \Theta: f(\theta) > a\}$ is a neighborhood of $\theta_0$, so $\nu(G) > 0$. Using the representation of the essential supremum from Lemma \ref{lem:esssup_equiv}, we have
\begin{equation*}
\esssup_{\nu}f = \sup_{A: \nu(A) > 0}\inf_{\theta \in A}f(\theta) \geq \inf_{\theta \in G}f(\theta) \geq a\,.
\end{equation*}
Since $a$ was arbitrary, we can conclude that $\esssup_{\nu}f$ exceeds every real number less than $\sup_{\theta \in \mathrm{supp}(\nu)}f(\theta)$. In particular, $\esssup_{\nu}f \geq \sup_{\theta \in \mathrm{supp}(\nu)}f(\theta)$. Next, we show that $\esssup_{\nu}f \leq \sup_{\theta \in \mathrm{supp}(\nu)}f(\theta)$. By definition of the supremum, for all $\theta \in \supp(\nu)$, $f(\theta) \leq \sup_{\theta \in \mathrm{supp}(\nu)}f(\theta)$. By Lemma \ref{lem:measure_one_support}, $\nu(\supp(\nu)) = 1$, so $\sup_{\theta \in \mathrm{supp}(\nu)}f(\theta)$ is an essential upper bound for $f$. By definition, the essential supremum is the least essential upper bound, so we must have $\esssup_{\nu}f \leq \sup_{\theta \in \mathrm{supp}(\nu)}f(\theta)$. This completes the proof.
\end{proof}

By Lemma \ref{lem:berk_2}, $\eta$ is continuous on $\Theta$, and by Assumption \ref{ass:cont}, with $\hQ$-probability one, the mapping $\theta \mapsto L_n(\theta)$ is continuous on $\Theta$. Therefore, Lemma \ref{lem:esssup_of_e} follows immediately from Lemma \ref{lem:esssup_sup_supp}.

\subsection{Uniform laws of large numbers}
\label{sec:banach_uniform_lln}

We use laws of large numbers for Banach-valued random elements to prove Lemma \ref{lem:uniform_llns}. Let $\gS$ be a Banach space. The strong law of large numbers for i.i.d. sequences of $\gS$-valued random elements can be stated as follows. See e.g. Section 3.1 in \citet{mourier1956random} or Corollary 7.10 in \citet{ledoux1991probability}.

\begin{lemma}
\label{lem:banach_slln}
Let $\gS$ be a separable Banach space and $(S_n)_{n=1}^{\infty}$ an i.i.d. sequence of $\gS$-valued random elements. If $\sE[\|S_1\|] < \infty$, then
\begin{equation*}
\frac{1}{n}\sum_{t=1}^{n}S_t \convas \sE[S_1]\,.
\end{equation*}
\end{lemma}

There is also an $L_1$ law of large numbers (see Section 3.2 in \citealp{mourier1956random}).

\begin{lemma}
\label{lem:banach_l1_lln}
Let $\gS$ be a separable Banach space and $(S_n)_{n=1}^{\infty}$ an i.i.d. sequence of $\gS$-valued random elements. If $\sE[\|S_1\|] < \infty$, then
\begin{equation*}
\lim_{n \to \infty}\sE\bigg[\bigg\Vert\frac{1}{n}\sum_{t=1}^{n}S_t - \sE[S_1]\bigg\Vert\bigg] = 0\,.
\end{equation*}
\end{lemma}

Recall that the parameter space $\Theta$ is a Polish space. Let $A \subseteq \Theta$ be a compact subset of $\Theta$. We would like to apply these laws of large numbers to random elements taking values in $C_b(A)$, the Banach space of continuous, bounded, real-valued functions on $A$ with the supremum norm. We need to verify that $C_b(A)$ is separable. This is stated in the lemma below, which follows from Theorem 6.6 in \citet{conway2007course} (every Polish space is a completely regular space).

\begin{lemma}
\label{lem:cont_funcs_sep}
For every compact subset $A \subseteq \Theta$, $C_b(A)$ is separable.
\end{lemma}

We can now give a proof for Lemma \ref{lem:uniform_llns}.

\begin{proof}[Proof of Lemma \ref{lem:uniform_llns}]
Since $A$ is compact, $C_b(A)$ is the set of all continuous real functions on $A$. We view $\log E_{\theta}(X_1)$ as a random element that maps elements in $\Omega = \gX^{\infty} \times [0,1]^{\infty}$ to functions from $A$ to $\sR$. We don't explicitly assume that $\log E_{\theta}(X_1)$ is real-valued, but by Lemma \ref{lem:berk_1}, $\sE_{\hQ}[\sup_{\theta \in A}|\log E_{\theta}(X_1)|] < \infty$, which means that, with $\hQ$-probability one, $\sup_{\theta \in A}|\log E_{\theta}(X_1)| < \infty$. Combining this with Assumption \ref{ass:cont}, we can conclude that, with $\hQ$-probability one, the mapping $\theta \mapsto \log E_{\theta}(X_1)$ is a continuous, real-valued function on $A$, and hence is an element of $C_b(A)$. Since $A$ is a compact subset of $\Theta$, Lemma \ref{lem:cont_funcs_sep} tells us that $C_b(A)$ is a separable Banach space. In addition, by Lemma \ref{lem:berk_1} again,
\begin{equation*}
\sE_{\hQ}[\|\log E_{\theta}(X_1)\|] = \sE_{\hQ}[{\textstyle \sup_{\theta \in A}}|\log E_{\theta}(X_1)|] < \infty\,.
\end{equation*}
We have now verified that $(\log E_{\theta}(X_t))_{t=1}^{\infty}$ is an i.i.d. sequence of random elements taking values in a separable Banach space such that $\sE_{\hQ}[\|\log E_{\theta}(X_1)\|] < \infty$. In other words, we have shown that the conditions for the strong and $L^1$ laws of large numbers for Banach-valued random variables are satisfied. The statement of the lemma now follows from Lemma \ref{lem:banach_slln} and Lemma \ref{lem:banach_l1_lln}.
\end{proof}

\subsection{Uniform upper bounds via U-statistics}
\label{sec:ustat}

We use the U-statistic introduced by \citet{berk1966limiting} to prove Lemma \ref{lem:co_compact_upper}. First, we collect some definitions and facts about U-statistics. Fix $m \geq 1$. For any $n \geq m$, let us use $\alpha$ to denote an arbitrary combination of $m$ of the positive integers from 1 to $n$. For $n \geq m$, the U-statistic for a symmetric function $h$ on $\gX^m$ is
\begin{equation}
U_n := \binom{n}{m}^{-1}\sum_{\alpha}h(X_{\alpha(1)}, \dots, X_{\alpha(m)})\,.\label{eqn:ustat}
\end{equation}
If the kernel $h$ is of the form $h(x_1, \dots, x_m) = \frac{1}{m}\sum_{i=1}^{m}g(x_i)$, then the U-statistic is equal to a sample mean.
\begin{lemma}
\label{lem:u_stat_sample_mean}
If $h(x_1, \dots, x_m) = \frac{1}{m}\sum_{i=1}^{m}g(x_i)$, then
\begin{equation*}
U_n = \frac{1}{n}\sum_{i=1}^{n}g(X_i)\,.
\end{equation*}
\end{lemma}

\begin{proof}
The U-statistic can be written as
\begin{equation*}
U_n = \binom{n}{m}^{-1}\sum_{\alpha}h(X_{\alpha(1)}, \dots, X_{\alpha(m)}) = \binom{n}{m}^{-1}\sum_{\alpha}\frac{1}{m}\sum_{i=1}^{m}g(X_{\alpha(i)}) = \frac{1}{n}\binom{n-1}{m-1}^{-1}\sum_{\alpha}\sum_{i=1}^{m}g(X_{\alpha(i)})\,.
\end{equation*}
Next, we argue that each term $g(X_j)$ shows up $\binom{n-1}{m-1}$ times in the double sum on the right-hand side. Fix an index $j \in [n]$. The term $g(X_j)$ appears once for every combination $\alpha$ whose image contains $j$. Once $j$ is included, the remaining $m-1$ indices can be chosen freely from the other $n - 1$. Therefore, there are $\binom{n-1}{m-1}$ combinations in which $g(X_j)$ shows up. We can conclude that
\begin{equation*}
\frac{1}{n}\binom{n-1}{m-1}^{-1}\sum_{\alpha}\sum_{i=1}^{m}g(X_{\alpha(i)}) = \frac{1}{n}\binom{n-1}{m-1}^{-1}\binom{n-1}{m-1}\sum_{i=1}^{n}g(X_i) = \frac{1}{n}\sum_{i=1}^{n}g(X_i)\,,
\end{equation*}
which completes the proof.
\end{proof}

If the kernel of a U-statistic is integrable, then laws of large numbers for U-statistics can be applied. The statement of the following lemma can be found in (for example) Theorem A in Section 5.4 of \citet{serfling2009approximation}.

\begin{lemma}
\label{lem:ustat_lln}
If $U_n$ is a U-statistic with kernel $h$ such that $\sE[|h(X_1, \dots, X_m)|] < \infty$, then
\begin{equation*}
U_n \convas \sE[h(X_1, \dots, X_m)]
\end{equation*}
and
\begin{equation*}
\lim_{n \to \infty}\sE[|U_n - \sE[h(X_1, \dots, X_m)]|] = 0\,.
\end{equation*}
\end{lemma}

Theorem A in Section 5.4 of \citet{serfling2009approximation} states the almost sure law of large numbers. There is a proof of this result in \citet{berk1966limiting} which uses the reverse martingale representation of $(U_n)_{n=m}^{\infty}$ and Doob's reverse martingale proof of the strong law of large numbers. This relies on the reverse martingale convergence theorem, which gives almost sure convergence and convergence in $L^1$. Hence there is also an $L^1$ law of large numbers for U-statistics. We can now prove Lemma \ref{lem:co_compact_upper}.

\begin{proof}[Proof of Lemma \ref{lem:co_compact_upper}]
By Assumption \ref{ass:comp}, we can find a positive integer $m \geq 1$ and a co-compact set $A \subseteq \Theta$ such that $\sE_{\hQ}[\sup_{\theta \in A}L_m(\theta)] < r$. We define a kernel $h$ via
\begin{equation*}
h(x_1, \dots, x_m) := \sup_{\theta \in A}\frac{1}{m}\sum_{t=1}^{m}\log E_{\theta}(x_t)\,.
\end{equation*}
For all $n \geq m$, the corresponding U-statistic $U_n$ is given by the expression in \eqref{eqn:ustat}. Since $L_m(\theta)$ is a sample mean, by Lemma \ref{lem:u_stat_sample_mean}, for all $n \geq m$,
\begin{equation*}
\sup_{\theta \in A}L_n(\theta) = \sup_{\theta \in A}\binom{n}{m}^{-1}\sum_{\alpha}\frac{1}{m}\sum_{t=1}^{m}\log E_{\theta}(X_{\alpha(t)}) \leq \binom{n}{m}^{-1}\sum_{\alpha}h(X_{\alpha(1)}, \dots, X_{\alpha(m)}) = U_n\,.
\end{equation*}
Next, we verify that $h(X_1, \dots, X_m)$ is integrable. Let us define the positive and negative parts of $h$ by
\begin{equation*}
h^+(x_1, \dots, x_m) := \max(0, h(x_1, \dots, x_m))\,, \qquad h^-(x_1, \dots, x_m) := -\min(0, h(x_1, \dots, x_m))\,.
\end{equation*}
For any $\theta \in A$, $h(X_1, \dots, X_m) \geq L_m(\theta)$, so by Lemma \ref{lem:berk_1} (with the compact set $\{\theta\}$),
\begin{align*}
\sE_{\hQ}[h^-(X_1, \dots, X_m)] &\leq \sE_{\hQ}[-\min(0, L_m(\theta))] \leq \sE_{\hQ}[|L_{m}(\theta)|] \leq \sE_{\hQ}[|\log E_{\theta}(X_1)|] < \infty\,.
\end{align*}
The set $A$ is such that $\sE_{\hQ}[h(X_1, \dots, X_m)] = \sE_{\hQ}[\sup_{\theta \in A}L_m(\theta)] < \infty$ and we have just shown that $\sE_{\hQ}[h^-] < \infty$. It follows that $\sE_{\hQ}[h^+] < \infty$. Hence,
\begin{equation*}
\sE_{\hQ}[|h(X_1, \dots, X_m)|] = \sE_{\hQ}[h^+(X_1, \dots, X_m)] + \sE_{\hQ}[h^-(X_1, \dots, X_m)] < \infty\,.
\end{equation*}
The claims in Lemma \ref{lem:co_compact_upper} (and Corollary \ref{cor:co_compact_upper}) now follow from the laws of large numbers for U-statistics in Lemma \ref{lem:ustat_lln}.
\end{proof}

\subsection{Properties of the posterior}
\label{sec:posterior}

We prove Lemma \ref{lem:mix_never_bankrupt}, which states that, under Assumption \ref{ass:int}, $\Mm_n$ is $\hQ$-almost surely positive for every $n \geq 1$.

\begin{proof}[Proof of Lemma \ref{lem:mix_never_bankrupt}]
By Assumption \ref{ass:int}, for each $\theta \in \Theta$, we can find a neighborhood $G_{\theta}$ of $\theta$ such that
\begin{equation}
\sE_{\hQ}[{\textstyle \sup_{\vartheta \in G_{\theta}}}|\log E_{\vartheta}(X_1)|] < \infty\,.\label{eqn:mix_never_bankrupt_1}
\end{equation}
Clearly, $\{G_{\theta}: \theta \in \Theta\}$ is an open cover of $\Theta$. Since $\Theta$ is a Polish space, it is homeomorphic to a (complete) separable metric space, and is therefore second countable (see e.g. Theorem C in Section 18 of \citealp{simmons1963introduction}). By Lindel\"{o}f's theorem (see e.g. Theorem A in Section 18 of \citealp{simmons1963introduction}), we can find a countable sub-cover $\{G_k: k \in \sN\}$ of $\Theta$. There must exist $k \in \sN$ such that $\nu_1(G_k) > 0$. If this was not the case, then by countable sub-additivity, we would have
\begin{equation*}
\nu_1(\Theta) = \nu_1(\cup_{k=1}^{\infty}G_k) \leq \sum_{k=1}^{\infty}\nu_1(G_k) = 0\,,
\end{equation*}
which contradicts the fact that $\nu_1$ is a probability measure. For each $n \geq 1$, let us define the event $A_n := \{\omega \in \Omega: \inf_{\theta \in G_k}E_{\theta}(X_n(\omega)) > 0\}$. For all $\omega \in \cap_{n=1}^{\infty}A_n$ and all $n \geq 1$,
\begin{equation*}
\Mm_n(\omega) = \int_{\Theta}\prod_{t=1}^{n}E_{\theta}(X_t(\omega))\nu_1(d\theta) \geq \int_{G_k}\prod_{t=1}^{n}E_{\theta}(X_t(\omega))\nu_1(d\theta) \geq \nu_1(G_k)\prod_{t=1}^{n}\inf_{\theta \in G_k}E_{\theta}(X_t(\omega)) > 0\,.
\end{equation*}
From \eqref{eqn:mix_never_bankrupt_1}, it follows that
\begin{equation*}
\hQ(A_n) \geq \hQ({\textstyle \sup_{\theta \in G_k}}|\log E_{\theta}(X_n)| < \infty) = 1\,.
\end{equation*}
It follows that $\hQ(\cap_{n=1}^{\infty}A_n) = 1$, which means that $\hQ(\forall n \geq 1, ~\Mm_n > 0) = 1$.
\end{proof}

We use Lemma \ref{lem:mix_never_bankrupt} and Corollary \ref{cor:uniform_upper} to prove Corollary \ref{cor:usual_posterior}.

\begin{proof}[Proof of Corollary \ref{cor:usual_posterior}]
By Corollary \ref{cor:uniform_upper}, there exists a random variable $N: \Omega \to \sN$ and a $\hQ$-null set $A_0$ such that for all $\omega \in A_0^{\mathsf{c}}$ and all $n \geq N(\omega)$,
\begin{equation*}
\sup_{\theta \in \Theta}L_n(\theta, \omega) \leq \eta^* + 1 < \infty\,.
\end{equation*}
Therefore, for all $\omega \in A_0^{\mathsf{c}}$ and all $n \geq N(\omega)$,
\begin{equation*}
\int_{\Theta}M_n(\theta, \omega)\nu_1(d\theta) \leq \int_{\Theta}\exp(n(\eta^* + 1))\nu_1(d\theta) = \exp(n(\eta^* + 1))\,.
\end{equation*}
In particular, $\hQ(\forall n \geq N, ~\int_{\Theta}M_n(\theta)\nu_1(d\theta) < \infty) = 1$. The claim follows by combining this with Lemma \ref{lem:mix_never_bankrupt}.
\end{proof}

We prove Lemma \ref{lem:usual_posterior}, which states that when $\hQ \ll \gP$, with $\hQ$-probability one, the posterior $\nu_n$ in \eqref{eqn:nu_posterior_2} is equivalent to the usual one at every $n \geq 1$.

\begin{proof}[Proof of Lemma \ref{lem:usual_posterior}]
For every $\hP \in \gP$,
\begin{equation*}
\sE_{\hP}\bigg[\int_{\Theta}M_n(\theta)\nu_1(d\theta)\bigg] = \int_{\Theta}\sE_{\hP}[M_n(\theta)]\nu_1(d\theta) = \int_{\Theta}\prod_{t=1}^{n}\sE_{\hP}[E_{\theta}(X_t)]\nu_1(d\theta) \leq 1\,.
\end{equation*}
For each $n \geq 1$, let us define the event $A_n := \{\omega \in \Omega: \int_{\Theta}M_n(\theta, \omega)\nu_1(d\theta) = \infty\}$. Suppose for the sake of contradiction that $\hQ(A_n) > 0$. Since $\hQ \ll \gP$, there must exist $\hP \in \gP$ such that $\hP(A_n) > 0$, but since $\int_{\Theta}M_n(\theta)\nu_1(d\theta)$ is non-negative, this contradicts the fact that $\sE_{\hP}[\int_{\Theta}M_n(\theta)\nu_1(d\theta)] \leq 1$. We can conclude that $\hQ(A_n) = 0$ for every $n \geq 1$. Since a countable union of null sets is also a null set, this means that
\begin{equation*}
\hQ\bigg(\forall n \geq 1, ~\int_{\Theta}M_n(\theta)\nu_1(d\theta) < \infty\bigg) = 1\,.
\end{equation*}
Together with Lemma \ref{lem:mix_never_bankrupt}, this means that $\int_{\Theta}M_n(\theta)\nu_1(d\theta)$ is $\hQ$-almost surely positive and finite. The claim now follows from the definition of $\nu_n$ in \eqref{eqn:nu_posterior_2}.
\end{proof} 

\subsection{Growth rates of consistent plug-in estimates}
\label{sec:consistent_plugs}

We prove Lemma \ref{lem:plug-in_finite}, which states that, when Assumption \ref{ass:int} is satisfied, the logarithm of the plug-in supermartingale is $\hQ$-almost surely finite at every step $n \geq 1$.

\begin{proof}[Proof of Lemma \ref{lem:plug-in_finite}]
Fix any $n \geq 1$. By Assumptiton \ref{ass:int}, for each $\theta \in \Theta$, we can find a neighborhood $G_{\theta}$ of $\theta$ such that $\sE_{\hQ}[\sup_{\vartheta \in G_{\theta}}|\log E_{\vartheta}(X_n)|] < \infty$. Since $\Theta$ is a Polish space, it is homeomorphic to a separable metric space, which means it is second countable (see e.g. Theorem C in Section 18 of \citealp{simmons1963introduction}). By Lindel\"{o}f's theorem (see e.g. Theorem A in Section 18 of \citealp{simmons1963introduction}), $\cup_{\theta \in \Theta}G_{\theta} = \cup_{k \in \sN}G_k$, where for each $k \in \sN$, there is some $\theta \in \Theta$ such that $G_k = G_{\theta}$. In particular, $\Theta = \cup_{k \in \sN}G_k$, so there exists a random variable $K: \Omega \to \sN$ such that for all $\omega \in \Omega$, $\wh\theta_n(\omega) \in G_{K(\omega)}$. By definition of the sets $G_1, G_2, \dots$, for each $k \in \sN$, $\sE_{\hQ}[\sup_{\theta \in G_k}|\log E_{\theta}(X_n)|] < \infty$, which implies that $\hQ(\sup_{\theta \in G_k}|\log E_{\theta}(X_n)| < \infty) = 1$. This means that, for each $k \in \sN$, there is a $\hQ$-null set $A_k$ such that for all $\omega \in A_k^{\mathsf{c}}$, $\sup_{\theta \in G_k}|\log E_{\theta}(X_n(\omega))| < \infty$. Thus for all $\omega \in \cap_{k \in \sN}A_k^{\mathsf{c}}$,
\begin{equation*}
|\log E_{\wh\theta_n(\omega)}(X_n(\omega))| \leq \sup_{\theta \in G_{K(\omega)}}|\log E_{\theta}(X_n(\omega))| < \infty\,.
\end{equation*}
Since a countable union of $\hQ$-null sets is a $\hQ$-null set, this shows that $\hQ(|\log E_{\wh\theta_n}(X_n)| < \infty) = 1$. In addition,
\begin{equation*}
\hQ(\forall n \geq 1, |\log E_{\wh\theta_n}(X_n)| < \infty) = \hQ(\cap_{n \in \sN}\{|\log E_{\wh\theta_n}(X_n)| < \infty\}) = 1\,.
\end{equation*}
This concludes the proof.
\end{proof}

Next, we build up to the proof of Lemma \ref{lem:plug_mds}. We will use the following sufficient condition for the convergence of square-integrable martingale difference sequences.

\begin{lemma}[Theorem 1 in \citet{chow1967strong}]
\label{lem:mart_slln}
If $(X_n)_{n=1}^{\infty}$ is a martingale difference sequence such that $\sum_{n=1}^{\infty}n^{-2}\sE[X_n^2] < \infty$, then
\begin{equation*}
\frac{1}{n}\sum_{t=1}^{n}X_t \convas 0\,.
\end{equation*}
\end{lemma}

The conclusion of this lemma can be extended to a larger collection of martingale difference sequences. The following lemma is similar to Theorem 2.19 in \citet{hall1980martingale} and the proof uses the same truncation device.
\begin{lemma}
\label{lem:mds_slln}
Let $(X_n)_{n=1}^{\infty}$ be a martingale difference sequence w.r.t. a filtration $(\gF_{n})_{n=0}^{\infty}$ on a probability space $(\Omega, \gF, \sP)$. If there exists an adapted sequence $(Z_n)_{n=1}^{\infty}$ of i.i.d. random variables such that $\sE[Z_1] < \infty$ and, for all $n \geq 1$, $|X_n| \leq Z_n$ and $Z_n$ is independent of $\gF_{n-1}$, then
\begin{equation*}
\frac{1}{n}\sum_{t=1}^{n}X_t \convas 0\,.
\end{equation*}
\end{lemma}

\begin{proof}
First, we rewrite each $X_t$ as
\begin{equation*}
X_t = (X_t\one\{Z_t \leq t\} - \sE[X_t\one\{Z_t \leq t\}\mid \gF_{t-1}]) + \sE[X_t\one\{Z_t \leq t\}\mid \gF_{t-1}] + X_t\one\{Z_t > t\}\,.
\end{equation*}
We show that the averages of all three terms on the RHS converge almost surely to zero. For the first term, we have
\begin{align*}
\sum_{t=1}^{\infty}\frac{\sE[(X_t\one\{Z_t \leq t\} - \sE[X_t\one\{Z_t \leq t\}\mid\gF_{t-1}])^2]}{t^2} &\leq \sum_{t=1}^{\infty}\frac{\sE[Z_t^2\one\{Z_t \leq t\}]}{t^2}\\
&= \sE\bigg[Z_1^2\sum_{t=\max(1, \lceil Z_1 \rceil)}^{\infty}\frac{1}{t^2}\bigg]\\
&\leq 2\sE[Z_1] < \infty\,.
\end{align*}
This is the condition for Lemma \ref{lem:mart_slln}, so it follows that
\begin{equation*}
\frac{1}{n}\sum_{t=1}^{n}(X_t\one\{Z_t \leq t\} - \sE[X_t\one\{Z_t \leq t\}\mid \gF_{t-1}]) \convas 0\,.
\end{equation*}
Since $(X_n)_{n=1}^{\infty}$ is a martingale difference sequence, $\sE[X_t\mid \gF_{t-1}] = 0$, which means that
\begin{equation*}
\sE[X_t\one\{Z_t \leq t\}\mid\gF_{t-1}] = -\sE[X_t\one\{Z_t > t\}\mid\gF_{t-1}]\,.
\end{equation*}
From this and the fact that $Z_t$ is independent of $\gF_{t-1}$, we have
\begin{equation*}
|\sE[X_t\one\{Z_t \leq t\}\mid\gF_{t-1}]| \leq \sE[Z_t\one\{Z_t > t\}\mid\gF_{t-1}] = \sE[Z_1\one\{Z_1 > t\}]\,.
\end{equation*}
Since $\sE[\sup_{n \geq 1}Z_1\one\{Z_1 > n\}] \leq \sE[Z_1] < \infty$, the dominated convergence theorem tells us that as $t \to \infty$, $\sE[Z_1\one\{Z_1 > t\}] \to 0$. By the theorem of the Ces\`{a}ro mean, we get
\begin{equation*}
\frac{1}{n}\sum_{t=1}^{n}\sE[X_t\one\{Z_t \leq t\}\mid\gF_{t-1}] \convas 0\,.
\end{equation*}
Finally, we consider the third term. We have
\begin{equation*}
\sum_{t=1}^{\infty}\sP(Z_t > t) = \sum_{t=1}^{\infty}\sP(Z_1 > t) = \sE\bigg[\sum_{t=1}^{\infty}\one\{Z_1 > t\}\bigg] = \sE\bigg[\sum_{1 \leq t < Z_1}1\bigg] \leq \sE[Z_1] < \infty\,.
\end{equation*}
Therefore, by the Borel-Cantelli lemma, we can conclude that $Z_t > t$ occurs finitely often $\sP$-a.s., which means
\begin{equation*}
\frac{1}{n}\sum_{t=1}^{n}X_t\one\{Z_t > t\} \convas 0\,.
\end{equation*}
This concludes the proof.
\end{proof}

Using Lemma \ref{lem:mds_slln}, we can prove Lemma \ref{lem:plug_mds}.

\begin{proof}[Proof of Lemma \ref{lem:plug_mds}]
Since $\wh\theta_n$ is $\gG_{n-1}$-measurable,
\begin{equation*}
\frac{1}{n}\sum_{t=1}^{n}\one\{\wh\theta_t \in A\}(\log E_{\wh\theta_t}(X_t) - \eta(\wh\theta_t))
\end{equation*}
is the average of a martingale difference sequence with respect to the filtration $(\gG_n)_{n=0}^{\infty}$. We verify that the conditions of Lemma \ref{lem:mds_slln} are satisfied. Let us define the sequence $(Z_n)_{n=1}^{\infty}$ by
\begin{equation*}
Z_n := \sup_{\theta \in A}|\log E_{\theta}(X_n) - \eta(\theta)|\,.
\end{equation*}
Since $X_1, X_2, \dots$ are i.i.d., $Z_1, Z_2, \dots$ are also i.i.d., and for each $n \geq 1$, $Z_n$ is independent of $\gG_{n-1}$. From the definition of $Z_n$, it follows that
\begin{equation*}
\one\{\wh\theta_t \in A\}(\log E_{\wh\theta_t}(X_t) - \eta(\wh\theta_t)) \leq \one\{\wh\theta_t \in A\}|\log E_{\wh\theta_t}(X_t) - \eta(\wh\theta_t)| \leq Z_t\,.
\end{equation*}
Finally, by compactness of $A$ and Lemma \ref{lem:berk_2},
\begin{equation*}
\sE_{\hQ}[Z_1] \leq \sE_{\hQ}\bigg[\sup_{\theta \in A}|\log E_{\theta}(X_1)|\bigg] + \sup_{\theta \in A}|\eta(\theta)| < \infty\,.
\end{equation*}
We have now verified that the conditions for Lemma \ref{lem:mds_slln} are satisfied, which means that
\begin{equation*}
\frac{1}{n}\sum_{t=1}^{n}\one\{\wh\theta_t \in A\}(\log E_{\wh\theta_t}(X_t) - \eta(\wh\theta_t)) \convas 0\,.
\end{equation*}
This concludes the proof.
\end{proof}

To prove Lemma \ref{lem:ex_consistent_growth}, we use the following characterization of uniform integrability. This characterization can be found in, for example, Theorem 6.5.1 in \citet{resnick1999probability}.

\begin{lemma}
\label{lem:ui_char}
A sequence $(X_n)_{n=1}^{\infty}$ of random variables on $(\Omega, \gF, \sP)$ is uniformly integrable if and only if both of the following conditions hold:
\begin{enumerate}[(i)]
\item $\sup_{n \geq 1}\sE[|X_n|] < \infty$.
\item For every $\eps > 0$, there exists $\delta > 0$ such that for all events $B$ with $\sP(B) < \delta$, $\sup_{n \geq 1}\sE[|X_n|\one\{B\}] < \eps$.
\end{enumerate}
\end{lemma}

\section{Proofs for Section \ref{sec:mix}}

\subsection{Proof of Theorem \ref{thm:mix_geq_esssup}}
\label{sec:mix_geq_proof}

\begin{proof}[Proof of Theorem \ref{thm:mix_geq_esssup}]
Fix an arbitrary $\eps \in (0, \eps_0]$. By definition of the essential supremum, we must have $\nu_1(\Theta_{\eps}^{\mathrm{ess}}) > 0$. By Assumption \ref{ass:int_geq_esssup}, for $(\nu_1 \otimes \hQ)$-almost all $(\theta, x) \in \Theta_{\eps}^{\mathrm{ess}} \times \gX$, $|\log E_{\theta}(x)| < \infty$. Let us define the probability measure $\rho \in \gM_1(\Theta_{\eps}^{\mathrm{ess}})$ by $\rho(A) := \nu_1(A)/\nu_1(\Theta_{\eps}^{\mathrm{ess}})$ for all $A \in \gB(\Theta_{\eps}^{\mathrm{ess}})$. For all $\theta \in \Theta_{\eps}^{\mathrm{ess}}$, we can take $d\nu_1/d\rho(\theta) = \nu_1(\Theta_{\eps}^{\mathrm{ess}})$. By Jensen's inequality,
\begin{align*}
\sE_{\hQ}[\log \Mm_n] &= \sE_{\hQ}\bigg[\log \int_{\Theta}\prod_{t=1}^{n}E_{\theta}(X_t)\nu_1(d\theta)\bigg]\\
&\geq \sE_{\hQ}\bigg[\log \int_{\Theta_{\eps}^{\mathrm{ess}}}\prod_{t=1}^{n}E_{\theta}(X_t)\nu_1(d\theta)\bigg]\\
&= \log \nu_1(\Theta_{\eps}^{\mathrm{ess}}) + \sE_{\hQ}\bigg[\log \int_{\Theta_{\eps}^{\mathrm{ess}}}\prod_{t=1}^{n}E_{\theta}(X_t)\rho(d\theta)\bigg]\\
&\geq \log \nu_1(\Theta_{\eps}^{\mathrm{ess}}) + \sE_{\hQ}\bigg[\int_{\Theta_{\eps}^{\mathrm{ess}}}\sum_{t=1}^{n}\log E_{\theta}(X_t)\rho(d\theta)\bigg]\,.
\end{align*}
Next, we verify that under Assumption \ref{ass:int_geq_esssup}, the condition for Fubini's theorem holds. By Tonelli's theorem, the triangle inequality and Assumption \ref{ass:int_geq_esssup},
\begin{align*}
\int_{\Theta_{\eps}^{\mathrm{ess}} \times \gX^n}\bigg|\sum_{t=1}^{n}\log E_{\theta}(x_t)\bigg|(\rho \otimes \hQ^n)(d\theta, d x_{1:n}) &= \int_{\Theta_{\eps}^{\mathrm{ess}}}\sE_{\hQ}\bigg[\bigg|\sum_{t=1}^{n}\log E_{\theta}(X_t)\bigg|\bigg]\rho(d\theta)\\
&= \frac{1}{\nu_1(\Theta_{\eps}^{\mathrm{ess}})}\int_{\Theta_{\eps}^{\mathrm{ess}}}\sE_{\hQ}\bigg[\bigg|\sum_{t=1}^{n}\log E_{\theta}(X_t)\bigg|\bigg]\nu_1(d\theta)\\
&\leq \frac{n}{\nu_1(\Theta_{\eps}^{\mathrm{ess}})}\int_{\Theta_{\eps}^{\mathrm{ess}}}\sE_{\hQ}[|\log E_{\theta}(X_1)|]\nu_1(d\theta) < \infty\,.
\end{align*}
Applying Fubini's theorem to the first inequality, we obtain
\begin{equation*}
\frac{1}{n}\sE_{\hQ}[\log \Mm_n] \geq \frac{1}{n}\log\nu_1(\Theta_{\eps}^{\mathrm{ess}}) + \frac{1}{n}\int_{\Theta_{\eps}^{\mathrm{ess}}}n\eta(\theta)\rho(d\theta) \geq \frac{1}{n}\log\nu_1(\Theta_{\eps}^{\mathrm{ess}}) + \eta^{\mathrm{ess}} - \eps\,.
\end{equation*}
Since $\eps$ was arbitrary, taking the limit as $n$ goes to $\infty$ gives the first inequality that we wanted. We turn our attention to the second claim. Fix $\eps \in (0, \eps_0]$. By definition of the essential supremum and Assumption \ref{ass:int_geq_esssup}, we must have $\nu_1(\Theta_{\eps/2}^{\mathrm{ess}}) > 0$ and
\begin{equation*}
\int_{\Theta_{\eps/2}^{\mathrm{ess}}}\sE_{\hQ}[|\log E_{\theta}(X_1)|]\nu_1(d\theta) < \infty\,.
\end{equation*}
Therefore, there exists a $\nu_1$-null set $A_0$ such that for all $\theta \in \Theta_{\eps/2}^{\mathrm{ess}}\setminus A_0$, $\sE_{\hQ}[|\log E_{\theta}(X_1)|] < \infty$. In particular, by the strong law of large numbers, for all $\theta \in \Theta_{\eps/2}^{\mathrm{ess}}\setminus A_0$, $L_n(\theta) \convas \eta(\theta)$. For all $n \geq 1$,
\begin{equation*}
\exp(n(\eps - \eta^{\mathrm{ess}}))\Mm_n \geq \int_{\Theta_{\eps/2}^{\mathrm{ess}}\setminus A_0}\exp(n(\eps - \eta^{\mathrm{ess}} + L_n(\theta)))\nu_1(d\theta)\,.
\end{equation*}
For all $\theta \in \Theta_{\eps/2}^{\mathrm{ess}}\setminus A_0$, with $\hQ$-probability one,
\begin{equation*}
\liminf_{n \to \infty}\exp(n(\eps - \eta^{\mathrm{ess}} + L_n(\theta))) \geq \liminf_{n \to \infty}\exp(n\eps/2) = \infty\,.
\end{equation*}
By Fatou's lemma, with $\hQ$-probability one,
\begin{equation*}
\liminf_{n \to \infty}\exp(n(\eps - \eta^{\mathrm{ess}}))\Mm_n = \infty\,.
\end{equation*}
This implies that $\hQ(\Mm_n \leq \exp(n(\eta^{\mathrm{ess}} - \eps)), ~\mathrm{i.o.}) = 0$. Since $\eps \in (0, \eps_0]$ was arbitrary, this gives us the second inequality that we wanted.
\end{proof}

\section{Proofs for Section \ref{sec:mode_plug}}

\subsection{Auxiliary lemmas}

\begin{lemma}
\label{lem:finite_empirical_e}
If Assumption \ref{ass:int} is satisfied, then $\hQ(\forall n \geq 1, \forall \theta \in \Theta, |L_n(\theta)| < \infty) = 1$.
\end{lemma}

\begin{proof}
We use the same method as in Lemma \ref{lem:plug-in_finite}. As we argued before, by Assumption \ref{ass:int} and Lindel\"{o}f's theorem, we can find a countable open cover $\{G_k: k \in \sN\}$ of $\Theta$ such that, for each $k \in \sN$,
\begin{equation*}
\hQ({\textstyle \sup_{\theta \in G_k}}|\log E_{\theta}(X_n)| < \infty) = 1\,.
\end{equation*}
This means that, for each $k \in \sN$, there is a $\hQ$-null set $A_k$ such that for all $\omega \in A_k^{\mathsf{c}}$, $\sup_{\theta \in G_k}|\log E_{\theta}(X_n(\omega))| < \infty$. Since $\{G_k: k \in \sN\}$ is an open cover of $\Theta$, we can find a function $K: \Theta \to \sN$ such that, for all $\theta \in \Theta$, $\theta \in G_{K(\theta)}$. Now, for all $\omega \in \cap_{k \in \sN}A_k^{\mathsf{c}}$ and $\theta \in \Theta$,
\begin{equation*}
|\log E_{\theta}(X_n(\omega))| \leq \sup_{\vartheta \in G_{K(\theta)}}|\log E_{\vartheta}(X_n(\omega))| < \infty\,.
\end{equation*}
This shows that, for each $n \geq 1$, $\hQ(\forall \theta \in \Theta, |\log E_{\theta}(X_n)| < \infty) = 1$. The proof is completed by noticing that $\hQ(\forall n \geq 1, \forall \theta \in \Theta, |L_n(\theta)| < \infty)$ is the $\hQ$-probability of a countable intersection of these events.
\end{proof}

\begin{lemma}
\label{lem:sub_sep}
If $\Theta$ is a Polish space, then every subset of $\Theta$ is separable.
\end{lemma}

\begin{proof}
Since $\Theta$ is a Polish space, it is second countable (see e.g. Theorem C in Section 18 of \citealp{simmons1963introduction}). This means that we can find a countable open base $\{B_n: n \in \sN\}$ for $\Theta$. Fix any subset $T \subseteq \Theta$. If $T$ is empty, it is trivially separable, so we may assume that $T$ is non-empty. Let $G$ be a non-empty open set in $T$, and let $\theta$ be a point in $G$. We can express $G$ as $G = V \cap T$, where $V$ is an open set in $\Theta$. Since $\{B_n: n \in \sN\}$ is an open base for $\Theta$, we can find $B_n$ such that $\theta \in B_n \subseteq V$, which means $\theta \in B_n \cap T \subseteq G$. This shows that $\{B_n \cap T: n \in \sN\}$ is a countable open base for $T$. We assume, as we may, that for each $n \in \sN$, $B_n \cap T$ is non-empty. If this was not the case, we could take the subclass of all non-empty sets in $\{B_n \cap T: n \in \sN\}$ for the open base. By the axiom of choice, we can choose a countable set $\{\theta_n: n \in \sN\} \subset T$ such that $\theta_n \in B_n \cap T$ for every $n \in \sN$. We claim that $\{\theta_n\}$ is a dense subset of $T$. Fix $\theta \in T$ and let $U$ be any neighborhood of $\theta$. Since $\{B_n \cap T: n \in \sN\}$ is an open base, there exists $n \in \sN$ such that $\theta \in B_n \cap T \subseteq U$, which means that $\theta_n \in U$. This means that $\{\theta_n : n \in \sN\}$ is a countable subset of $T$ that intersects every neighborhood of $\theta$. Hence $T$ is separable.
\end{proof}

\subsection{Proof of Lemma \ref{lem:berk_mle_consistency}}
\label{sec:mle_cons}

\begin{proof}[Proof of Lemma \ref{lem:berk_mle_consistency}]
Fix any $\eps > 0$. First, we show that with $\hQ$-probability one, the limes inferior of $L_n(\wh\theta_{n+1})$ is at least $\eta^{*}$. By Corollary \ref{cor:co_compact_upper}, there exists a co-compact set $A \subseteq \Theta$ such that
\begin{equation*}
\limsup_{n \to \infty}\sE_{\hQ}[{\textstyle \sup_{\theta \in A}}L_n(\theta)] < \eta^* - \eps\,,
\end{equation*}
and, with $\hQ$-probability one,
\begin{equation}
\limsup_{n \to \infty}\sup_{\theta \in A}L_n(\theta) < \eta^* - \eps\,.\label{eqn:mle_con_1}
\end{equation}
For any $\theta \in A$,
\begin{equation*}
\eta(\theta) = \limsup_{n \to \infty}\sE_{\hQ}[L_n(\theta)] \leq \limsup_{n \to \infty}\sE_{\hQ}[{\textstyle \sup_{\theta \in A}}L_n(\theta)] < \eta^* - \eps\,,
\end{equation*}
which means that $\theta \notin \Theta_{\eps}$. Therefore, $\Theta_{\eps} \subseteq A^{\mathsf{c}}$. Since $(\wh\theta_n)_{n=1}^{\infty}$ is an approximate MLE,
\begin{equation*}
\hQ(L_n(\wh\theta_{n+1}) > {\textstyle \sup_{\theta \in \Theta}}L_{n}(\theta) - \eps_{n+1}, ~\mathrm{ev}) = 1\,.
\end{equation*}
It follows that there must exist a random variable $N_1: \Omega \to \sN$ and a $\hQ$-null set $A_1$ such that for all $\omega \in A_1^{\mathsf{c}}$ and all $n \geq N_1(\omega)$,
\begin{equation*}
L_n(\wh\theta_{n+1}(\omega), \omega) > \sup_{\theta \in \Theta}L_n(\theta, \omega) - \eps_{n+1}\,.
\end{equation*}
Fix any $\delta > 0$. By the uniform law of large numbers in Lemma \ref{lem:uniform_llns}, $\sup_{\theta \in A^{\mathsf{c}}}|L_n(\theta) - \eta(\theta)| \convas 0$. Thus there exists a random variable $N_2: \Omega \to \sN$ and a $\hQ$-null set $A_2$ such that for all $\omega \in A_2^{\mathsf{c}}$ and all $n \geq N_2(\omega)$,
\begin{equation*}
\sup_{\theta \in A^{\mathsf{c}}}|L_n(\theta, \omega) - \eta(\theta)| < \frac{\delta}{2}\,.
\end{equation*}
Since $\eps_n \downarrow 0$, there exists a positive integer $N_3$ such that for all $n \geq N_3$, $\eps_{n+1} < \frac{\delta}{2}$. Putting this together, for all $\omega \in A_1^{\mathsf{c}}\cap A_2^{\mathsf{c}}$ and all $n \geq \max(N_1(\omega), N_2(\omega), N_3)$,
\begin{align*}
L_n(\wh\theta_{n+1}(\omega), \omega) &> \sup_{\theta \in \Theta}L_n(\theta, \omega) - \eps_{n+1}\\
&\geq \sup_{\theta \in A^{\mathsf{c}}}L_n(\theta, \omega) - \eps_{n+1}\\
&\geq \sup_{\theta \in A^{\mathsf{c}}}\eta(\theta) - \sup_{\theta \in A^{\mathsf{c}}}|L_n(\theta, \omega) - \eta(\theta)| - \eps_{n+1}\\
&> \eta^* - \delta\,,
\end{align*}
where we used the fact that $\Theta_{\eps} \subseteq A^{\mathsf{c}}$. Since $\delta$ was arbitrary, we have shown that, with $\hQ$-probability one,
\begin{equation}
\liminf_{n \to \infty}L_n(\wh\theta_{n+1}) \geq \eta^{*}\,.\label{eqn:mle_con_2}
\end{equation}
Finally, we show that $\hQ(\wh\theta_n \in \Theta_{\eps}, ~\mathrm{ev}) = 1$. It follows from \eqref{eqn:mle_con_1} that there exists a random variable $N_1: \Omega \to \sN$ and a $\hQ$-null set $A_1$ such that for all $\omega \in A_1^{\mathsf{c}}$ and all $n \geq N_1(\omega)$,
\begin{equation*}
\sup_{\theta \in A}L_n(\theta, \omega) < \eta^{*} - \frac{2\eps}{3}\,.
\end{equation*}
It follows from \eqref{eqn:mle_con_2} that there exists a random variable $N_2: \Omega \to \sN$ and a $\hQ$-null set $A_2$ such that for all $\omega \in A_2^{\mathsf{c}}$ and all $n \geq N_2(\omega)$,
\begin{equation*}
L_n(\wh\theta_{n+1}(\omega), \omega) > \eta^{*} - \frac{\eps}{3}\,.
\end{equation*}
We observe that for all $\omega \in A_1^{\mathsf{c}} \cap A_2^{\mathsf{c}}$ and all $n \geq \max(N_1(\omega), N_2(\omega))$, $L_n(\wh\theta_{n+1}(\omega), \omega) > \sup_{\theta \in A}L_n(\theta, \omega)$, which means that $\wh\theta_{n+1}(\omega) \in A^{\mathsf{c}}$. By Lemma \ref{lem:uniform_llns}, there exists a random variable $N_3: \Omega \to \sN$ and a $\hQ$-null set $A_3$ such that for all $\omega \in A_3^{\mathsf{c}}$ and all $n \geq N_3(\omega)$,
\begin{equation*}
\sup_{\theta \in A^{\mathsf{c}}}|L_n(\theta, \omega) - \eta(\theta)| < \frac{\eps}{3}\,.
\end{equation*}
Putting everything together, for all $\omega \in A_1^{\mathsf{c}} \cap A_2^{\mathsf{c}} \cap A_3^{\mathsf{c}}$ and all $n \geq \max(N_1(\omega), N_2(\omega), N_3(\omega))$,
\begin{align*}
\eta(\wh\theta_{n+1}(\omega)) &\geq L_n(\wh\theta_{n+1}(\omega), \omega) - \sup_{\theta \in A^{\mathsf{c}}}|\eta(\theta) - L_n(\theta, \omega)| > \eta^{*} - \eps\,,
\end{align*}
which means that $\wh\theta_{n+1}(\omega) \in \Theta_{\eps}$. It follows that $\hQ(\wh\theta_{n} \in \Theta_{\eps}, ~\mathrm{ev}) = 1$.
\end{proof}

\subsection{Proof of Lemma \ref{lem:berk_mode_consistency}}
\label{sec:mode_cons}

\begin{proof}[Proof of Lemma \ref{lem:berk_mode_consistency}]
Fix any $\eps > 0$. First, we show that with $\hQ$-probability one, the limes inferior of $f_n(\wh\theta_{n+1})$ is at least $\eta^{\mathrm{ess}}$. By Corollary \ref{cor:co_compact_upper}, there exists a co-compact set $A \subseteq \Theta$ such that
\begin{equation*}
\limsup_{n \to \infty}\sE_{\hQ}[{\textstyle \sup_{\theta \in A}}L_n(\theta)] < \eta^{\mathrm{ess}} - \eps\,,
\end{equation*}
and, with $\hQ$-probability one,
\begin{equation}
\limsup_{n \to \infty}\sup_{\theta \in A}L_n(\theta) < \eta^{\mathrm{ess}} - \eps\,.\label{eqn:mode_con_1}
\end{equation}
For any $\theta \in A$,
\begin{equation*}
\eta(\theta) = \limsup_{n \to \infty}\sE_{\hQ}[L_n(\theta)] \leq \limsup_{n \to \infty}\sE_{\hQ}[{\textstyle \sup_{\theta \in A}}L_n(\theta)] < \eta^{\mathrm{ess}} - \eps\,,
\end{equation*}
which means that $\theta \notin \Theta_{\eps}^{\mathrm{ess}}$. Therefore, $\Theta_{\eps}^{\mathrm{ess}} \subseteq A^{\mathsf{c}}$. Since $(\wh\theta_n)_{n=1}^{\infty}$ is an approximate posterior mode,
\begin{equation*}
\hQ(f_n(\wh\theta_{n+1}) > {\textstyle \sup_{\theta \in \Theta}}f_{n}(\theta) - \eps_{n+1}, ~\mathrm{ev}) = 1\,.
\end{equation*}
It follows that there must exist a random variable $N_1: \Omega \to \sN$ and a $\hQ$-null set $A_1$ such that for all $\omega \in A_1^{\mathsf{c}}$ and all $n \geq N_1(\omega)$,
\begin{equation*}
f_n(\wh\theta_{n+1}(\omega), \omega) > \sup_{\theta \in \Theta}f_n(\theta, \omega) - \eps_{n+1}\,.
\end{equation*}
Fix any $\delta \in (0, \eps)$. By the uniform law of large numbers in Lemma \ref{lem:uniform_llns}, $\sup_{\theta \in A^{\mathsf{c}}}|L_n(\theta) - \eta(\theta)| \convas 0$. Thus there exists a random variable $N_2: \Omega \to \sN$ and a $\hQ$-null set $A_2$ such that for all $\omega \in A_2^{\mathsf{c}}$ and all $n \geq N_2(\omega)$,
\begin{equation*}
\sup_{\theta \in A^{\mathsf{c}}}|L_n(\theta, \omega) - \eta(\theta)| < \delta/5\,.
\end{equation*}
For each $n \geq 1$, let us define the set $B_{n} := \{\theta \in \Theta: d\nu_1/d\lambda(\theta) \geq 1/n\}$. Since $n^{-1}\log n \to 0$, there exists $N_3$ such that for all $n \geq N_3$, $n^{-1}\log n < \delta/5$. Similarly, since $\eps_n \downarrow 0$, there exists a positive integer $N_4$ such that for all $n \geq N_4$, $\eps_{n+1} < \delta/5$. Putting this together, for all $\omega \in A_1^{\mathsf{c}}\cap A_2^{\mathsf{c}}$ and all $n \geq \max(N_1(\omega), N_2(\omega), N_3, N_4)$,
\begin{align*}
f_n(\wh\theta_{n+1}(\omega), \omega) &> \sup_{\theta \in \Theta}f_n(\theta, \omega) - \eps_{n+1}\\
&\geq \sup_{\theta \in A^{\mathsf{c}}\cap B_n}\bigg\{\frac{1}{n}\log\dd{}{\nu_1}{\lambda}(\theta) + L_n(\theta, \omega)\bigg\} - \eps_{n+1}\\
&\geq \sup_{\theta \in A^{\mathsf{c}}\cap B_n}L_n(\theta, \omega) - \frac{1}{n}\log n - \eps_{n+1}\\
&\geq \sup_{\theta \in A^{\mathsf{c}}\cap B_n}\eta(\theta) - \sup_{\theta \in A^{\mathsf{c}}}|L_n(\theta, \omega) - \eta(\theta)| - \frac{1}{n}\log n - \eps_{n+1}\\
&> \sup_{\theta \in A^{\mathsf{c}}\cap B_n}\eta(\theta) - \frac{3\delta}{5}\,.
\end{align*}
By Lemma \ref{lem:esssup_of_e}, $\eta^{\mathrm{ess}} = \sup_{\theta \in \supp(\nu_1)}\eta(\theta)$. Therefore, there must exist $\vartheta_1 \in \supp(\nu_1)$ such that $\eta(\vartheta_1) > \eta^{\mathrm{ess}} - \delta/5$. Since $\eta$ is continuous on $\Theta$ (by Lemma \ref{lem:berk_2}), there exists a neighborhood $V$ of $\vartheta_1$ such that for all $\theta \in V$, $|\eta(\theta) - \eta(\vartheta_1)| < \delta/5$. Since $\vartheta_1 \in \supp(\nu_1)$, $\nu_1(V) > 0$. There must be a point $\vartheta_2 \in V$ such that $d\nu_1/d\lambda(\vartheta_2) > 0$, since if this was not the case then we would have $\nu_1(V) = 0$. Let us define $N_5 := \lceil (d\nu_1/d\lambda(\vartheta_2))^{-1}\rceil$. For all $n \geq N_5$, $\vartheta_2 \in B_n$. Since $\vartheta_2 \in V$,
\begin{equation*}
\eta(\vartheta_2) > \eta(\vartheta_1) - \frac{\delta}{5} > \eta^{\mathrm{ess}} - \frac{2\delta}{5}\,.
\end{equation*}
Since $\delta < \eps$, this means that $\vartheta_2 \in \Theta_{\eps}^{\mathrm{ess}} \subseteq A^{\mathsf{c}}$. Putting everything together, for all $\omega \in A_1^{\mathsf{c}} \cap A_2^{\mathsf{c}}$ and all $n \geq \max(N_1(\omega), N_2(\omega), N_3, N_4, N_5)$,
\begin{align*}
f_n(\wh\theta_{n+1}(\omega), \omega) > \sup_{\theta \in A^{\mathsf{c}}\cap B_n}\eta(\theta) - \frac{3\delta}{5} \geq \eta(\vartheta_2) - \frac{3\delta}{5} > \eta^{\mathrm{ess}} - \delta\,.
\end{align*}
Since $\delta$ was arbitrary, we have shown that, with $\hQ$-probability one,
\begin{equation}
\liminf_{n \to \infty}f_n(\wh\theta_{n+1}) \geq \eta^{\mathrm{ess}}\,.\label{eqn:mode_con_2}
\end{equation}
Finally, we show that $\hQ(\wh\theta_n \in \Theta_{\eps}^{\mathrm{ess}}, ~\mathrm{ev}) = 1$. It follows from \eqref{eqn:mode_con_1} that there exists a random variable $N_1: \Omega \to \sN$ and a $\hQ$-null set $A_1$ such that for all $\omega \in A_1^{\mathsf{c}}$ and all $n \geq N_1(\omega)$,
\begin{equation*}
\sup_{\theta \in A}f_n(\theta, \omega) < \eta^{\mathrm{ess}} - \frac{2\eps}{3}\,.
\end{equation*}
It follows from \eqref{eqn:mode_con_2} that there exists a random variable $N_2: \Omega \to \sN$ and a $\hQ$-null set $A_2$ such that for all $\omega \in A_2^{\mathsf{c}}$ and all $n \geq N_2(\omega)$,
\begin{equation*}
f_n(\wh\theta_{n+1}(\omega), \omega) > \eta^{\mathrm{ess}} - \frac{\eps}{3}\,.
\end{equation*}
We observe that for all $\omega \in A_1^{\mathsf{c}} \cap A_2^{\mathsf{c}}$ and all $n \geq \max(N_1(\omega), N_2(\omega))$, $f_n(\wh\theta_{n+1}(\omega), \omega) > \sup_{\theta \in A}f_n(\theta, \omega)$, which means that $\wh\theta_{n+1}(\omega) \in A^{\mathsf{c}}$. By Lemma \ref{lem:uniform_llns}, there exists a random variable $N_3: \Omega \to \sN$ and a $\hQ$-null set $A_3$ such that for all $\omega \in A_3^{\mathsf{c}}$ and all $n \geq N_3(\omega)$,
\begin{equation*}
\sup_{\theta \in A^{\mathsf{c}}}|L_n(\theta, \omega) - \eta(\theta)| < \frac{\eps}{3}\,.
\end{equation*}
Let $M$ be the bound on the prior density that is given by Assumption \ref{ass:bounded_density}. If we set $N_4 := \lceil (3/\eps)\log M\rceil$, then for all $n \geq N_4$, $n^{-1}\log M \leq \eps/3$. Putting everything together, for all $\omega \in A_1^{\mathsf{c}} \cap A_2^{\mathsf{c}} \cap A_3^{\mathsf{c}}$ and all $n \geq \max(N_1(\omega), N_2(\omega), N_3(\omega), N_4)$,
\begin{align*}
\eta(\wh\theta_{n+1}(\omega)) &\geq f_n(\wh\theta_{n+1}(\omega), \omega) - \sup_{\theta \in A^{\mathsf{c}}}|\eta(\theta) - L_n(\theta)| - \frac{1}{n}\log \dd{}{\nu_1}{\lambda}(\wh\theta_{n+1}(\omega)) > \eta^{\mathrm{ess}} - \eps\,,
\end{align*}
which means that $\wh\theta_{n+1}(\omega) \in \Theta_{\eps}^{\mathrm{ess}}$. It follows that $\hQ(\wh\theta_{n} \in \Theta_{\eps}^{\mathrm{ess}}, ~\mathrm{ev}) = 1$.
\end{proof}

\section{Proofs for Section \ref{sec:mean_plug}}

\subsection{Some properties of the Bochner integral}
\label{sec:bochner}

We give the definition and some properties of the Bochner integral. Recall that, under Assumption \ref{ass:banach}, $\Theta$ is a countable intersection of convex open subsets of a separable Banach space $\gS$. We say that a function $\varphi: \Theta \to \gS$ that takes only a finite number of values, say $\theta_1, \dots, \theta_m \in \gS$, is a simple function if $B_i := \varphi^{-1}(\{\theta_i\}) \in \gB(\Theta)$ for each $i \in [m]$. The standard representation of a simple function is given by $\varphi(\theta) = \sum_{i=1}^{m}\one\{\theta \in B_i\}\theta_i$. The integral of a simple function $\varphi$ is the vector in $\gS$ given by
\begin{equation*}
\int_{\Theta}\varphi(\theta)\nu(d\theta) = \sum_{i=1}^{m}\nu(B_i)\theta_i\,.
\end{equation*}
For any measurable set $A \in \gB(\Theta)$, the integral of a simple function $\varphi$ over $A$ is
\begin{equation*}
\int_{A}\varphi(\theta)\nu(d\theta) = \int_{\Theta}\one\{\theta \in A\}\varphi(\theta)\nu(d\theta)\,.
\end{equation*}
A function $f: \Theta \to \gS$ is strongly $\nu$-measurable if there exists a sequence $(\varphi_n)_{n=1}^{\infty}$ of simple functions such that $\lim_{n \to \infty}\|f(\theta) - \varphi_n(\theta)\| = 0$ for $\nu$-almost all $\theta \in \Theta$. A strongly $\nu$-measurable function $f: \Theta \to \gS$ is Bochner integrable if there exists a sequence $(\varphi_n)_{n=1}^{\infty}$ of simple functions such that $\theta \mapsto \|f(\theta) - \varphi_n(\theta)\|$ is Lebesgue integrable for every $n \geq 1$ and 
\begin{equation*}
\lim_{n \to \infty}\int_{\Theta}\|f(\theta) - \varphi_n(\theta)\|\nu(d\theta) = 0\,.
\end{equation*}
If this is the case, then for each measurable set $A \in \gB(\Theta)$, the Bochner integral of $f$ over $A$ is defined by
\begin{equation*}
\int_{A}f(\theta)\nu(d\theta) = \lim_{n \to \infty}\int_{A}\varphi_n(\theta)\nu(d\theta)\,.
\end{equation*}
We will use the definition of the Bochner integral to establish some of its properties. In the special case where $\gS = \sR$, the Bochner integral agrees with the Lebesgue integral, so we can think of the Bochner integral as a generalization of the Lebesgue integral for vector-valued functions. Since we only consider integration with respect to probability measures, Theorem 11.44 in \citet{aliprantis2006infinite} gives a more manageable criterion to check whether a function is Bochner integrable. In particular, for any probability measure $\nu \in \gM_1(\Theta)$, $f : \Theta \to \gS$ is Bochner integrable if and only if $\int_{\Theta}\|f(\theta)\|\nu(d\theta) < \infty$. Theorem 11.43 in \citet{aliprantis2006infinite} states that the Bochner integral is linear in the following sense.
\begin{lemma}
\label{lem:bochner_linear}
Suppose that Assumption \ref{ass:banach} is satisfied. If $f, g$ are two Bochner integrable functions from $\Theta$ to $\gS$ and $\alpha, \beta \in \sR$, then $\alpha f + \beta g$ is Bochner integrable and, for every $A \in \gB(\Theta)$,
\begin{equation*}
\int_{A}(\alpha f(\theta) + \beta g(\theta))\nu(d\theta) = \alpha\int_{A}f(\theta)\nu(d\theta) + \beta\int_{A}g(\theta)\nu(d\theta)\,.
\end{equation*}
\end{lemma}

Lemma 11.45 in \citet{aliprantis2006infinite} states that Bochner integration commutes with bounded linear mappings.
\begin{lemma}
\label{lem:bochner_linear_commute}
Let $f: \Theta \to \gS$ be Bochner integrable and let $\gS^{\prime}$ be another Banach space. If $T: \gS \to \gS^{\prime}$ is a bounded linear map, then $T \circ f: \Theta \to \gS^{\prime}$ is also Bochner integrable and
\begin{equation*}
\int_{\Theta}(T \circ f)(\theta)\nu(d\theta) = T\bigg(\int_{\Theta}f(\theta)\nu(d\theta)\bigg)\,.
\end{equation*}
\end{lemma}

Lemma 11.35 in \citet{aliprantis2006infinite} states that the Bochner integral of any simple function satisfies a triangle inequality. The following lemma gives the same inequality for any Bochner integrable function.
\begin{lemma}
\label{lem:bochner_triangle}
Suppose that Assumption \ref{ass:banach} is satisfied. For any measurable set $A \in \gB(\Theta)$, any probability measure $\nu \in \gM_1(\Theta)$ and any Bochner integrable function $f: \Theta \to \gS$,
\begin{equation*}
\bigg\|\int_{A}f(\theta) \nu(d\theta)\bigg\| \leq \int_{A}\|f(\theta)\|\nu(d\theta)\,.
\end{equation*}
\end{lemma}

\begin{proof}
By Lemma 11.35 in \citet{aliprantis2006infinite}, for a simple function $\varphi: \Theta \to \gS$,
\begin{equation*}
\bigg\|\int_{A}\varphi(\theta)\nu(d\theta)\bigg\| \leq \int_{A}\|\varphi(\theta)\|\nu(d\theta)\,.
\end{equation*}
Fix $\eps > 0$. Since $f$ is Bochner integrable, there exists a sequence of simple functions $(\varphi_n)_{n=1}^{\infty}$ and an integer $N \geq 1$ such that, for all $n \geq N$,
\begin{equation*}
\int_{A}\|f(\theta) - \varphi_n(\theta)\|\nu(d\theta) < \frac{\eps}{2}\,,
\end{equation*}
and
\begin{equation*}
\bigg\|\int_{A}f(\theta)\nu(d\theta) - \int_{A}\varphi_n(\theta)\nu(d\theta)\bigg\| < \frac{\eps}{2}\,.
\end{equation*}
By the ordinary triangle inequality in $\gS$ and linearity of the Lebesgue integral, we get
\begin{align*}
\bigg\|\int_{A}f(\theta)\nu(d\theta)\bigg\| &\leq \bigg\|\int_{A}\varphi_N(\theta)\nu(d\theta)\bigg\| + \bigg\|\int_{A}f(\theta)\nu(d\theta) - \int_{A}\varphi_N(\theta)\nu(d\theta)\bigg\|\\
&\leq \int_{A}\|\varphi_N(\theta)\|\nu(d\theta) + \frac{\eps}{2}\\
&\leq \int_{A}\|f(\theta)\|\nu(d\theta) + \int_{A}\|\varphi_N(\theta) - f(\theta)\|\nu(d\theta) + \frac{\eps}{2}\\
&\leq \int_{A}\|f(\theta)\|\nu(d\theta) + \eps\,.
\end{align*}
Since $\eps > 0$ was arbitrary, this gives us the inequality that we wanted.
\end{proof}

The next lemma states that the Radon-Nikodym formula for the Lebesgue integral (see e.g. Theorem 13.23 in \citealp{aliprantis2006infinite}) applies to the Bochner integral as well.

\begin{lemma}
\label{lem:bochner_rd}
Suppose that Assumption \ref{ass:banach} is satisfied, and let $\rho, \nu \in \gM_1(\Theta)$ be two probability measures on $\Theta$ such that $\rho \ll \nu$. For any $A \in \gB(\Theta)$, if $f: \Theta \to \gS$ is a Bochner integrable function under $\rho$, then
\begin{equation*}
\int_{A}f(\theta)\rho(d\theta) = \int_{A}f(\theta)\dd{}{\rho}{\nu}(\theta)\nu(d\theta)\,.
\end{equation*}
\end{lemma}

\begin{proof}
Fix $\eps > 0$. We suppose, as we may, that $A = \Theta$. If this was not the case, then we could replace $f(\theta)$ by $\one\{\theta \in A\}f(\theta)$. Let $g(\theta)$ be any version of the Radon-Nikodym derivative $d\rho/d\nu(\theta)$. By Theorem 13.23 from \citet{aliprantis2006infinite},
\begin{equation*}
\int_{\Theta}\|f(\theta)g(\theta)\|\nu(d\theta) = \int_{\Theta}\|f(\theta)\|g(\theta)\nu(d\theta) = \int_{\Theta}\|f(\theta)\|\rho(d\theta) < \infty\,,
\end{equation*}
which means that $f(\theta)g(\theta)$ is Bochner integrable with respect to $\nu$. All that remains is to confirm that the Bochner integral of $fg$ with respect to $\nu$ is equal to the Bochner integral of $f$ with respect to $\rho$. For any simple function $\varphi$,
\begin{equation*}
\int_{\Theta}\varphi(\theta)\rho(d\theta) = \sum_{j=1}^{m}\theta_j\rho(B_j) = \sum_{j=1}^{m}\theta_j\int_{\Theta}\one\{\theta \in B_j\}g(\theta)\nu(d\theta) = \int_{\Theta}\varphi(\theta)g(\theta)\nu(d\theta)\,.
\end{equation*}
In the final step, we used Lemma \ref{lem:bochner_linear_commute} to move each $\theta_j$ inside the integral and then Lemma \ref{lem:bochner_linear} to move the sum inside the integral as well. By definition of the Bochner integral, there must exist a sequence $(\varphi_n)_{n=1}^{\infty}$ of simple functions such that
\begin{equation*}
\lim_{n \to \infty}\int_{\Theta}\|f(\theta) - \varphi_n(\theta)\|\rho(d\theta) = 0\,.
\end{equation*}
Using Theorem 13.23 from \citet{aliprantis2006infinite} again, we get
\begin{equation*}
\lim_{n \to \infty}\int_{\Theta}\|f(\theta)g(\theta) - \varphi_n(\theta)g(\theta)\|\nu(d\theta) = \lim_{n \to \infty}\int_{\Theta}\|f(\theta) - \varphi_n(\theta)\|\rho(d\theta) = 0\,.
\end{equation*}
Together with the triangle inequality in Lemma \ref{lem:bochner_triangle}, we can now conclude that there exists an integer $N \geq 1$ such that for all $n \geq N$,
\begin{equation*}
\bigg\|\int_{\Theta}f(\theta)\rho(d\theta) - \int_{\Theta}\varphi_n(\theta)\rho(d\theta)\bigg\| < \frac{\eps}{2}\,,
\end{equation*}
and
\begin{equation*}
\bigg\|\int_{\Theta}f(\theta)g(\theta)\nu(d\theta) - \int_{\Theta}\varphi_n(\theta)g(\theta)\nu(d\theta)\bigg\| < \frac{\eps}{2}\,.
\end{equation*}
Putting everything together, we get
\begin{align*}
\bigg\|\int_{\Theta}f(\theta)\rho(d\theta) - \int_{\Theta}f(\theta)g(\theta)\nu(d\theta)\bigg\| &\leq \bigg\|\int_{\Theta}f(\theta)\rho(d\theta) - \int_{\Theta}\varphi_N(\theta)\rho(d\theta)\bigg\|\\
&+ \bigg\|\int_{\Theta}\varphi_N(\theta)\rho(d\theta) - \int_{\Theta}\varphi_N(\theta)g(\theta)\nu(d\theta)\bigg\|\\
&+ \bigg\|\int_{\Theta}\varphi_N(\theta)g(\theta)\nu(d\theta) - \int_{\Theta}f(\theta)g(\theta)\nu(d\theta)\bigg\|\\
&< \eps\,.
\end{align*}
Since $\eps$ was arbitrary, this gives us the identity that we wanted.
\end{proof}

Next, we show that when $\Theta$ is a countable intersection of open convex sets in $\gS$, the mean of any probability measure $\nu \in \gM_1(\Theta)$ is an element of $\Theta$ (when it exists).
\begin{lemma}
\label{lem:measure_convex}
If Assumption \ref{ass:banach} is satisfied, then for every probability measure $\nu \in \gM_1(\Theta)$, such that $\int_{\Theta}\|\theta\| \nu(d\theta) < \infty$,
\begin{equation*}
\int_{\Theta}\theta \nu(d\theta) \in \Theta\,.
\end{equation*}
\end{lemma}

\begin{proof}
Let us define $\mu := \int_{\Theta}\theta\nu(d\theta)$. By Assumption \ref{ass:banach}, $\Theta = \cap_{m=1}^{\infty}A_m$, where for each $m \geq 1$, $A_m$ is an open convex subset of $\gS$. Suppose that $\mu \notin A_1$. Since $A_1$ is a convex subset of $\gS$ with a non-empty interior and $\{\mu\}$ is a non-empty convex subset of $\gS$ which is disjoint from $A_1$, the interior separating hyperplane theorem in Theorem 5.67 of \citet{aliprantis2006infinite} tells us that $A_1$ and $\{\mu\}$ can be properly separated by a continuous non-zero linear functional. In particular, there exists a continuous non-zero linear functional $T: \gS \to \sR$ such that $T(\theta) \leq T(\mu)$ for all $\theta \in A_1$. Since $A_1$ is open, this inequality is actually strict. Fix any $\theta \in A_1$. Since $T$ is non-zero, we can find $\vartheta \in \gS$ such that $T(\vartheta) > 0$. Since $A_1$ is open, there must exist $t > 0$ such that $\theta + t\vartheta \in A_1$, which means that
\begin{equation*}
T(\theta) < T(\theta + t\vartheta) \leq T(\mu)\,.
\end{equation*}
This tells us that $g(\theta) := T(\mu) - T(\theta)$ is strictly positive on $A_1$, and hence strictly positive $\nu$-almost everywhere. For each $n \geq 1$, let us define the set $B_n := \{\theta \in \Theta: g(\theta) \geq 1/n\}$. Since $g$ is strictly positive $\nu$-almost everywhere, $\nu(\cup_{n=1}^{\infty}B_n) = 1$, so there must exist $n \geq 1$ such that $\nu(B_n) > 0$. From this, we get
\begin{equation*}
T(\mu) - \int_{\Theta}T(\theta)\nu(d\theta) = \int_{\Theta}g(\theta)\nu(d\theta) \geq \frac{\nu(B_n)}{n} > 0\,.
\end{equation*}
This is a contradiction, since by Lemma \ref{lem:bochner_linear_commute},
\begin{equation*}
T(\mu) - \int_{\Theta}T(\theta)\nu(d\theta) = 0\,.
\end{equation*}
Therefore, we must have $\mu \in A_1$. Since the choice $m = 1$ was arbitrary, we can conclude that $\mu \in A_m$ for every $m \geq 1$, and hence, that $\mu \in \Theta$.
\end{proof}

Finally, we show that the mean belongs to any closed convex subset of
measure one.
\begin{lemma}
\label{lem:closed_measure_convex}
Suppose that Assumption \ref{ass:banach} is satisfied. Let $A$ be a closed subset of $\Theta$ and let $\nu \in \gM_1(A)$ be any probability measure on $A$ such that $\int_{A}\|\theta\| \nu(d\theta) < \infty$. For any closed, convex subset $A^{\prime} \subseteq A$ such that $\nu(A^{\prime}) = 1$,
\begin{equation*}
\int_{A^{\prime}}\theta \nu(d\theta) \in A^{\prime}\,.
\end{equation*}
\end{lemma}

\begin{proof}
There exists a sequence $(\varphi_n)_{n=1}^{\infty}$ of simple functions taking values in $A^{\prime}$ such that
\begin{equation*}
\int_{A^{\prime}}\theta \nu(d\theta) = \lim_{n\to\infty}\int_{A^{\prime}}\varphi_n(\theta)\nu(d\theta)\,.
\end{equation*}
Fix any $n \geq 1$ and suppose that $\varphi_n$ has the standard representation $\varphi_n(\theta) = \sum_{j=1}^{m}\one\{\theta \in B_j\}\theta_j$, so that
\begin{equation*}
\int_{A^{\prime}}\varphi_n(\theta)\nu(d\theta) = \sum_{j=1}^{m}\theta_j\nu(B_j)\,.
\end{equation*}
The sets $B_1, \dots, B_m$ form a partition of $A^{\prime}$, so $\sum_{j=1}^{m}\nu(B_j) = \nu(A^{\prime}) = 1$ and $\nu(B_j) \geq 0$ for each $j \in [m]$. In particular, $\int_{A^{\prime}}\varphi_n(\theta)\nu(d\theta)$ is a convex combination of the points $\theta_1, \dots, \theta_m \in A^{\prime}$. By convexity of $A^{\prime}$, $\int_{A^{\prime}}\varphi_n(\theta)\nu(d\theta) \in A^{\prime}$ for all $n \geq 1$. This means that $\int_{A^{\prime}}\theta\nu(d\theta)$ is the limit of a sequence of elements in $A^{\prime}$. Since $A^{\prime}$ is closed, we must have $\int_{A^{\prime}}\theta\nu(d\theta) \in A^{\prime}$. This concludes the proof.
\end{proof}

\subsection{Proof of Lemma \ref{lem:mean_consistent}}
\label{sec:mean_consistent_proof}

\begin{proof}[Proof of Lemma \ref{lem:mean_consistent}]
Fix $\eps \in (0, 2\eps_0)$. For each $n \geq 1$, we define a probability kernel $\rho_n: \gX^{n-1} \times \gB(\Theta_{\eps/2}^{\mathrm{ess}}) \to [0, 1]$ by
\begin{equation*}
\rho_n(x_{1:n-1}, A) := \left\{\begin{array}{cc}
\nu_n(x_{1:n-1}, A)/\nu_n(x_{1:n-1}, \Theta_{\eps/2}^{\mathrm{ess}}) & \nu_n(x_{1:n-1}, \Theta_{\eps/2}^{\mathrm{ess}}) > 0\\
\nu_1(A)/\nu_1(\Theta_{\eps/2}^{\mathrm{ess}}) & \text{otherwise}
\end{array}\right.\,,
\end{equation*}
where $\nu_n$ is the posterior probability kernel defined in \eqref{eqn:nu_posterior_2}. To save a bit of space, we introduce the shorthand $\rho_n(A) := \rho_n(X_{1:n-1}, A)$. The mean of $\rho_n$ is
\begin{equation}
\mu_n := \int_{\Theta_{\eps/2}^{\mathrm{ess}}}\theta\rho_n(d\theta)\,.\label{eqn:mean_consistent_1}
\end{equation}
By Lemma \ref{lem:berk_2}, $\Theta_{\eps/2}^{\mathrm{ess}}$ is compact, which means that it is also bounded. Thus there exists $M > 0$ such that, for all $\theta \in \Theta_{\eps/2}^{\mathrm{ess}}$, $\|\theta\| \leq M$. Therefore,
\begin{equation*}
\int_{\Theta_{\eps/2}^{\mathrm{ess}}}\|\theta\|\rho_n(d\theta) \leq M\int_{\Theta_{\eps/2}^{\mathrm{ess}}}\rho_n(d\theta) = M\,,
\end{equation*}
so the Bochner integral on the RHS of \eqref{eqn:mean_consistent_1} is always well-defined. First, we show that (with $\hQ$-probability one) $\mu_n \in \Theta_{\eps/2}^{\mathrm{ess}}$ for every $n \geq 1$. By Assumption \ref{ass:convex_superlevel}, at least one of $\Theta_{\eps/2}^{\mathrm{ess}}$ or $\Theta_{\eps/2}^{\mathrm{ess}} \cap \supp(\nu_1)$ is convex. Suppose that $\Theta_{\eps/2}^{\mathrm{ess}}$ is convex. By Lemma \ref{lem:berk_2}, $\eta$ is continuous. Since we can write $\Theta_{\eps/2}^{\mathrm{ess}} = \eta^{-1}([\eta^{\mathrm{ess}} - \eps/2, \infty))$, $\Theta_{\eps/2}^{\mathrm{ess}}$ is a closed, convex set with $\rho_n$-measure one. By Lemma \ref{lem:closed_measure_convex}, $\mu_n \in \Theta_{\eps/2}^{\mathrm{ess}}$. Suppose that $\Theta_{\eps/2}^{\mathrm{ess}} \cap \supp(\nu_1)$ is convex. By Lemma \ref{lem:measure_one_support}, $\nu_1(\supp(\nu_1)^{\mathsf{c}}) = 0$. Since $\rho_n \ll \nu_1$, this means that $\rho_n(\supp(\nu_1)^{\mathrm{c}}) = 0$. By linearity of the Bochner integral (cf. Lemma \ref{lem:bochner_linear}),
\begin{equation*}
\mu_n = \int_{\Theta_{\eps/2}^{\mathrm{ess}}\cap\supp(\nu_1)^{\mathsf{c}}}\theta \rho_n(d\theta) + \int_{\Theta_{\eps/2}^{\mathrm{ess}}\cap\supp(\nu_1)}\theta \rho_n(d\theta) = \int_{\Theta_{\eps/2}^{\mathrm{ess}}\cap\supp(\nu_1)}\theta \rho_n(d\theta)\,.
\end{equation*}
Since an intersection of two closed sets is closed, $\Theta_{\eps/2}^{\mathrm{ess}} \cap \supp(\nu_1)$ must be a closed convex set which has $\rho_n$-measure one. Thus by Lemma \ref{lem:closed_measure_convex}, $\mu_n \in \Theta_{\eps/2}^{\mathrm{ess}}\cap\supp(\nu_1) \subseteq \Theta_{\eps/2}^{\mathrm{ess}}$. In either case of Assumption \ref{ass:convex_superlevel}, $\mu_n \in \Theta_{\eps/2}^{\mathrm{ess}}$. Next, we show that $\|\wh\theta_n - \mu_n\| \convas 0$. Let us introduce the shorthand $\nu_{n, \omega}(A) := \nu_n(X_{1:n-1}(\omega), A)$, $\rho_{n,\omega}(A) := \rho_n(X_{1:n-1}(\omega), A)$ and $\mu_{n, \omega} := \int_{\Theta_{\eps/2}^{\mathrm{ess}}}\theta\rho_{n,\omega}(d\theta)$. By Lemma \ref{lem:eventually_mean}, there is a random variable $N_1: \Omega \to \sN$ and a $\hQ$-null set $A_1$ such that for all $\omega \in A_1^{\mathsf{c}}$ and every $n \geq N_1(\omega)$,
\begin{equation*}
\wh\theta_n(\omega) = \int_{\Theta}\theta\nu_{n,\omega}(d\theta)\,.
\end{equation*}
This means that, for all $\omega \in A_1^{\mathsf{c}}$ and every $n \geq N_1(\omega)$,
\begin{align}
\|\wh\theta_n(\omega) - \mu_{n,\omega}\| &= \bigg\|\int_{\Theta}\theta\nu_{n,\omega}(d\theta) - \int_{\Theta_{\eps/2}^{\mathrm{ess}}}\theta \rho_{n, \omega}(d\theta)\bigg\|\label{eqn:mean_consistent_2}\\
&\leq \bigg\|\int_{\Theta_{\eps/2}^{\mathrm{ess}}}\theta\nu_{n, \omega}(d\theta) - \int_{\Theta_{\eps/2}^{\mathrm{ess}}}\theta \rho_{n, \omega}(d\theta)\bigg\| + \bigg\|\int_{(\Theta_{\eps/2}^{\mathrm{ess}})^{\mathsf{c}}}\theta\nu_{n,\omega}(d\theta)\bigg\|\,.\nonumber
\end{align}
Fix $\delta > 0$. We show that the limes superior of each term is at most $\delta$. By Lemma \ref{lem:consistent_posterior}, there exists a random variable $N_2: \Omega \to \sN$ and a $\hQ$-null set $A_2$ such that for all $\omega \in A_2^{\mathsf{c}}$ and all $n \geq N_2(\omega)$,
\begin{equation}
\nu_{n, \omega}(\Theta_{\eps/2}^{\mathrm{ess}}) > \frac{1}{1 + \delta/M}\,,\label{eqn:mean_consistent_3}
\end{equation}
where $M$ is the upper bound for $\sup_{\theta \in \Theta_{\eps/2}^{\mathrm{ess}}}\|\theta\|$ from before. This means that $\nu_{n,\omega}(\Theta_{\eps/2}^{\mathrm{ess}}) > 0$, so $\rho_{n, \omega}(A) = \nu_{n, \omega}(A)/\nu_{n,\omega}(\Theta_{\eps/2}^{\mathrm{ess}})$ for every measurable subset $A \subseteq \Theta_{\eps/2}^{\mathrm{ess}}$. From this, we see that, for all $\omega \in A_1^{\mathsf{c}} \cap A_2^{\mathsf{c}}$ and all $n \geq \max(N_1(\omega), N_2(\omega))$, for $\nu_{n, \omega}$-almost all $\theta \in \Theta_{\eps/2}^{\mathrm{ess}}$,
\begin{equation*}
\dd{}{\rho_{n,\omega}}{\nu_{n, \omega}}(\theta) = \frac{1}{\nu_{n,\omega}(\Theta_{\eps/2}^{\mathrm{ess}})}\,.
\end{equation*}
By Lemma \ref{lem:bochner_rd}, this means that, for all $\omega \in A_1^{\mathsf{c}} \cap A_2^{\mathsf{c}}$ and all $n \geq \max(N_1(\omega), N_2(\omega))$,
\begin{equation*}
\int_{\Theta_{\eps/2}^{\mathrm{ess}}}\theta\nu_{n,\omega}(d\theta) - \int_{\Theta_{\eps/2}^{\mathrm{ess}}}\theta \rho_{n, \omega}(d\theta) = \bigg(1 - \frac{1}{\nu_{n, \omega}(\Theta_{\eps/2}^{\mathrm{ess}})}\bigg)\int_{\Theta_{\eps/2}^{\mathrm{ess}}}\theta\nu_{n, \omega}(d\theta)\,.
\end{equation*}
We upper bound the term on the RHS by exploiting the fact that $\Theta_{\eps/2}^{\mathrm{ess}}$ is bounded. In particular, for all $\omega \in A_1^{\mathsf{c}} \cap A_2^{\mathsf{c}}$ and all $n \geq \max(N_1(\omega), N_2(\omega))$,
\begin{align*}
\bigg\|\int_{\Theta_{\eps/2}^{\mathrm{ess}}}\theta\nu_{n,\omega}(d\theta) - \int_{\Theta_{\eps/2}^{\mathrm{ess}}}\theta \rho_{n,\omega}(d\theta)\bigg\| &= \bigg|1 - \frac{1}{\nu_{n,\omega}(\Theta_{\eps/2}^{\mathrm{ess}})}\bigg|\bigg\|\int_{\Theta_{\eps/2}^{\mathrm{ess}}}\theta\nu_{n,\omega}(d\theta)\bigg\|\\
&\leq M\bigg|1 - \frac{1}{\nu_{n,\omega}(\Theta_{\eps/2}^{\mathrm{ess}})}\bigg| < \delta\,,
\end{align*}
where the last inequality follows from \eqref{eqn:mean_consistent_3}. Let us consider the second term on the RHS of \eqref{eqn:mean_consistent_2}. By Theorem \ref{thm:berk_mix_growth_rates}, there is a random variable $N_3: \Omega \to \sN$ and a $\hQ$-null set $A_3$ such that for all $\omega \in A_3^{\mathsf{c}}$ and all $n \geq N_3(\omega)$,
\begin{equation*}
\bigg|\frac{1}{n}\log \Mm_n(\omega) - \eta^{\mathrm{ess}}\bigg| < \frac{\eps}{8}\,.
\end{equation*}
In particular, for all $\omega \in A_3^{\mathsf{c}}$ and all $n \geq N_3(\omega)$,
\begin{equation*}
\Mm_n(\omega) > \exp(n(\eta^{\mathrm{ess}} - \eps/8))\,,
\end{equation*}
and $\Mm_n(\omega)$ is finite, which means that for all measurable subsets $A \subseteq \Theta$, $\nu_{n+1, \omega}(A) = \int_{A}M_{n}(\theta, \omega)\nu_1(d\theta)/\Mm_n(\omega)$, and so the Radon-Nikodym derivative of $\nu_{n+1, \omega}$ with respect to $\nu_1$ is (up to $\nu_1$-null sets),
\begin{equation*}
\dd{}{\nu_{n+1, \omega}}{\nu_1}(\theta) = \frac{M_n(\theta, \omega)}{\Mm_n(\omega)}\,.
\end{equation*}
By Corollary \ref{cor:co_compact_upper}, there exists a co-compact set $A \subseteq \Theta$ such that
\begin{equation*}
\limsup_{n \to \infty}\sE_{\hQ}[{\textstyle \sup_{\theta \in A}}L_n(\theta)] < \eta^{\mathrm{ess}} - \frac{\eps}{2}\,,
\end{equation*}
and, with $\hQ$-probability one,
\begin{equation}
\limsup_{n \to \infty}\sup_{\theta \in A}L_n(\theta) < \eta^{\mathrm{ess}} - \frac{\eps}{2}\,.\label{eqn:mean_consistent_4}
\end{equation}
From \eqref{eqn:mean_consistent_4}, it follows that there must exist a random variable $N_4: \Omega \to \sN$ and a $\hQ$-null set $A_4$ such that, for all $\omega \in A_4^{\mathsf{c}}$ and all $n \geq N_4(\omega)$,
\begin{equation*}
\sup_{\theta \in A}L_n(\theta, \omega) < \eta^{\mathrm{ess}} - \frac{3\eps}{8}\,.
\end{equation*}
By the uniform law of large numbers in Lemma \ref{lem:uniform_llns}, there exists a random variable $N_5: \Omega \to \sN$ and a $\hQ$-null set $A_5$ such that, for all $\omega \in A_5^{\mathsf{c}}$ and all $n \geq N_5(\omega)$,
\begin{equation*}
\sup_{\theta \in A^{\mathsf{c}}}|L_n(\theta, \omega) - \eta(\theta)| < \frac{\eps}{8}\,.
\end{equation*}
This means that, for all $\omega \in A_5^{\mathsf{c}}$ and all $n \geq N_5(\omega)$,
\begin{equation*}
\sup_{\theta \in A^{\mathsf{c}}\cap(\Theta_{\eps/2}^{\mathrm{ess}})^{\mathsf{c}}}L_n(\theta, \omega) \leq \sup_{\theta \in (\Theta_{\eps/2}^{\mathrm{ess}})^{\mathsf{c}}}\eta(\theta) + \sup_{\theta \in A^{\mathsf{c}}}|L_n(\theta, \omega) - \eta(\theta)| < \eta^{\mathrm{ess}} - \frac{3\eps}{8}\,.
\end{equation*}
For any $\theta \in A$,
\begin{equation*}
\eta(\theta) = \limsup_{n \to \infty}\sE_{\hQ}[L_n(\theta)] \leq \limsup_{n \to \infty}\sE_{\hQ}[{\textstyle \sup_{\theta \in A}}L_n(\theta)] < \eta^{\mathrm{ess}} - \frac{\eps}{2}\,,
\end{equation*}
which means that $\theta \notin \Theta_{\eps/2}^{\mathrm{ess}}$, and hence, that $A \subseteq (\Theta_{\eps/2}^{\mathrm{ess}})^{\mathsf{c}}$. As a result, $(\Theta_{\eps/2}^{\mathrm{ess}})^{\mathsf{c}} = A \cup (A^{\mathsf{c}} \cap (\Theta_{\eps/2}^{\mathrm{ess}})^{\mathsf{c}})$. In particular, for all $\omega \in A_4^{\mathsf{c}} \cap A_5^{\mathsf{c}}$ and all $n \geq \max(N_4(\omega), N_5(\omega))$,
\begin{equation*}
\sup_{\theta \in (\Theta_{\eps/2}^{\mathrm{ess}})^{\mathsf{c}}}L_n(\theta, \omega) = \max\bigg(\sup_{\theta \in A}L_n(\theta, \omega), \sup_{\theta \in A^{\mathsf{c}}\cap(\Theta_{\eps/2}^{\mathrm{ess}})^{\mathsf{c}}}L_n(\theta, \omega)\bigg) \leq \eta^{\mathrm{ess}} - \frac{3\eps}{8}\,,
\end{equation*}
which means that
\begin{equation*}
\sup_{\theta \in (\Theta_{\eps/2}^{\mathrm{ess}})^{\mathsf{c}}}M_n(\theta, \omega) \leq \exp(n(\eta^{\mathrm{ess}} - 3\eps/8))\,.
\end{equation*}
Allow us to define $C := \int_{\Theta}\|\theta\|\nu_1(d\theta)$ and set $N_6 := (4/\eps)\log(C/\delta)$. For all $\omega \in A_3^{\mathsf{c}} \cap A_4^{\mathsf{c}} \cap A_5^{\mathsf{c}}$ and all $n \geq \max(N_3(\omega), N_4(\omega), N_5(\omega), N_6)$,
\begin{align*}
\bigg\|\int_{(\Theta_{\eps/2}^{\mathrm{ess}})^{\mathsf{c}}}\theta \nu_{n+1, \omega}(d\theta)\bigg\| &\leq \int_{(\Theta_{\eps/2}^{\mathrm{ess}})^{\mathsf{c}}}\|\theta\| \nu_{n+1, \omega}(d\theta)\\
&= \int_{(\Theta_{\eps/2}^{\mathrm{ess}})^{\mathsf{c}}}\|\theta\|\frac{M_n(\theta, \omega)}{\Mm_n(\omega)} \nu_{1}(d\theta)\\
&\leq \frac{\sup_{\theta \in (\Theta_{\eps/2}^{\mathrm{ess}})^{\mathsf{c}}}M_n(\theta, \omega)}{\Mm_n(\omega)}\int_{\Theta}\|\theta\|\nu_1(d\theta)\\
&\leq C\exp(-n\eps/4) \leq \delta\,.
\end{align*}
Putting everything together, we have shown that $\|\wh\theta_n - \mu_n\| \convas 0$. Next, we show that, with $\hQ$-probability one, for all sufficiently large $n$, $\eta(\wh\theta_n)$ is arbitrarily close to $\eta(\mu_n)$. Let us define the set
\begin{equation*}
V_{\eps} := \{\theta \in \Theta: \eta(\theta) > \eta^{\mathrm{ess}} - \eps\}\,.
\end{equation*}
Since $V_{\eps} = \eta^{-1}((\eta^{\mathrm{ess}} - \eps, \infty))$ and $\eta$ is continuous, $V_{\eps}$ is open. From the definition, it is clear that $\Theta_{\eps/2}^{\mathrm{ess}} \subseteq V_{\eps} \subseteq \Theta_{\eps}^{\mathrm{ess}}$. We will use the previous parts of the proof to show that, with $\hQ$-probability one, for all sufficiently large $n$, $\wh\theta_n$ lies in $V_{\eps}$ (and hence also in $\Theta_{\eps}^{\mathrm{ess}}$). We define a function $g: \Theta \to \sR$ by
\begin{equation*}
g(\theta) := \inf_{\vartheta \in V_{\eps}^{\mathsf{c}}}\|\theta - \vartheta\|\,.
\end{equation*}
We verify that $g$ is continuous on $\Theta$. Fix any point $\theta_0 \in \Theta$ and any $\delta > 0$. By the triangle inequality, for all $\theta \in \Theta$ such that $\|\theta - \theta_0\| < \delta$,
\begin{equation*}
g(\theta) - g(\theta_0) = \inf_{\vartheta \in V_{\eps}^{\mathsf{c}}}\|\theta - \vartheta\| - \inf_{\vartheta \in V_{\eps}^{\mathsf{c}}}\|\theta_0 - \vartheta\| \leq \|\theta - \theta_0\| + \inf_{\vartheta \in V_{\eps}^{\mathsf{c}}}\|\theta_0 - \vartheta\| - \inf_{\vartheta \in V_{\eps}^{\mathsf{c}}}\|\theta_0 - \vartheta\| < \delta\,.
\end{equation*}
A similar calculation tells us that $g(\theta_0) - g(\theta) < \delta$, so $g$ is continuous on $\Theta$. Next, we verify that for all $\theta \in \Theta_{\eps/2}^{\mathrm{ess}}$, $g(\theta)$ is (strictly) positive. For any point $\theta \in \Theta$ and any $r > 0$, let
\begin{equation*}
B(\theta, r) := \{\vartheta \in \Theta: \|\vartheta - \theta\| < r\}
\end{equation*}
be the open ball in $\Theta$ with center $\theta$ and radius $r$. Fix any $\theta \in \Theta_{\eps/2}^{\mathrm{ess}}$. Since $\Theta_{\eps/2}^{\mathrm{ess}} \subseteq V_{\eps}$ and $V_{\eps}$ is open, there exists $r > 0$ such that $B(\theta, r) \subseteq V_{\eps}$. This means that, for all $\vartheta \in V_{\eps}^{\mathsf{c}}$, $\|\theta - \vartheta\| \geq r > 0$, and hence, that $g(\theta) \geq r > 0$. Let us now consider the infimum $\inf_{\theta \in \Theta_{\eps/2}^{\mathrm{ess}}}g(\theta)$ of $g$ over $\Theta_{\eps/2}^{\mathrm{ess}}$. Since (by Lemma \ref{lem:berk_2}) $\Theta_{\eps/2}^{\mathrm{ess}}$ is compact and $g$ is continuous, $g$ achieves its infimum over $\Theta_{\eps/2}^{\mathrm{ess}}$ at some point $\theta \in \Theta_{\eps/2}^{\mathrm{ess}}$. In particular,
\begin{equation*}
\inf_{\theta \in \Theta_{\eps/2}^{\mathrm{ess}}}g(\theta) = \min_{\theta \in \Theta_{\eps/2}^{\mathrm{ess}}}g(\theta) > 0\,.
\end{equation*}
Let us define
\begin{equation*}
\delta := \inf_{\vartheta \in V_{\eps}^{\mathsf{c}}}\inf_{\theta \in \Theta_{\eps/2}^{\mathrm{ess}}}\|\vartheta - \theta\| = \min_{\theta \in \Theta_{\eps/2}^{\mathrm{ess}}}g(\theta) > 0\,.
\end{equation*}
From the first part of the proof, for every $n \geq 1$, $\mu_n \in \Theta_{\eps/2}^{\mathrm{ess}}$, which means that
\begin{equation*}
0 \leq \inf_{\theta \in \Theta_{\eps/2}^{\mathrm{ess}}}\|\wh\theta_n - \theta\| \leq \|\wh\theta_n - \mu_n\|\,.
\end{equation*}
Since, from the second part of the proof, $\|\wh\theta_n - \mu_n\| \convas 0$, the squeeze test tells us that $\inf_{\theta \in \Theta_{\eps/2}^{\mathrm{ess}}}\|\wh\theta_n - \theta\| \convas 0$. In particular, there exists a random variable $N_0: \Omega \to \sN$ and a $\hQ$-null set $A_0$ such that, for all $\omega \in A_0^{\mathsf{c}}$ and all $n \geq N_0(\omega)$,
\begin{equation*}
\inf_{\theta \in \Theta_{\eps/2}^{\mathrm{ess}}}\|\wh\theta_n(\omega) - \theta\| < \delta\,,
\end{equation*}
which means that $\wh\theta_n(\omega) \in V_{\eps} \subseteq \Theta_{\eps}^{\mathrm{ess}}$. Therefore, $\hQ(\wh\theta_n \in \Theta_{\eps}^{\mathrm{ess}}, ~\mathrm{ev}) = 1$.
\end{proof}

\section{Proofs for Section \ref{sec:examples}}
\label{sec:examples_proofs}

\subsection{Proofs for Example \ref{ex:bounded_mean}}
\label{sec:bounded_mean_proofs}

We verify that Example \ref{ex:bounded_mean} satisfies the standard assumptions from Section \ref{sec:standard_assumptions}.

\begin{proof}[Proof of Lemma \ref{lem:bounded_mean_assumptions}]
Recall that in Example \ref{ex:bounded_mean}, $\hQ = \mathrm{Ber}(3/4)$, $\Theta = (-2, 2)$ and the set of e-variables is determined by the function $E(\theta, x) = 1 + \theta(x - 1/2)$. We verify that the three standard assumptions from Section \ref{sec:standard_assumptions} are satisfied. The mapping $\theta \mapsto 1 + \theta(x - 1/2)$ is continuous in $\theta$ for every $x \in [0, 1]$, so Assumption \ref{ass:cont} is satisfied. For every $\theta \in (-2, 2)$, if we set $\delta = \frac{1}{2}\min(\theta + 2, 2 - \theta)$, then
\begin{equation*}
\sE_{\hQ}[{\textstyle \sup_{\vartheta \in (\theta-\delta, \theta+\delta)}}|\log E_{\vartheta}(X_1)|] = \frac{1}{4}\sup_{\vartheta \in (\theta-\delta, \theta+\delta)}\bigg|\log\bigg(1 - \frac{\vartheta}{2}\bigg)\bigg| + \frac{3}{4}\sup_{\vartheta \in (\theta-\delta, \theta+\delta)}\bigg|\log\bigg(1 + \frac{\vartheta}{2}\bigg)\bigg| < \infty\,.
\end{equation*}
Therefore, Assumption \ref{ass:int} is also satisfied. For a sufficiently small $\delta > 0$, we can verify that Assumption \ref{ass:comp} holds with $m = 2$ and $A_{\delta} = (-2, -2+\delta)\cup(2-\delta, 2)$ as the co-compact set. First, we write
\begin{equation*}
\sE_{\hQ}[{\textstyle \sup_{\theta \in A_{\delta}}}L_2(\theta)] = \sE_{\hQ}[\one\{X_1 = X_2\}{\textstyle \sup_{\theta \in A_{\delta}}}L_2(\theta)] + \sE_{\hQ}[\one\{X_1 \neq X_2\}{\textstyle \sup_{\theta \in A_{\delta}}}L_2(\theta)]\,.
\end{equation*}
Since $\hQ = \mathrm{Ber}(3/4)$ and $X_1$ and $X_2$ are independent, $\hQ(X_1 = X_2) = 5/8$ and $\hQ(X_1 \neq X_2) = 3/8$. For the first term, we have the upper bound
\begin{equation*}
\sE_{\hQ}[\one\{X_1 = X_2\}{\textstyle \sup_{\theta \in A_{\delta}}}L_2(\theta)] \leq \hQ(X_1 = X_2)\sup_{\theta \in A_{\delta}}\max(\log(1 + \theta/2), \log(1 - \theta/2)) = \frac{5}{8}\log 2\,.
\end{equation*}
For the second term, we have the upper bound
\begin{align*}
\sE_{\hQ}[\one\{X_1 \neq X_2\}{\textstyle \sup_{\theta \in A_{\delta}}}L_2(\theta)] &= \frac{1}{2}\hQ(X_1 \neq X_2)\sup_{\theta \in A_{\delta}}\{\log(1 + \theta/2) + \log(1 - \theta/2)\}\\
&= \frac{3}{16}\sup_{\theta \in A_{\delta}}\log(1 - \theta^2/4)\\
&= \frac{3}{16}\log(1 - (2-\delta)^2/4)\\
&\leq \frac{3}{16}\log(\delta - \delta^2/4)\,.
\end{align*}
Putting these two upper bounds together, we see that
\begin{equation*}
\limsup_{\delta \to 0}\sE_{\hQ}[{\textstyle \sup_{\theta \in A_{\delta}}}L_2(\theta)] = -\infty\,,
\end{equation*}
which means that Assumption \ref{ass:comp} is satisfied.
\end{proof}

Next, we show that when the prior is uniform, the asymptotic expected growth rate of the posterior mode plug-in supermartingale is $-\infty$.

\begin{proof}[Proof of Proposition \ref{pro:bounded_mean_mode_not_ui}]
Recall the notation $f_n(\theta) = n^{-1}\log(d\nu_1/d\lambda(\theta)) + L_n(\theta)$. At the first step, $\wh\theta_1 = \theta_0$, where $\theta_0$ is any default value of the parameter. We take $\theta_0 = 0$, so that $\log E_{\wh\theta_1}(X_1) = 0$. For every $n \geq 1$, with $\hQ$-probability one,
\begin{equation*}
\sup_{\theta \in \Theta}f_n(\theta) = \sup_{\theta \in \Theta}\bigg\{\frac{1}{n}\log\frac{1}{4} + \frac{1}{n}\sum_{t=1}^{n}\log(1 + \theta(X_t - 1/2))\bigg\} \leq \frac{1}{n}\log\frac{1}{4} + \log(2) < \infty\,.
\end{equation*}
Therefore, for all $n \geq 1$, with $\hQ$-probability one,
\begin{equation}
f_n(\wh\theta_{n+1}) > \sup_{\theta \in \Theta}f_n(\theta) - \eps_{n+1}\,.\label{eqn:bounded_mean_mode_not_ui_1}
\end{equation}
Let $A_n$ be the event $\{\min_{1 \leq t \leq n}X_t = 1\}$. Under $\hQ$, $X_1, \dots, X_n$ are i.i.d. with common law $\mathrm{Ber}(3/4)$, so $\hQ(A_n) = (3/4)^n$. On the event $A_n$, $f_n(\theta) = n^{-1}\log(1/4) + \log(1 + \theta/2)$, which means that (on the event $A_n$) the inequality in \eqref{eqn:bounded_mean_mode_not_ui_1} is equivalent to
\begin{equation}
\wh\theta_{n+1} > 4\exp(-\eps_{n+1}) - 2\,.\label{eqn:bounded_mean_mode_not_ui_2}
\end{equation}
For any $n \geq 1$,
\begin{equation*}
\sE_{\hQ}[\log E_{\wh\theta_{n+1}}(X_{n+1})] = \sE_{\hQ}[\one\{A_n^{\mathsf{c}}\}\log (1 + \wh\theta_{n+1}(X_{n+1} - 1/2))] + \sE_{\hQ}[\one\{A_n\}\log (1 + \wh\theta_{n+1}(X_{n+1} - 1/2))]\,.
\end{equation*}
For the first term, we have the upper bound
\begin{equation*}
\sE_{\hQ}[\one\{A_n^{\mathsf{c}}\}\log (1 + \wh\theta_{n+1}(X_{n+1} - 1/2))] \leq \hQ(A_n^{\mathsf{c}})\log(2) = (1 - (3/4)^n)\log(2)\,.
\end{equation*}
For the second term, we use \eqref{eqn:bounded_mean_mode_not_ui_2} to get the upper bound
\begin{align*}
\sE_{\hQ}[\one\{A_n\}\log (1 + \wh\theta_{n+1}(X_{n+1} - 1/2))] &= \frac{1}{4}\sE_{\hQ}[\one\{A_n\}\log (1 - \wh\theta_{n+1}/2)] + \frac{3}{4}\sE_{\hQ}[\one\{A_n\}\log (1 + \wh\theta_{n+1}/2)]\\
&\leq \frac{1}{4}\bigg(\frac{3}{4}\bigg)^n\log(2 - 2\exp(-\eps_{n+1})) + \bigg(\frac{3}{4}\bigg)^n\log(2)\,.
\end{align*}
The inequality
\begin{equation*}
\eps_{n+1} \leq \log\bigg(\frac{1}{1 - (1/2)\exp(-n(4/3)^n)}\bigg)
\end{equation*}
is equivalent to $\log(2 - 2\exp(-\eps_{n+1})) \leq -n(4/3)^n$. Putting together the bounds for each term, we get
\begin{equation*}
\sE_{\hQ}[\log E_{\wh\theta_{n+1}}(X_{n+1})] \leq -\frac{n}{4} + \log(2)\,.
\end{equation*}
It follows that $(\log E_{\wh\theta_n}(X_n))_{n=1}^{\infty}$ is not uniformly integrable and that
\begin{equation*}
\limsup_{n \to \infty}\frac{1}{n}\sE_{\hQ}[\log \Mp_n] = -\infty\,.
\end{equation*}
This concludes the proof.
\end{proof}

\subsection{Proofs for Example \ref{ex:sub-gaussian}}
\label{sec:sub-gaussian_proofs}

We prove that Example \ref{ex:sub-gaussian} satisfies Assumptions \ref{ass:cont}, \ref{ass:int} and \ref{ass:comp}.

\begin{proof}[Proof of Lemma \ref{lem:sub-gaussian_assumptions}]
Recall that in Example \ref{ex:sub-gaussian}, $\hQ = \gN(1, 1)$, $\Theta = [0, \infty)$ and the set of e-variables is determined by the function $E(\theta, x) = \exp(\theta x - \theta^2/2)$. The mapping $\theta \mapsto E(\theta, x)$ is continuous for every $x \in \sR$, so Assumption \ref{ass:cont} is satisfied. For any $\theta \in [0, \infty)$ and any $\delta > 0$,
\begin{equation*}
\sE_{\hQ}\bigg[\sup_{\vartheta \in [0, \infty) \cap (\theta-\delta, \theta+\delta)}|\log E_{\vartheta}(X_1)|\bigg] \leq \sE_{\hQ}\bigg[\sup_{\vartheta \in (\theta-\delta, \theta+\delta)}|\vartheta X_1 - \vartheta^2/2|\bigg] \leq (\theta + \delta)\sE_{\hQ}[|X_1|] + \frac{(\theta + \delta)^2}{2} < \infty\,,
\end{equation*}
so Assumption \ref{ass:int} is also satisfied. Finally, we verify Assumption \ref{ass:comp}. We take $m = 1$, and for each $k \geq 1$, we define the co-compact set $A_k := (k, \infty)$. Applying the Fenchel-Young inequality to $f(x) = x^2$, we get
\begin{equation*}
xy \leq f(x) + f^*(y) = x^2 + y^2/4\,.
\end{equation*}
This inequality tells us that
\begin{align*}
\limsup_{k \to \infty}\sE_{\hQ}[{\textstyle \sup_{\theta \in A_k}}L_m(\theta)] &= \limsup_{k \to \infty}\sE_{\hQ}[{\textstyle \sup_{\theta \in (k,\infty)}}(X_1\theta - \theta^2/2)]\\
&\leq \limsup_{k \to \infty}\sE_{\hQ}[{\textstyle \sup_{\theta \in (k,\infty)}}(X_1^2 - \theta^2/4)]\\
&= \limsup_{k \to \infty}\sE_{\hQ}[X_1^2] - k^2/4\\
&= \limsup_{k \to \infty}(2 - k^2/4) = -\infty\,.
\end{align*}
This means that Assumption \ref{ass:comp} is satisfied.
\end{proof}

\end{document}